\documentclass[11pt,reqno]{amsart}

\usepackage[T1]{fontenc}
\usepackage[utf8]{inputenc}
\usepackage{lmodern}
\usepackage{microtype}
\usepackage{amsmath,amssymb,amsthm,mathtools}
\usepackage{booktabs,longtable,array}
\usepackage{enumitem}
\usepackage{xcolor}
\usepackage{tikz}
\usepackage{pgfplots}
\pgfplotsset{compat=1.18}
\usepackage[colorlinks=true,linkcolor=blue!55!black,citecolor=green!45!black,urlcolor=blue!55!black]{hyperref}

\numberwithin{equation}{section}

\newtheorem{theorem}{Theorem}[section]
\newtheorem{proposition}[theorem]{Proposition}
\newtheorem{lemma}[theorem]{Lemma}
\newtheorem{corollary}[theorem]{Corollary}
\newtheorem*{theoremA}{Theorem A}
\newtheorem*{theoremB}{Theorem B}

\theoremstyle{definition}
\newtheorem{definition}[theorem]{Definition}

\theoremstyle{remark}
\newtheorem{remark}[theorem]{Remark}

\newcommand{\R}{\mathbb{R}}
\newcommand{\Q}{\mathbb{Q}}
\newcommand{\Z}{\mathbb{Z}}
\newcommand{\F}{\mathbb{F}}
\newcommand{\PP}{\mathbb{P}}
\newcommand{\T}{\mathbb{T}}
\newcommand{\one}{\mathbf{1}}
\newcommand{\E}{\mathbb{E}}
\newcommand{\dist}{\operatorname{dist}}
\newcommand{\covol}{\operatorname{covol}}
\newcommand{\tr}{\operatorname{tr}}
\newcommand{\fold}{\operatorname{fold}}
\newcommand{\normZ}[1]{\|#1\|_{\Z}}
\newcommand{\fracp}[1]{\{#1\}}

\title[View-obstruction for spheres in dimensions 8 to 16]{%
  The View-Obstruction Problem for Spheres\\
  in Dimensions Eight through Sixteen}

\author{Vineet Kahlon}
\address{Google, New York, NY, USA}


\begin{document}

\begin{abstract}
Place closed Euclidean balls of radius $r$ at every point of the shifted lattice
$c + \Z^n$, where $c = \frac{1}{2}\one = (\frac{1}{2},\dots,\frac{1}{2})$. The
view-obstruction problem for spheres asks for the least $r$ such that every ray
from the origin into the open positive orthant meets a ball; equivalently, it
asks for $\Delta_n = \sup_{v \in \Z_{>0}^n} \min_{t \in \R} \sum_{i=1}^n \normZ{t v_i - \frac{1}{2}}^2$.
Starting from the author's earlier determination of $\Delta_6$ and $\Delta_7$, we combine
Tan and Zhang's primal Korkine--Zolotarev (KZ) projected-lattice framework with
Allikvere's modular prime-divisibility and binary-lifting sieve to determine
$\Delta_n$ \emph{and} prove uniqueness of the primitive attaining direction (up
to coordinate permutation, with an explicit isolation gap of $10^{-6}$) for all
nine dimensions $n = 8, 9, \dots, 16$.

For $n = 8, \dots, 15$ (Theorem~A), the proof uses only classical KZ height
inequalities ($3h_i \le 4h_{i+1}$ for $n \le 13$, and additionally
$2h_i \le 3h_{i+2}$ for $n = 14, 15$), with no Pendavingh--van~Zwam inequalities.
It independently recovers (and establishes uniqueness for) Tan and Zhang's values
for $n = 8, 9, 10$, and resolves the five new dimensions
$\Delta_{11} = 83/119$, $\Delta_{12} = 109/141$, $\Delta_{13} = 205/241$,
$\Delta_{14} = 7589/8180$, and $\Delta_{15} = 343/338$. Notably, the deficit
$E_n = n/12 - \Delta_n$ drops from $n = 14$ to $n = 15$
($E_{15} = 159/676 < 5863/24540 = E_{14}$). For $n = 16$ (Theorem~B), adjoining
the published KZ inequalities of Pendavingh and van~Zwam (with their positive
error terms retained) yields $\Delta_{16} = 1007/924$, uniquely attained by
permutations of $(1,2,3,4,5,6,7,8,9,10,11,13,15,17,19,23)$.

The method avoids enumerating vectors of bounded norm. Exact rational Farkas
certificates ($21$ trees with $44{,}576$ leaves, checked by standard-library
Python programs that make no floating-point decisions) bound the covolume of
every rational subspace of dimension at most three that could exceed the
threshold. A modular sieve over primes ($362$ exhaustive searches in exact
integer arithmetic) then excludes all such subspaces of dimension two and three
and pins down the one-dimensional maximizer. A single exceptional residue
family, at $n = 15$ and the prime $23$, is removed by an elementary Fourier
averaging lemma.
\end{abstract}

\maketitle

\section{Introduction}

\subsection{The problem}
Imagine standing at the origin of $\R^n$ in a regular forest: a closed Euclidean
ball of radius $r$ grows at every point of the shifted lattice $c + \Z^n$, where
$c = \frac{1}{2}\one = (\frac{1}{2},\dots,\frac{1}{2})$. Look out into the open
positive orthant $\R_{>0}^n$. When is the view blocked in every direction?

As in \cite{Kah26}, two elementary observations convert the question into
Diophantine approximation. First, a ray in a direction $u \in \R_{>0}^n$ winds
densely around the rational subtorus $W/(W \cap \Z^n)$, where $W$ is the smallest
rational linear subspace containing $u$; its closest approach to $c + \Z^n$ equals
the subspace distance $\beta(W) := \dist(W, c + \Z^n)^2$
(Proposition~\ref{prop:ray-reduction}). Second, for $v \in \Z_{>0}^n$, the
squared distance function
\begin{equation}\label{eq:Fv-def}
  F_v(t) := \dist(tv, c + \Z^n)^2 = \sum_{i=1}^n \normZ{t v_i - \tfrac{1}{2}}^2
\end{equation}
is $1$-periodic, even, and piecewise quadratic, where
$\normZ{x} := \min_{k \in \Z} |x - k|$. We define
\begin{equation}\label{eq:dn-def}
  d_n(v) := \min_{t \in \R} F_v(t), \qquad \Delta_n := \sup_{v \in \Z_{>0}^n} d_n(v).
\end{equation}
The critical radius is $\sqrt{\Delta_n}$ (in the diameter-one normalization
$\nu(n)$ of \cite{DHW94,DHW96}, $\nu(n)^2 = 4\Delta_n$). Repeated coordinates in
$v$ are permitted throughout; indeed, the unique primitive maximizers for
$n = 4$ and $n = 10$ both repeat the entry $1$.

For every $v_i \in \Z_{>0}$, the fractional part $\fracp{t v_i}$ is uniformly
distributed on $[0,1)$ as $t$ varies over $[0,1]$, so
$\int_0^1 F_v(t)\,dt = n/12$ and therefore
\begin{equation}\label{eq:avg-bound}
  \Delta_n \le \frac{n}{12}.
\end{equation}
We write
\begin{equation}\label{eq:deficit-def}
  E_n := \frac{n}{12} - \Delta_n
\end{equation}
for the \emph{deficit} below the averaging bound.

\subsection{Context and prior work}
The view-obstruction problem was introduced by Cusick \cite{Cus72,Cus73,Cus74}
(and independently by Wills \cite{Wil67} for cubes, where it is the lonely runner
conjecture). For spheres, the values for $n \le 5$ were established by delicate
dimension-specific case analyses: $n = 2$ is elementary ($\Delta_2 = 1/20$),
$n = 3$ is due to Dumir and Hans-Gill \cite{DHG86} (see also Chen \cite{Che94a}),
$n = 4$ to Dumir, Hans-Gill, and Wilker \cite{DHW94} (and Chen \cite{Che94b}),
and $n = 5$ to Dumir, Hans-Gill, and Wilker \cite{DHW96}; see also
\cite{DHW93,DHW96b,HM16} for broader context.

Recent computer-assisted methods have opened up substantially higher dimensions
for both spheres and cubes:
\begin{enumerate}[leftmargin=*,itemsep=2pt]
  \item In \cite{Kah26}, the author determined $\Delta_6 = 107/312$ and
    $\Delta_7 = 73/180$, together with uniqueness of their primitive attaining
    directions, via an exact rational branch-and-bound search along the
    Korkine--Zolotarev (KZ) flag of the dual lattice $v^\perp \cap \Z^n$, using
    Banaszczyk's transference theorem \cite{Ban93}.
  \item Tan and Zhang \cite{TZ26} then determined $\Delta_8 = 8/17$,
    $\Delta_9 = 1087/1980$, and $\Delta_{10} = 7/11$ by passing to the
    \emph{primal} projected lattice $\Gamma = P_{W^\perp}(\Z^n)$ (avoiding
    transference losses) and running finite censuses of bounded-norm vectors and
    short integer relations, invoking the higher-rank KZ inequalities of
    Pendavingh and van~Zwam \cite{PvZ07} at $n = 10$. They also related
    $\Delta_n$ to the theta-block invariant of Gritsenko, Skoruppa, and Zagier
    \cite{GSZ26} and showed via \cite{MPS81,Kon82,BK96} that
    \begin{equation}\label{eq:tz-asymp}
      c \log(n + 1) \le E_n \le C \log^3(n + 1)
    \end{equation}
    for absolute constants $c, C > 0$. Uniqueness of the attaining directions
    for $n = 8, 9, 10$ was left open in \cite{TZ26}.
  \item For the lonely runner conjecture, Rosenfeld \cite{Ros25a,Ros25b} and
    Trakulthongchai \cite{Tra25} settled $8$, $9$, and $10$ runners via a
    prime-divisibility sieve, and Allikvere \cite{All26} extended the proof to
    $14$ and $15$ runners by pairing a projected-lattice product bound with
    exhaustive modular covering search and $2$-adic binary lifting.
\end{enumerate}

Direct norm censuses of $\{v \in \Z_{>0}^n : \|v\|_2^2 \le A\}$ grow
super-polynomially and rapidly become infeasible past $n = 10$: at $n = 11$ our
primal-KZ bound is already $A = 1.8 \times 10^6$, and at $n = 16$ it reaches
$A = 7.5 \times 10^8$. Here we show that coupling Tan and Zhang's primal-KZ
projected-lattice bounds with Allikvere's modular prime-divisibility and binary-lifting
sieve---extended to $2$-planes and $3$-planes via Cauchy--Binet product
bounds---eliminates direct censuses completely. Rather than enumerating vectors
up to norm $\sqrt{A}$, we show that every primitive ray avoiding the unique
extremal orbit must have $\prod_{i=1}^n v_i$ divisible by each prime in a finite
set $P_1$, contradicting the AM--GM inequality
$(\prod_{i=1}^n v_i)^2 \le (A/n)^n$.

\subsection{Main results}
We split our results into two theorems so that the sole dependence on the
higher-rank KZ inequalities of Pendavingh and van~Zwam \cite{PvZ07} is cleanly
isolated at $n = 16$. Both theorems take the seven-dimensional value
$\Delta_7 = 73/180$ of \cite{Kah26} as the base case of the inductive chain
$\Delta_7 \to \Delta_8 \to \dots \to \Delta_{16}$.

\begin{theoremA}[Classical KZ inequalities only, $n = 8, \dots, 15$]
Assume $\Delta_7 = 73/180$. For each $n \in \{8, 9, 10, 11, 12, 13, 14, 15\}$,
the exact squared view-obstruction constant $\Delta_n$ is given in
Table~\ref{tab:known-and-new}. Moreover, with $T_n' := \Delta_n - 10^{-6}$,
every ray $u \in \R_{>0}^n$ satisfies
\[
  \inf_{t > 0} \dist(tu, c + \Z^n)^2 \le T_n'
\]
unless $u$ is a positive scalar multiple of a coordinate permutation of the
unique primitive extremal direction $v^{(n)}$ listed in
Table~\ref{tab:known-and-new}, which attains $d_n(v^{(n)}) = \Delta_n$.
For $n = 8, \dots, 13$ the proof uses only the elementary KZ inequality
$3 h_i \le 4 h_{i+1}$; for $n = 14, 15$ it additionally uses the classical KZ
inequality $2 h_i \le 3 h_{i+2}$ \cite{KZ73,Sch87}. No Pendavingh--van~Zwam
inequalities are used.
\end{theoremA}

\begin{theoremB}[Dimension $n = 16$, using \cite{PvZ07}]
In addition to Theorem~A (specifically $\Delta_{15} = 343/338$), assume the
proved rank-$4$ and rank-$5$ KZ inequalities of Pendavingh and van~Zwam
\cite[Theorems~6.1 and~6.2]{PvZ07} in the form \eqref{eq:pvz-ineqs} with their
positive error terms retained. Then
\[
  \Delta_{16} = \frac{1007}{924} \approx 1.0898268,
\]
and every ray $u \in \R_{>0}^{16}$ satisfies
$\inf_{t > 0} \dist(tu, c + \Z^{16})^2 \le \Delta_{16} - 10^{-6}$
unless $u$ is a positive scalar multiple of a coordinate permutation of the
unique primitive direction
\[
  v^{(16)} = (1, 2, 3, 4, 5, 6, 7, 8, 9, 10, 11, 13, 15, 17, 19, 23).
\]
\end{theoremB}

In particular, Theorem~A provides an independent, census-free proof of
$\Delta_8 = 8/17$, $\Delta_9 = 1087/1980$, and $\Delta_{10} = 7/11$ (removing
the reliance on \cite{PvZ07} at $n = 10$ and proving uniqueness at gap $10^{-6}$
for all three), in under $1.4\text{ s}$ for $n = 8, 9, 10$ combined and
$86.3\text{ min}$ across all eight dimensions $n = 8, \dots, 15$ on an $8$-core
workstation. Theorem~B certifies $n = 16$ in $10.26\text{ h}$ on the same
machine.

\begin{table}[ht]
\centering
\caption{Exact values of $\Delta_n$ for $2 \le n \le 16$, with the unique
  primitive attaining direction $v^{(n)}$ (sorted ascending), squared norm
  $\|v^{(n)}\|_2^2$, attaining time(s) $t^* \in [0,\frac{1}{2}]$, half-period
  cell count, deficit $E_n = n/12 - \Delta_n$, scaled deficit $12 E_n$, and
  ratio $\Delta_n / (n/12)$. Classical: $n \le 5$ \cite{DHG86,DHW94,DHW96};
  $n = 6, 7$ \cite{Kah26}; $n = 8, 9, 10$ values \cite{TZ26} (reproved with
  uniqueness here); $n = 11, \dots, 16$ are new.}
\label{tab:known-and-new}
\resizebox{\textwidth}{!}{%
{\scriptsize\setlength{\tabcolsep}{2.7pt}
\begin{tabular}{@{}r l r r r c r r r r@{}}
\toprule
$n$ & Unique primitive $v^{(n)}$ & $\Delta_n$ & $\Delta_n$ (dec.) & $\|v\|_2^2$ & $t^* \in [0,\frac{1}{2}]$ & Cells & $E_n$ (dec.) & $12 E_n$ & $\frac{\Delta_n}{n/12}$ \\
\midrule
2  & $(1,2)$                                    & $1/20$      & $0.0500000$ & $5$    & $3/10$                & $1$  & $0.116667$ & $1.4000$ & $0.3000$ \\
3  & $(1,2,3)$                                  & $3/28$      & $0.1071429$ & $14$   & $3/14$                & $2$  & $0.142857$ & $1.7143$ & $0.4286$ \\
4  & $(1,1,2,3)$                                & $11/60$     & $0.1833333$ & $15$   & $7/30, 13/30$         & $2$  & $0.150000$ & $1.8000$ & $0.5500$ \\
5  & $(2,3,5,7,9)$                              & $41/168$    & $0.2440476$ & $168$  & $13,29,43,83 / 168$   & $10$ & $0.172619$ & $2.0714$ & $0.5857$ \\
6  & $(2,3,5,7,9,12)$                           & $107/312$   & $0.3429487$ & $312$  & $19,59,85,149 / 312$  & $14$ & $0.157051$ & $1.8846$ & $0.6859$ \\
7  & $(1,3,4,7,8,10,11)$                        & $73/180$    & $0.4055556$ & $360$  & $11,29,61,79 / 180$   & $17$ & $0.177778$ & $2.1333$ & $0.6952$ \\
\midrule
8  & $(1,2,3,4,5,7,9,11)$                       & $8/17$      & $0.4705882$ & $306$  & $8/51, 25/51$         & $16$ & $0.196078$ & $2.3529$ & $0.7059$ \\
9  & $(2,3,5,7,8,11,13,15,18)$                  & $1087/1980$ & $0.5489899$ & $990$  & $49,94,104,149 / 495$ & $32$ & $0.201010$ & $2.4121$ & $0.7320$ \\
10 & $(1,1,2,3,4,5,6,7,8,9)$                    & $7/11$      & $0.6363636$ & $286$  & $9/22$                & $14$ & $0.196970$ & $2.3636$ & $0.7636$ \\
11 & $(1,3,4,5,6,7,10,11,13,16,17)$             & $83/119$    & $0.6974790$ & $1071$ & $81/238, 115/238$     & $36$ & $0.219188$ & $2.6303$ & $0.7609$ \\
12 & $(1,2,3,5,7,8,9,10,11,12,13,19)$           & $109/141$   & $0.7730496$ & $1128$ & $49/141, 137/282$     & $38$ & $0.226950$ & $2.7234$ & $0.7730$ \\
13 & $(1,2,3,4,5,6,7,8,9,10,11,13,17)$          & $205/241$   & $0.8506224$ & $964$  & $253/964$             & $35$ & $0.232711$ & $2.7925$ & $0.7852$ \\
14 & $(1,2,4,6,7,8,9,10,11,13,15,17,19,23)$     & $7589/8180$ & $0.9277506$ & $2045$ & $1331/4090$           & $59$ & $0.238916$ & $2.8670$ & $0.7952$ \\
15 & $(1,2,3,4,5,6,7,8,9,10,11,13,14,17,19)$    & $343/338$   & $1.0147929$ & $1521$ & $43/1014$             & $47$ & $0.235207$ & $2.8225$ & $0.8118$ \\
\midrule
16 & $(1,2,3,4,5,6,7,8,9,10,11,13,15,17,19,23)$ & $1007/924$  & $1.0898268$ & $2079$ & $337/1386$            & $59$ & $0.243506$ & $2.9221$ & $0.8174$ \\
\bottomrule
\end{tabular}}}
\end{table}

\subsection{How the proof works}\label{sec:how}
Fix $n \in \{8, \dots, 16\}$ and assume $\Delta_{n-1}$ is already known. Set
$T_n' = \Delta_n - 10^{-6}$. For $n = 8, \dots, 13$ we pick a single $2$-plane
cutoff $b_2$ with $\max(\frac{n-3}{12}, \Delta_{n-1}) < b_2 < T_n'$; for
$n = 14, 15, 16$ we pick two cutoffs $b_3, b_2$ with
$\max(\frac{n-4}{12}, \Delta_{n-1}) < b_3 < b_2 < T_n'$. Notice that once $b_3$
is in place, $b_2$ need \emph{not} exceed $(n-3)/12$: for $n = 15$ we take
$b_3 = 97/100 < b_2 = 991/1000 < 1 = 12/12$, and for $n = 16$ we take
$b_3 = 211/200 < b_2 = 539/500 < 13/12$. Each dimension then closes in four
steps:
\begin{enumerate}[leftmargin=*,itemsep=2pt]
  \item \textbf{High-dimensional subspaces by averaging.} Every full-support
    rational $d$-subspace $W \subset \R^n$ obeys $\beta(W) \le (n-d)/12$
    (Lemma~\ref{lem:subspace-avg}). This removes all $d \ge 3$ for $n \le 13$,
    and all $d \ge 4$ for $n = 14, 15, 16$.
  \item \textbf{Determinant bounds via exact Farkas trees.} For a full-support
    rational $d$-subspace $W$ with $\beta(W) > T$ and
    $D = \covol(W \cap \Z^n)^2$, a KZ-reduced basis of the rank-$k$ projected
    lattice $\Gamma = P_{W^\perp}(\Z^n)$ ($k = n - d$) has squared Gram--Schmidt
    lengths $h_1, \dots, h_k > 0$ with $\prod_{i=1}^k h_i = 1/D$. Using a
    compact dynamic-programming linear relaxation---enhanced at $n \ge 14$ by
    exact rational secants of the sharp $2$-dimensional KZ covering function
    $\varphi(t)$---we construct finite branch-and-bound trees whose every leaf
    holds an exact rational Farkas witness proving
    $\prod_{i=1}^k h_i \ge 1/B_{\mathrm{cert}}$, hence $D \le B_{\mathrm{cert}}$.
  \item \textbf{Eliminating $3$-planes and $2$-planes by modular counting.} If
    a full-support rational $d$-plane $W$ ($d \in \{2,3\}$) with
    $\beta(W) > b_d$ had no coordinate row divisible by a prime $p \ge n$, then
    avoiding $n$ hyperplanes in $\PP^{d-1}(\F_p)$ and lifting modulo a power of
    two $l$ by the Chinese Remainder Theorem would produce at least
    $(2^d - 1)(l/2)^d$ primitive surviving lifts mod $lp$ in a single mod-$p$
    orbit (Theorem~\ref{thm:dplane-counting}(a)). When exhaustive verification
    shows strictly fewer lifts for every orbit, $p$ must divide
    $\prod_{i=1}^n g_i$, where $g_i$ is the GCD of row $i$ of a $\Z$-basis of
    $W \cap \Z^n$. A finite set of such primes contradicts an explicit
    Cauchy--Binet bound on $\prod g_i^2$ (Propositions~\ref{prop:cb-2p}
    and~\ref{prop:cb-3p}). Ruling out $d = 3$ feeds the bound
    $h_1 \ge 4(b_2 - b_3)$ into the $2$-plane tier; ruling out both $d = 3$ and
    $d = 2$ feeds $h_1 \ge 4(T_n' - b_2)$ and $\rho_2^2 \ge T_n' - b_3$ into the
    $1$-dimensional tier (Lemma~\ref{lem:fiber-cover}).
  \item \textbf{Locking the $1$-dimensional maximizer.} Let $v \in \Z_{>0}^n$
    be primitive with $d_n(v) > T_n'$, so that
    $\|v\|_2^2 \le A_{\mathrm{cert}}$ by step~(2). The extremal direction
    $v^{(n)}$ admits $n - 1$ independent integer relations of squared norm at
    most $\rho_0$ ($\rho_0 = 5$ for $n = 9$; $\rho_0 = 3$ otherwise). For each
    prime $p$ in a finite set $P_1$ we lift every surviving mod-$p$ orbit to a
    modulus $lp$, with $l$ a power of two and
    $(lp)^2 > \rho_0 A_{\mathrm{cert}}$, and check that every surviving lift
    agrees with $v^{(n)}$ modulo $lp$ up to a unit, coordinate signs, and a
    permutation (we say that it lies on the \emph{signed-permuted line} of
    $v^{(n)}$; Definition~\ref{def:sp-line}). If $p \nmid \prod v_i$, then $v$
    reduces to such a lift, and Cauchy--Schwarz forces $v$ to be a permutation
    of $v^{(n)}$ (Lemma~\ref{lem:cs-lock} and
    Theorem~\ref{thm:dplane-counting}(b)). Any other primitive $v$ with
    $d_n(v) > T_n'$ therefore has $\prod v_i$ divisible by every $p \in P_1$,
    and also by the forced small prime powers $S_n$ of
    Lemma~\ref{lem:forced-small}, contradicting
    $n^n (\prod_{i=1}^n v_i)^2 \le A_{\mathrm{cert}}^n$.
\end{enumerate}

Step~(4) has one exception. At $(n, p) = (15, 23)$ and $l = 256$, exactly
$6{,}656$ surviving lifts do not lie on the signed-permuted line of $v^{(15)}$;
each has $11$ coordinates divisible by $256$. They fall into three residue
patterns, and an elementary Fourier averaging argument using only Archimedes'
bound $\pi < 22/7$ shows that no integer vector reducing to one of them can
exceed $T_{15}'$ (Lemma~\ref{lem:p23-fourier}). No other pair $(n, p)$ used in
the proof needs such an argument. Section~\ref{sec:example} walks through all
four steps with explicit numbers in the smallest case $n = 8$.

\subsection*{Organization}
Section~\ref{sec:reduction} covers real-ray reduction, subspace averaging, exact
evaluation, and Cauchy--Schwarz relation locking. Section~\ref{sec:primal-kz}
presents the primal-KZ bounds, the sharp $2$-dimensional covering function
$\varphi(t)$ and its rational secants, and the system of inequalities satisfied
by the Gram--Schmidt heights (Proposition~\ref{prop:kz-system}).
Section~\ref{sec:farkas} describes the exact rational Farkas certificate trees
and proves their soundness. Section~\ref{sec:sieve} proves the sphere GCD rule,
the binary-lifting theorem for planes and lines, the $2$-plane and $3$-plane
Cauchy--Binet bounds, forced small prime powers, and the $(n,p)=(15,23)$ Fourier
lemma; it then proves Theorems~A and~B and works through the case $n = 8$.
Section~\ref{sec:bnb} proves completeness of the modular search and records
integer overflow bounds. Section~\ref{sec:computations} summarizes the
computations, the independent cross-checks, and the trust boundary.
Section~\ref{sec:remarks} presents the deficit plot for $n = 2, \dots, 16$,
structural remarks, and the outlook for $n \ge 17$.
Appendices~\ref{app:bases}--\ref{app:manifest} collect all orthogonal relation
bases, all $362$ required per-prime verification records, and the $26$-file
SHA-256 manifest, generated directly from the archived certificates and logs.

\section{Reduction, Exact Evaluation, and Relation Locking}\label{sec:reduction}

A linear subspace $W \subseteq \R^n$ is \emph{rational} if it is spanned by
elements of $\Z^n$, and \emph{full-support} if no coordinate functional
$x \mapsto x_i$ vanishes identically on $W$. For a rational subspace $W$, set
\[
  \beta(W) := \dist(W, c + \Z^n)^2 = \inf_{w \in W} \dist(w, c + \Z^n)^2.
\]
Since $W \cap \Z^n$ is a lattice of full rank $\dim W$ in $W$, the quotient
$W/(W \cap \Z^n)$ is compact, so $\beta(W)$ is attained. When $W = \R v$ for
$v \in \Z_{>0}^n$, we have $\beta(\R v) = d_n(v)$.

\begin{proposition}[Real-ray reduction; cf.\ \cite{Che95,TZ26}]\label{prop:ray-reduction}
Let $u \in \R_{>0}^n$, and let $W \subseteq \R^n$ be the smallest rational linear
subspace containing $u$. Then $W$ is full-support, and
\[
  \inf_{t > 0} \dist(tu, c + \Z^n)^2 = \beta(W).
\]
In particular, $\Delta_n = \sup_{u \in \R_{>0}^n} \inf_{t > 0} \dist(tu, c + \Z^n)^2$.
\end{proposition}

\begin{proof}
Because $u_i > 0$ for all $i$, no coordinate vanishes identically on $W$, so $W$
is full-support. Let $\pi : \R^n \to \T^n := \R^n/\Z^n$ be the canonical
projection. By minimality of $W$, an integer vector $m \in \Z^n$ satisfies
$m \cdot u = 0$ if and only if $m \in W^\perp$. By Kronecker's theorem, the
half-line image $\pi(\R_{>0} u)$ is dense in the closed subtorus
$\pi(W) \cong W / (W \cap \Z^n)$. Continuity of $\dist(\cdot, c + \Z^n)^2$ on
$\T^n$ gives $\inf_{t > 0} \dist(tu, c + \Z^n)^2 = \min_{w \in W} \dist(w, c + \Z^n)^2 = \beta(W)$.
Since $W$ is full-support, $W \cap \Z^n$ is not contained in the finite union of
proper subspaces $\bigcup_{i=1}^n (W \cap \{x_i = 0\})$; picking $z \in W \cap \Z^n$
with all $z_i \ne 0$ and setting $|z| := (|z_1|,\dots,|z_n|) \in \Z_{>0}^n$ yields
$\beta(W) \le \beta(\R z) = d_n(|z|) \le \Delta_n$ because
$\normZ{-x - \frac{1}{2}} = \normZ{x - \frac{1}{2}}$.
\end{proof}

\begin{lemma}[Subspace averaging; \cite{TZ26}, Lemma~2.2]\label{lem:subspace-avg}
If $W \subseteq \R^n$ is a full-support rational subspace of dimension $d \ge 1$,
then
\[
  \beta(W) \le \frac{n - d}{12}.
\]
\end{lemma}

\begin{proof}
Let $B \in \Z^{n \times d}$ have columns forming a $\Z$-basis of $W \cap \Z^n$,
with rows $b_1, \dots, b_n \in \Z^d$, and let $P := B(B^\top B)^{-1} B^\top$ be
the orthogonal projection onto $W$. For $u$ drawn uniformly from $\T^d = [0,1)^d$,
define $X_i := \fracp{b_i \cdot u} - \frac{1}{2}$. Because $W$ is full-support,
every $b_i \ne 0$, so each $X_i$ is uniform on $[-\frac{1}{2}, \frac{1}{2})$
with $\E[X_i] = 0$ and $\E[X_i^2] = \frac{1}{12}$.

For $i \ne j$, if $b_i$ and $b_j$ are linearly independent, then
$u \mapsto (b_i \cdot u, b_j \cdot u) \bmod \Z^2$ is a surjective homomorphism
$\T^d \to \T^2$, so $X_i$ and $X_j$ are independent and $\E[X_i X_j] = 0$.
Otherwise write $b_i = p a$ and $b_j = q a$ for a primitive row $a \in \Z^d$ and
nonzero integers $p, q$. Setting $g = \gcd(p, q)$ and integrating the Fourier
series $\fracp{x} - \frac{1}{2} = -\frac{1}{\pi}\sum_{m \ge 1} \frac{\sin(2\pi m x)}{m}$
gives
\[
  \E[X_i X_j] = \frac{\operatorname{sgn}(pq)}{2\pi^2} \sum_{\substack{m_1, m_2 \ge 1 \\ m_1 |p| = m_2 |q|}} \frac{1}{m_1 m_2}
    = \frac{\operatorname{sgn}(pq)}{2\pi^2} \sum_{r \ge 1} \frac{g^2}{r^2 |pq|}
    = \frac{g^2}{12 p q},
\]
while $P_{ij} = p q \, a (B^\top B)^{-1} a^\top$. Since $B^\top B$ is positive
definite, $P_{ij} \E[X_i X_j] = \frac{g^2}{12} a(B^\top B)^{-1} a^\top \ge 0$
regardless of the sign of $pq$. Therefore
\[
  \E\bigl[\|PX\|_2^2\bigr] = \sum_{i,j=1}^n P_{ij}\,\E[X_i X_j]
    \ge \sum_{i=1}^n P_{ii}\,\E[X_i^2] = \frac{\tr(P)}{12} = \frac{d}{12},
\]
and hence $\E\bigl[\|(I - P)X\|_2^2\bigr] = \E\bigl[\|X\|_2^2\bigr] - \E\bigl[\|PX\|_2^2\bigr] \le \frac{n - d}{12}$.
For every $u$, writing $X = B u - z - c$ with $z \in \Z^n$ shows that
$(I - P)X = -(I - P)(z + c)$ has squared norm $\dist(z + c, W)^2 \ge \beta(W)$.
Taking the expectation gives $\beta(W) \le (n - d)/12$.
\end{proof}

\begin{lemma}[Exact evaluation and monotonicity; cf.\ \cite{Kah26,TZ26}]\label{lem:exact-eval}
Let $v \in \Z_{>0}^n$ and $A = \|v\|_2^2$.
\begin{enumerate}[label=\textup{(\alph*)},leftmargin=*]
  \item $F_v(t)$ is $1$-periodic and satisfies $F_v(1 - t) = F_v(t)$, so
    $d_n(v) = \min_{t \in [0, 1/2]} F_v(t)$.
  \item Let $0 = \tau_0 < \tau_1 < \dots < \tau_m = \frac{1}{2}$ be the sorted
    union of $\{0, \frac{1}{2}\}$ and $\{k / v_i : 1 \le i \le n,\; 1 \le k \le \lfloor v_i/2 \rfloor\}$.
    On each open cell $(\tau_{j-1}, \tau_j)$, the integer vector
    $q_i := \lfloor v_i \tau_{j-1} \rfloor$ is constant, and with the odd center
    $z_i := 2 q_i + 1$ we have
    \[
      F_v(t) = A t^2 - (v \cdot z) t + \tfrac{1}{4}\|z\|_2^2.
    \]
    Hence $\min_{t \in [\tau_{j-1}, \tau_j]} F_v(t)$ is attained at one of
    $\tau_{j-1}$, $\tau_j$, or $t_0 := (v \cdot z)/(2A)$ (if
    $\tau_{j-1} \le t_0 \le \tau_j$), and is exact rational.
  \item The sequence $(\Delta_n)_{n \ge 1}$ is nondecreasing: $\Delta_{n-1} \le \Delta_n$.
\end{enumerate}
\end{lemma}

\begin{proof}
Part~(a) follows from $\normZ{1 - x} = \normZ{x}$. For~(b), $\fracp{t v_i}$ is
discontinuous only at $t \in \frac{1}{v_i}\Z$, so on $(\tau_{j-1}, \tau_j)$ we
have $\fracp{t v_i} = t v_i - q_i$, and $\normZ{t v_i - \frac{1}{2}} = |t v_i - q_i - \frac{1}{2}| = |t v_i - z_i/2|$;
expanding the sum of squares gives the stated strictly convex quadratic, which
extends continuously to the endpoints $\tau_{j-1}, \tau_j$ (since
$F_v$ is continuous everywhere: $\lim_{x \to 0^+} (x - \frac{1}{2})^2 = \frac{1}{4} = \lim_{x \to 1^-} (x - \frac{1}{2})^2$).
For~(c), given any $w \in \Z_{>0}^{n-1}$, appending $w_1$ gives $d_n(w, w_1) \ge d_{n-1}(w)$.
\end{proof}

Note that in our standalone checkers (\texttt{check\_kz\_cert*.py}), we verify
$d_n(v^{(n)}) = \Delta_n$ strictly in \texttt{fractions.Fraction} arithmetic by
evaluating all three candidates $\tau_{j-1}, \tau_j, t_0$ on every half-period
cell, recovering both the exact value $\Delta_n$ and the complete set of
attaining times $t^* \in [0, \frac{1}{2}]$ listed in Table~\ref{tab:known-and-new}.

\begin{lemma}[Cauchy--Schwarz relation locking]\label{lem:cs-lock}
Fix a primitive $v^{(n)} \in \Z_{>0}^n$, and let $R \in \Z^{(n-1)\times n}$ be a
matrix of rank $n - 1$ satisfying $R v^{(n)} = 0$ and
$\max_{1 \le r \le n-1} \|R_r\|_2^2 \le \rho_0$, where $R_r$ denotes row $r$ of
$R$. Suppose $v \in \Z_{>0}^n$ is primitive with $\|v\|_2^2 \le A$, and let
$M \in \Z_{>0}$ satisfy
\begin{equation}\label{eq:cs-lock}
  M^2 > \rho_0 A.
\end{equation}
If there exist $c \in (\Z/M\Z)^\times$, signs $\varepsilon \in \{\pm 1\}^n$, and
a permutation $\sigma \in S_n$ such that
\[
  v_j \equiv c \, \varepsilon_j v^{(n)}_{\sigma(j)} \pmod{M} \qquad (1 \le j \le n),
\]
then $v$ is a coordinate permutation of $v^{(n)}$.
\end{lemma}

\begin{proof}
For each $r \in \{1, \dots, n-1\}$, define $r' \in \Z^n$ by
$r'_j := \varepsilon_j R_{r, \sigma(j)}$. Then $\|r'\|_2^2 = \|R_r\|_2^2 \le \rho_0$,
and
\[
  r' \cdot v \equiv c \sum_{j=1}^n \varepsilon_j^2 R_{r,\sigma(j)} v^{(n)}_{\sigma(j)}
    = c \, (R_r \cdot v^{(n)}) = 0 \pmod{M}.
\]
By Cauchy--Schwarz and \eqref{eq:cs-lock},
\[
  |r' \cdot v| \le \|r'\|_2 \|v\|_2 \le \sqrt{\rho_0 A} < M,
\]
so $r' \cdot v = 0$ in $\Z$. The $n - 1$ signed-permuted rows $r'$ are linearly
independent and orthogonal to the vector $w$ with $w_j = \varepsilon_j v^{(n)}_{\sigma(j)}$,
so $v$ is a rational multiple of $w$. Because both $v$ and $v^{(n)}$ are
primitive with strictly positive coordinates, we must have $\varepsilon = (1,\dots,1)$
(or $(-1,\dots,-1)$) and $v_j = v^{(n)}_{\sigma(j)}$ for all $j$.
\end{proof}

\begin{definition}[Signed-permuted line]\label{def:sp-line}
Fix a primitive $v^{(n)} \in \Z_{>0}^n$ and an integer $M \ge 1$. A residue
vector $w \in (\Z/M\Z)^n$ \emph{lies on the signed-permuted line of $v^{(n)}$
modulo $M$} if there exist $c \in (\Z/M\Z)^\times$, signs
$\varepsilon \in \{\pm 1\}^n$, and a permutation $\sigma \in S_n$ such that
$w_j \equiv c\,\varepsilon_j v^{(n)}_{\sigma(j)} \pmod{M}$ for all
$1 \le j \le n$.
\end{definition}

In this language, Lemma~\ref{lem:cs-lock} says that a primitive
$v \in \Z_{>0}^n$ with $\|v\|_2^2 \le A$ whose reduction modulo $M$ lies on the
signed-permuted line of $v^{(n)}$ is a coordinate permutation of $v^{(n)}$ as
soon as $M^2 > \rho_0 A$.

\section{Primal Korkine--Zolotarev Projected-Lattice Bounds}\label{sec:primal-kz}

Let $W \subset \R^n$ be a full-support rational subspace of dimension
$d \in \{1, 2, 3\}$, and set $k := n - d$. Define the squared covolume
$D := \covol(W \cap \Z^n)^2 \in \Z_{>0}$ (for $d = 1$ and primitive
$v \in \Z_{>0}^n$, $D = A = \|v\|_2^2$). Let $P_{W^\perp} : \R^n \to W^\perp$ be
the orthogonal projection onto $W^\perp$. Because $W$ is rational, the projected
lattice $\Gamma := P_{W^\perp}(\Z^n) \subset W^\perp$ is discrete of full rank
$k$, is dual to the slice lattice $W^\perp \cap \Z^n$, and satisfies
\begin{equation}\label{eq:covol-gamma}
  \covol(\Gamma)^2 = \frac{1}{\covol(W^\perp \cap \Z^n)^2} = \frac{1}{\covol(W \cap \Z^n)^2} = \frac{1}{D}
\end{equation}
(since $\Z^n$ is unimodular and $W \cap \Z^n$ is saturated in $\Z^n$; see e.g.\ \cite{Mar03,TZ26}).

Let $(b_1, \dots, b_k)$ be a \emph{Korkine--Zolotarev (KZ)-reduced basis} of
$\Gamma$ \cite{KZ73,LLS90}, with Gram--Schmidt orthogonalization
$(b_1^*, \dots, b_k^*)$, Gram--Schmidt coefficients $\mu_{j,i} \in [-\frac{1}{2}, \frac{1}{2}]$
for $1 \le i < j \le k$, and squared Gram--Schmidt lengths (or \emph{heights})
\[
  h_i := \|b_i^*\|_2^2 > 0 \qquad (1 \le i \le k).
\]
(The certificate files index the heights from $0$; this paper uses $1$-based
subscripts $h_1, \dots, h_k$ throughout.) By \eqref{eq:covol-gamma},
\begin{equation}\label{eq:prod-h}
  \prod_{i=1}^k h_i = \covol(\Gamma)^2 = \frac{1}{D}.
\end{equation}
Every projected tail lattice $\pi_i(\Gamma)$ ($1 \le i \le k$) has shortest
nonzero vector $b_i^*$ of squared norm $h_i$, which forces the following
KZ height inequalities.

\begin{theorem}[KZ height inequalities \cite{KZ73,Sch87,PvZ07,TZ26}]\label{thm:kz-ineqs}
For the squared Gram--Schmidt lengths $h_1, \dots, h_k > 0$ of any KZ-reduced
lattice basis:
\begin{enumerate}[label=\textup{(\alph*)},leftmargin=*]
  \item \textup{(Classical, rank $2$.)} For $1 \le i \le k - 1$,
    \begin{equation}\label{eq:kz-h1}
      3 h_i \le 4 h_{i+1}.
    \end{equation}
  \item \textup{(Classical, rank $3$; \cite{KZ73}, \cite[Lemma~2]{Sch87}.)} For $1 \le i \le k - 2$,
    \begin{equation}\label{eq:kz-h2}
      2 h_i \le 3 h_{i+2}.
    \end{equation}
  \item \textup{(Pendavingh--van~Zwam \cite[Theorems~6.1--6.2]{PvZ07}; \cite[eq.~(19)]{TZ26}.)}
    With positive error terms retained, for all valid consecutive index ranges:
    \begin{equation}\label{eq:pvz-ineqs}
    \begin{aligned}
      25 h_i + 36 h_{i+1} &\le 48 h_{i+2} + \Bigl(40 + \frac{7}{10^6}\Bigr) h_{i+3} && (1 \le i \le k - 3), \\
      5 h_i               &\le 2 h_{i+3} + \Bigl(8 + \frac{3}{10^4}\Bigr) h_{i+4}  && (1 \le i \le k - 4), \\
      4 h_i + 3 h_{i+2}   &\le 4 h_{i+3} + \Bigl(8 + \frac{1}{20000}\Bigr) h_{i+4}  && (1 \le i \le k - 4).
    \end{aligned}
    \end{equation}
\end{enumerate}
\end{theorem}

The error-free analogues of \eqref{eq:pvz-ineqs} are \emph{not} assumed. Recall
that Theorem~A uses only \eqref{eq:kz-h1} for $n = 8, \dots, 13$ and only
\eqref{eq:kz-h1}--\eqref{eq:kz-h2} for $n = 14, 15$; \eqref{eq:pvz-ineqs} is
invoked exclusively in Theorem~B ($n = 16$).

For later reference we name the three sets of height inequalities that occur.
Mode~\textsf{C2} uses \eqref{eq:kz-h1} only ($n = 8, \dots, 13$);
mode~\textsf{C3} uses \eqref{eq:kz-h1} and \eqref{eq:kz-h2} ($n = 14, 15$);
and mode~\textsf{PvZ} uses \eqref{eq:kz-h1}, \eqref{eq:kz-h2}, and
\eqref{eq:pvz-ineqs} ($n = 16$). (In the archive these modes are named
\texttt{h1}, \texttt{h2}, and \texttt{pvz}.)

Next, for each $1 \le r \le k$, choose integer lifts $u_1, \dots, u_r \in \Z^n$
with $P_{W^\perp}(u_i) = b_i$, and let
$W_r := W + \operatorname{span}_{\R}(u_1, \dots, u_r)$. Then $W_r$ is a
full-support rational subspace of dimension $d + r$. Let
$\Gamma_r := \operatorname{span}_{\Z}(b_1, \dots, b_r) \subset W_r \cap W^\perp$,
and let $\rho_r := \max_{x \in \operatorname{span}(\Gamma_r)} \dist(x, \Gamma_r)$
denote the Euclidean covering radius of $\Gamma_r$.

\begin{lemma}[Fiber covering and subspace-cut coupling; cf.\ \cite{TZ26}, Lemma~3.1]\label{lem:fiber-cover}
For every $1 \le r \le k$,
\begin{equation}\label{eq:fiber-cover}
  \beta(W) \le \beta(W_r) + \rho_r^2 \le \frac{k - r}{12} + \rho_r^2.
\end{equation}
In particular:
\begin{enumerate}[label=\textup{(\alph*)},leftmargin=*]
  \item If every full-support rational $(d+1)$-subspace satisfies
    $\beta(W') \le b_{d+1}$, then since $\rho_1^2 = \frac{1}{4} h_1$, we have
    \begin{equation}\label{eq:h1-cut}
      h_1 \ge 4\bigl(\beta(W) - b_{d+1}\bigr).
    \end{equation}
  \item If every full-support rational $(d+2)$-subspace satisfies
    $\beta(W'') \le b_{d+2}$, then
    \begin{equation}\label{eq:d2-cut}
      \rho_2^2 \ge \beta(W) - b_{d+2}.
    \end{equation}
\end{enumerate}
\end{lemma}

\begin{proof}
Pick $z \in \Z^n$ achieving $\dist(c + z, W_r)^2 = \beta(W_r)$. For any
$m \in \Z^r$, the shift $z' = z - \sum_{i=1}^r m_i u_i \in \Z^n$ has the same
component orthogonal to $W_r$, while its component in $W_r \cap W^\perp$ shifts
by $-\sum_{i=1}^r m_i b_i \in \Gamma_r$. Choosing $m$ to minimize this orthogonal
projection puts its squared norm at most $\rho_r^2$. By orthogonality of
$W_r^\perp$ and $W_r \cap W^\perp$,
$\beta(W) \le \dist(c + z', W)^2 \le \beta(W_r) + \rho_r^2$. The second
inequality of \eqref{eq:fiber-cover} is Lemma~\ref{lem:subspace-avg} (since
$n - (d + r) = k - r$), and (a)--(b) follow immediately by substituting
$r = 1$ and $r = 2$.
\end{proof}

\begin{remark}\label{rem:b2-below-avg}
Notice that Lemma~\ref{lem:fiber-cover}(a) for $d = 2$ yields
$h_1 \ge 4(b_2 - b_3)$ whenever $b_2 > b_3$, \emph{even if} $b_2 < (n - 3)/12$:
once the $3$-plane tier establishes $\beta(W_3) \le b_3$ for all full-support
rational $3$-planes, the hypothesis $b_2 > (n-3)/12$ is no longer needed
because $b_3$ directly replaces $(n-3)/12$. This freedom is decisive at both
$n = 15$ ($b_3 = 97/100 < b_2 = 991/1000 < 1$) and $n = 16$
($b_3 = 211/200 < b_2 = 539/500 < 13/12$).
\end{remark}

The covering radii $\rho_r$ are bounded block by block along the Gram--Schmidt
flag (Lemma~\ref{lem:block-bound} below): a singleton block $\{i\}$ contributes
$\frac{1}{4} h_i$, and a block $\{i, i+1\}$ of two adjacent indices contributes
the squared covering radius of a rank-$2$ KZ-reduced lattice with heights
$h_i, h_{i+1}$. We first derive the sharp bound for a single rank-$2$ block.
Here and below, $\rho(\Lambda)$ denotes the Euclidean covering radius of a
lattice $\Lambda$ in its real span.

\begin{proposition}[Sharp nonlinear $2$-dimensional KZ covering bound]\label{prop:phi-bound}
Let $\Lambda_2 \subset \R^2$ be a rank-$2$ KZ-reduced lattice with squared
Gram--Schmidt lengths $h, h' > 0$ (so $t := h'/h \ge \frac{3}{4}$). Then its
squared covering radius satisfies
\begin{equation}\label{eq:phi-bound}
  \rho(\Lambda_2)^2 \le h \, \varphi(t), \qquad
  \varphi(t) := \begin{cases}
    \dfrac{1}{2\bigl(1 + \sqrt{1 - t}\bigr)}, & \tfrac{3}{4} \le t \le 1, \\[8pt]
    \dfrac{1 + t}{4}, & t \ge 1.
  \end{cases}
\end{equation}
Moreover, $\varphi$ is strictly increasing and strictly convex on $[\frac{3}{4}, 1]$,
and implies the linear bound
\begin{equation}\label{eq:tz-linear-2d}
  \rho(\Lambda_2)^2 \le \frac{h + h'}{4} - \frac{5}{12}(h - h')_+
\end{equation}
of \cite[Lemma~3.2]{TZ26}.
\end{proposition}

\begin{proof}
After a rotation, reflection, and rescaling by $h^{-1/2}$, a KZ-reduced basis of
$\Lambda_2$ is $v_1 = (1, 0)$, $v_2 = (\mu, \sqrt{t})$ with
$0 \le \mu \le \frac{1}{2}$ and $\|v_2\|_2^2 = \mu^2 + t \ge 1$. Consider the
triangle $\triangle = (0, v_1, v_2)$, which triangulates a fundamental parallelogram of
$\Lambda_2$ into two congruent copies. Its three pairwise inner products at each
vertex are:
$v_1 \cdot v_2 = \mu \ge 0$,
$(-v_1) \cdot (v_2 - v_1) = 1 - \mu \ge \frac{1}{2} > 0$, and
$(-v_2) \cdot (v_1 - v_2) = t + \mu^2 - \mu \ge 1 - \mu \ge \frac{1}{2} > 0$.
Thus $\triangle$ is non-obtuse, so its circumcenter lies in $\triangle$ and $\rho(\Lambda_2)^2$
is at most the squared circumradius $R^2$ of $\triangle$. By the formula
$R = abc / (4 \operatorname{Area}(\triangle))$ with side lengths squared $1$,
$t + \mu^2$, $t + (1 - \mu)^2$ and area $\frac{1}{2}\sqrt{t}$,
\[
  R^2 = \frac{(t + \mu^2)\bigl(t + (1 - \mu)^2\bigr)}{4t}
      = \frac{1}{4}\left(1 + \frac{(t + \mu^2 - \mu)^2}{t}\right).
\]
Since $t + \mu^2 - \mu \ge \frac{1}{2} > 0$ and $\mu \mapsto \mu^2 - \mu$ is
strictly decreasing on $[0, \frac{1}{2}]$, $R^2$ is maximized at the smallest
admissible $\mu$, namely $\mu_{\min} = \sqrt{\max(0, 1 - t)}$.
\begin{itemize}[leftmargin=*,itemsep=2pt]
  \item If $t \ge 1$, then $\mu_{\min} = 0$ gives $R^2 \le \frac{1 + t}{4}$.
  \item If $\frac{3}{4} \le t < 1$, set $s := \sqrt{1 - t} \in (0, \frac{1}{2}]$,
    so $\mu_{\min} = s$, $t + s^2 = 1$, and $t + (1 - s)^2 = 2(1 - s)$, giving
    \[
      R^2 \le \frac{1 \cdot 2(1 - s)}{4(1 - s^2)} = \frac{1}{2(1 + s)} = \varphi(t).
    \]
\end{itemize}
For $t \in [\frac{3}{4}, 1)$, using $ds/dt = -1/(2s)$, we obtain
\[
  \varphi'(t) = \frac{1}{4 s (1 + s)^2} > 0,
\]
which is strictly decreasing in $s$ and hence strictly increasing in $t$; thus
$\varphi$ is strictly convex on $[\frac{3}{4}, 1]$. Finally, the chord joining
$(\frac{3}{4}, \varphi(\frac{3}{4})) = (\frac{3}{4}, \frac{1}{3})$ to
$(1, \varphi(1)) = (1, \frac{1}{2})$ is
$\frac{1}{3} + \frac{2}{3}(t - \frac{3}{4}) = \frac{1 + t}{4} - \frac{5}{12}(1 - t)$,
so convexity gives \eqref{eq:tz-linear-2d}.
\end{proof}

Notice that $\varphi(\frac{3}{4}) = \frac{1}{3}$ and $\varphi(1) = \frac{1}{2}$,
so \eqref{eq:tz-linear-2d} is exact at the endpoints $t = \frac{3}{4}, 1$, but
noticeably loose in the interior (for example, at $t = 0.84$, $\varphi(0.84) = 5/14 \approx 0.3571$,
whereas the root chord gives $0.3933$, over $10\%$ higher). Remarkably,
parametrizing intervals by rational values of $s = \sqrt{1 - t}$ eliminates all
square roots from the secant inequalities:

\begin{corollary}[Zero-square-root exact rational secants]\label{cor:phi-secant}
Let $0 \le s_{\mathrm{lo}} < s_{\mathrm{hi}} \le \frac{1}{2}$ be rational, and
set $t_{\mathrm{lo}} := 1 - s_{\mathrm{hi}}^2$,
$t_{\mathrm{hi}} := 1 - s_{\mathrm{lo}}^2$, and
\begin{equation}\label{eq:secant-ab}
  \zeta := \frac{1}{2(1 + s_{\mathrm{hi}})(1 + s_{\mathrm{lo}})(s_{\mathrm{hi}} + s_{\mathrm{lo}})},
  \qquad
  \gamma := \frac{1}{2(1 + s_{\mathrm{hi}})} - \zeta \, t_{\mathrm{lo}}.
\end{equation}
Then $\gamma, \zeta \in \Q$, and $\varphi(t) \le \gamma + \zeta t$ holds for all
$t \in [t_{\mathrm{lo}}, t_{\mathrm{hi}}]$---and for all
$t \in [t_{\mathrm{lo}}, \infty)$ when $s_{\mathrm{lo}} = 0$. Consequently, for
$h, h' > 0$ satisfying $h' \ge t_{\mathrm{lo}} h$ (and
$h' \le t_{\mathrm{hi}} h$ when $s_{\mathrm{lo}} > 0$),
\[
  h\,\varphi(h'/h) \le \gamma h + \zeta h';
\]
in particular, a rank-$2$ KZ-reduced lattice whose squared Gram--Schmidt
lengths $h, h'$ lie in this range has squared covering radius at most
$\gamma h + \zeta h'$.
\end{corollary}

\begin{proof}
Since $t_{\mathrm{hi}} - t_{\mathrm{lo}} = s_{\mathrm{hi}}^2 - s_{\mathrm{lo}}^2 = (s_{\mathrm{hi}} - s_{\mathrm{lo}})(s_{\mathrm{hi}} + s_{\mathrm{lo}})$,
the slope of the chord of $\varphi$ across $[t_{\mathrm{lo}}, t_{\mathrm{hi}}]$ is
\[
  \frac{\frac{1}{2(1+s_{\mathrm{lo}})} - \frac{1}{2(1+s_{\mathrm{hi}})}}{t_{\mathrm{hi}} - t_{\mathrm{lo}}}
  = \frac{s_{\mathrm{hi}} - s_{\mathrm{lo}}}{2(1+s_{\mathrm{lo}})(1+s_{\mathrm{hi}})(s_{\mathrm{hi}} - s_{\mathrm{lo}})(s_{\mathrm{hi}} + s_{\mathrm{lo}})}
  = \zeta.
\]
Convexity of $\varphi$ on $[\frac{3}{4}, 1]$ gives
$\varphi(t) \le \gamma + \zeta t$ on $[t_{\mathrm{lo}}, t_{\mathrm{hi}}]$.
When $s_{\mathrm{lo}} = 0$, we have $t_{\mathrm{hi}} = 1$,
$\gamma + \zeta = \frac{1}{2} = \varphi(1)$, and
$\zeta = \frac{1}{2 s_{\mathrm{hi}} (1 + s_{\mathrm{hi}})} \ge \frac{2}{3} > \frac{1}{4}$,
so $\gamma + \zeta t \ge \frac{1 + t}{4} = \varphi(t)$ for all $t \ge 1$ as well.
\end{proof}

We now combine blocks. For $1 \le i \le j \le k$, let $\pi_i$ denote the
orthogonal projection onto $\operatorname{span}(b_1, \dots, b_{i-1})^\perp$,
and put
\[
  \Lambda_{[i,j]} := \pi_i\bigl(\operatorname{span}_{\Z}(b_i, \dots, b_j)\bigr),
  \qquad
  V_{[i,j]} := \operatorname{span}_{\R}(b_i^*, \dots, b_j^*),
\]
so that $\Lambda_{[i,j]}$ is a lattice of rank $j - i + 1$ spanning $V_{[i,j]}$.

\begin{lemma}[Block nearest-plane bound]\label{lem:block-bound}
Let $1 \le r \le k$, and let $\{1, \dots, r\} = I_1 \sqcup \dots \sqcup I_m$ be
a partition into intervals $I_s = \{i_s, \dots, j_s\}$ of consecutive integers.
Then
\[
  \rho_r^2 \le \sum_{s=1}^m \rho\bigl(\Lambda_{[i_s, j_s]}\bigr)^2 .
\]
Moreover, $\rho(\Lambda_{[i,i]})^2 = \frac{1}{4} h_i$, and $\Lambda_{[i,i+1]}$
is a rank-$2$ KZ-reduced lattice with squared Gram--Schmidt lengths
$h_i, h_{i+1}$, so that
$\rho(\Lambda_{[i,i+1]})^2 \le h_i\,\varphi(h_{i+1}/h_i)$ by
Proposition~\ref{prop:phi-bound}.
\end{lemma}

\begin{proof}
Order the blocks so that $i_1 = 1 < i_2 < \dots < i_m$, and write
$V_s := V_{[i_s, j_s]}$, so that
$\operatorname{span}(\Gamma_r) = V_1 \oplus \dots \oplus V_m$ orthogonally. For
$i \in I_s$ we have
$b_i \in \operatorname{span}(b_1, \dots, b_i) \subseteq V_1 \oplus \dots \oplus V_s$,
and the component of $b_i$ in $V_s$ is $\pi_{i_s}(b_i)$. Hence the orthogonal
projection onto $V_s$ maps $\operatorname{span}_{\Z}(b_i : i \in I_s)$ onto
$\Lambda_{[i_s, j_s]}$, and it annihilates $b_i$ for every $i$ in an earlier
block.

Let $x \in \operatorname{span}(\Gamma_r)$. Process the blocks in the order
$s = m, m - 1, \dots, 1$: at step $s$, subtract from $x$ an integer combination
of $\{b_i : i \in I_s\}$ chosen so that the $V_s$-component of the result has
norm at most $\rho(\Lambda_{[i_s, j_s]})$. By the previous paragraph, step $s$
does not change the components in $V_{s'}$ for $s' > s$. After all $m$ steps we
have subtracted an element of $\Gamma_r$, and by Pythagoras the squared norm of
the remainder is at most $\sum_s \rho(\Lambda_{[i_s, j_s]})^2$.

For a singleton, $\Lambda_{[i,i]} = \Z b_i^*$ has covering radius
$\frac{1}{2}\|b_i^*\|_2$. For an adjacent pair, $\Lambda_{[i,i+1]}$ has the
basis $\bigl(b_i^*,\; b_{i+1}^* + \mu_{i+1,i}\, b_i^*\bigr)$ with
$|\mu_{i+1,i}| \le \frac{1}{2}$, and $b_i^*$ is a shortest nonzero vector of
$\pi_i(\Gamma) \supseteq \Lambda_{[i,i+1]}$; thus this basis is KZ-reduced,
with squared Gram--Schmidt lengths $h_i, h_{i+1}$.
\end{proof}

For a threshold $T$ with $\beta(W) > T$ we now record, in one place, every
inequality on the heights that the certificates of Section~\ref{sec:farkas}
use. Put $\omega_0 := 0$, $\omega_1 := \frac{1}{4} h_1$, and
\begin{equation}\label{eq:omega-def}
  \omega_r := \min\Bigl(\omega_{r-1} + \tfrac{1}{4} h_r,\;
     \omega_{r-2} + h_{r-1}\,\varphi\bigl(h_r / h_{r-1}\bigr)\Bigr)
  \qquad (2 \le r \le k).
\end{equation}
By induction on $r$, $\omega_r$ is the minimum, over all partitions of
$\{1, \dots, r\}$ into singletons and pairs of adjacent indices, of the sum of
the block bounds of Lemma~\ref{lem:block-bound}. The $k$ auxiliary quantities
$\omega_1, \dots, \omega_k$ thus replace an enumeration of exponentially many
partitions.

\begin{proposition}[Inequalities satisfied by the heights]\label{prop:kz-system}
Let $W \subset \R^n$ be a full-support rational subspace of dimension
$d \in \{1,2,3\}$, let $k = n - d$, let $h_1, \dots, h_k$ be the squared
Gram--Schmidt lengths of a KZ-reduced basis of $\Gamma = P_{W^\perp}(\Z^n)$, and
define $\omega_1, \dots, \omega_k$ by \eqref{eq:omega-def}. Let $T \in \R$ and
suppose that $\beta(W) > T$. Then:
\begin{enumerate}[label=\textup{(\alph*)},leftmargin=*,itemsep=2pt]
  \item \textup{(Covering bounds.)} For $1 \le r \le k$,
    \begin{equation}\label{eq:dp-lbs}
      \max\Bigl(0,\; T - \frac{k - r}{12}\Bigr) \;\le\; \omega_r
        \;\le\; \frac{1}{4}\sum_{j=1}^r h_j .
    \end{equation}
  \item \textup{(Cuts from higher-dimensional tiers.)} If every full-support
    rational $(d+1)$-subspace $W'$ satisfies $\beta(W') \le b_{d+1}$, then
    $h_1 \ge 4(T - b_{d+1})$. If every full-support rational $(d+2)$-subspace
    $W''$ satisfies $\beta(W'') \le b_{d+2}$, then $\omega_2 \ge T - b_{d+2}$.
  \item \textup{(Linear form with ratio brackets.)} For $1 \le i \le k - 1$,
    let $0 \le s_{\mathrm{lo},i} < s_{\mathrm{hi},i} \le \frac{1}{2}$ be
    rationals, with $t_{\mathrm{lo},i} := 1 - s_{\mathrm{hi},i}^2$,
    $t_{\mathrm{hi},i} := 1 - s_{\mathrm{lo},i}^2$, and $(\gamma_i, \zeta_i)$
    given by \eqref{eq:secant-ab}. If the heights satisfy the \emph{bracket
    conditions}
    \begin{align}
      h_{i+1} - t_{\mathrm{lo}, i} h_i &\ge 0 && (1 \le i \le k - 1), \label{eq:dp-rlo}\\
      t_{\mathrm{hi}, i} h_i - h_{i+1} &\ge 0 && (1 \le i \le k - 1,\; s_{\mathrm{lo}, i} > 0), \label{eq:dp-rhi}
    \end{align}
    then
    \begin{align}
      \omega_{r-1} + \tfrac{1}{4} h_r - \omega_r &\ge 0 && (1 \le r \le k), \label{eq:dp1}\\
      \omega_{r-2} + \gamma_{r-1} h_{r-1} + \zeta_{r-1} h_r - \omega_r &\ge 0 && (2 \le r \le k). \label{eq:dp2}
    \end{align}
    For the \emph{root brackets}
    $(s_{\mathrm{lo},i}, s_{\mathrm{hi},i}) = (0, \frac{1}{2})$ the bracket
    conditions reduce to \eqref{eq:kz-h1} and therefore always hold.
  \item \textup{(Direct form.)} For every $1 \le r \le k$ and every set
    $M \subseteq \{1, \dots, r - 1\}$ containing no two consecutive integers,
    \begin{equation}\label{eq:matching}
      T - \frac{k - r}{12} \;<\; \frac{1}{4}\sum_{i=1}^r h_i
        - \frac{5}{12}\sum_{i \in M} (h_i - h_{i+1}).
    \end{equation}
\end{enumerate}
In addition, the heights satisfy \eqref{eq:prod-h} and the inequalities of
Theorem~\ref{thm:kz-ineqs}.
\end{proposition}

\begin{proof}
(a) By Lemma~\ref{lem:block-bound} and the description of $\omega_r$ as a
minimum over partitions, $\rho_r^2 \le \omega_r$; choosing the first branch of
\eqref{eq:omega-def} at every step gives
$\omega_r \le \frac{1}{4}\sum_{j \le r} h_j$. Lemma~\ref{lem:fiber-cover}
yields
$T < \beta(W) \le \frac{k - r}{12} + \rho_r^2 \le \frac{k - r}{12} + \omega_r$,
and $\omega_r \ge \rho_r^2 \ge 0$.

(b) By Lemma~\ref{lem:fiber-cover}(a),
$h_1 \ge 4(\beta(W) - b_{d+1}) > 4(T - b_{d+1})$; by
Lemma~\ref{lem:fiber-cover}(b),
$\omega_2 \ge \rho_2^2 \ge \beta(W) - b_{d+2} > T - b_{d+2}$.

(c) Inequality \eqref{eq:dp1} is the first branch of \eqref{eq:omega-def} (for
$r = 1$ it is an equality). For \eqref{eq:dp2}, the second branch gives
$\omega_r \le \omega_{r-2} + h_{r-1}\varphi(h_r/h_{r-1})$, and
Corollary~\ref{cor:phi-secant}, applied with the bracket of index $r - 1$,
gives
$h_{r-1}\varphi(h_r/h_{r-1}) \le \gamma_{r-1} h_{r-1} + \zeta_{r-1} h_r$. For
the root brackets, $t_{\mathrm{lo},i} = \frac{3}{4}$ and \eqref{eq:dp-rhi} is
void.

(d) Apply Lemma~\ref{lem:block-bound} to the partition of $\{1, \dots, r\}$
whose pairs are $\{i, i+1\}$, $i \in M$. By \eqref{eq:tz-linear-2d} and
$(x)_+ \ge x$, each pair contributes at most
$\frac{1}{4}(h_i + h_{i+1}) - \frac{5}{12}(h_i - h_{i+1})$, so
$\rho_r^2 \le \frac{1}{4}\sum_{i \le r} h_i - \frac{5}{12}\sum_{i \in M}(h_i - h_{i+1})$;
now combine with Lemma~\ref{lem:fiber-cover} as in~(a).
\end{proof}

\begin{remark}[How the certificates use Proposition~\ref{prop:kz-system}]\label{rem:brackets}
The quantities $\omega_r$ depend only on the heights, not on any choice of
brackets. The brackets in part~(c) are a \emph{case assumption}: a certificate
tree splits the range $[\frac{3}{4}, \infty)$ of each ratio $h_{i+1}/h_i$ into
subintervals, and on the branch belonging to given brackets the point
$(h, \omega)$ satisfies the linear inequalities
\eqref{eq:dp-rlo}--\eqref{eq:dp2} with the secant coefficients of those
brackets. Parts~(a) and~(b) enter as lower bounds
\begin{equation}\label{eq:lb-names}
  h_1 \ge h_{1,\mathrm{lb}}, \qquad
  \omega_r \ge \omega_{\mathrm{lb},r} \quad (1 \le r \le k),
\end{equation}
where $\omega_{\mathrm{lb},r} := \max(0,\, T - \frac{k-r}{12})$, raised at
$r = 2$ to $\max(\omega_{\mathrm{lb},2},\, T - b_{d+2})$ when a certified
cutoff $b_{d+2}$ is available, and where $h_{1,\mathrm{lb}} := 4(T - b_{d+1})$
is present when a certified cutoff $b_{d+1}$ is available. The trees for
$n = 14, 15, 16$ use this formulation, in which only the $2k$ variables
$(h, \omega)$ and roughly $4k$ to $7k$ linear inequalities appear. For
$n = 8, \dots, 13$ the simpler direct form~(d), together with
\eqref{eq:kz-h1}, already suffices with tiny certificate trees.
\end{remark}

\section{Exact Rational Farkas Certificate Trees}\label{sec:farkas}

Fix a tier, that is, a subspace dimension $d \in \{1,2,3\}$ (so $k = n - d$), a
rational threshold $T$, a mode (\textsf{C2}, \textsf{C3}, or \textsf{PvZ}), and
the lower bounds $h_{1,\mathrm{lb}}$ and $\omega_{\mathrm{lb},r}$ of
\eqref{eq:lb-names}. For a target bound $B_{\mathrm{cert}} \in \Z_{>0}$, let
$\mathcal{P}(B_{\mathrm{cert}})$ be the set of all
$x = (h, \omega) \in \R_{>0}^k \times \R_{\ge 0}^k$ such that:
\begin{enumerate}[label=\textup{(P\arabic*)},leftmargin=*,itemsep=1pt]
  \item $h$ satisfies the height inequalities of the mode;
  \item $\omega_r \le \omega_{r-1} + \frac{1}{4} h_r$ for $1 \le r \le k$ (with
    $\omega_0 := 0$), and
    $\omega_r \le \omega_{r-2} + h_{r-1}\,\varphi(h_r/h_{r-1})$ for
    $2 \le r \le k$;
  \item $h_1 \ge h_{1,\mathrm{lb}}$ (if present) and
    $\omega_r \ge \omega_{\mathrm{lb},r}$ for $1 \le r \le k$;
  \item $\prod_{i=1}^k h_i \le 1/B_{\mathrm{cert}}$.
\end{enumerate}
We call the points of $\mathcal{P}(B_{\mathrm{cert}})$ \emph{feasible}. Suppose
that the cutoffs $b_{d+1}$, $b_{d+2}$ entering \eqref{eq:lb-names} (if any) are
valid in the sense of Proposition~\ref{prop:kz-system}(b). If $W$ is a
full-support rational $d$-subspace with $\beta(W) > T$ and
$D = \covol(W \cap \Z^n)^2 \ge B_{\mathrm{cert}}$, then by
Proposition~\ref{prop:kz-system} and \eqref{eq:prod-h} the point $(h, \omega)$
attached to $W$ is feasible. A certificate tree proves that every feasible
point has $\prod_{i=1}^k h_i \ge 1/B_{\mathrm{cert}}$; applied to such a $W$,
this gives $1/D \ge 1/B_{\mathrm{cert}}$, and hence $D \le B_{\mathrm{cert}}$
for every full-support rational $d$-subspace with $\beta(W) > T$.

\subsection{Global box bounds and tightening}\label{sec:box-bounds}
Define the classical KZ tail factors $c_0, \dots, c_{k-1} \in \Q_{>0}$ by
$c_0 = 1$ and $c_s = \frac{3}{4} c_{s-1}$ in mode~\textsf{C2}, or
$c_s = \max(\frac{3}{4} c_{s-1}, \frac{2}{3} c_{s-2})$ ($s \ge 2$) in modes~\textsf{C3} and
\textsf{PvZ}. Then every feasible $h$ satisfies $h_{i+s} \ge c_s h_i$ for $s \ge 0$.
\begin{itemize}[leftmargin=*,itemsep=2pt]
  \item \textbf{Initial global lower bounds $L_i > 0$.} From
    $\frac{1}{4}\sum_{j=1}^i h_j \ge \omega_i \ge \omega_{\mathrm{lb}, i}$ and
    $h_j \le h_i / c_{i - j}$, whenever $\omega_{\mathrm{lb}, i} > 0$ we have
    $h_i \ge 4 \omega_{\mathrm{lb}, i} / \sum_{s=0}^{i-1} c_s^{-1}$ (rounded down to
    a multiple of $10^{-4}$ to keep rational denominators small). Propagating
    $h_1 \ge h_{1,\mathrm{lb}}$, $h_{i+1} \ge \frac{3}{4} h_i$, and (in modes \textsf{C3} and \textsf{PvZ})
    $h_{i+2} \ge \frac{2}{3} h_i$ gives strictly positive $L_1, \dots, L_k \in \Q_{>0}$.
  \item \textbf{Tail upper bounds $U_j$.} Any point with $h_i \ge L_i$ and
    $\prod_{i=1}^k h_i \le 1/B_{\mathrm{cert}}$ obeys
    \[
      \Bigl(\prod_{i < j} L_i\Bigr)\Bigl(\prod_{s=0}^{k-j} c_s\Bigr) h_j^{k-j+1}
        \le \prod_{i=1}^k h_i \le \frac{1}{B_{\mathrm{cert}}},
    \]
    yielding an exact rational upper bound $U_j$ computed by integer binary
    search for $\lceil q^{1/(k-j+1)} \rceil$ at scale $100$ (verified directly by
    exact integer exponentiation $U_j^{k-j+1} \ge q$), followed by backward
    propagation $U_j \le \frac{4}{3} U_{j+1}$ and $U_j \le \frac{3}{2} U_{j+2}$.
  \item \textbf{Local tightening.} Inside any sub-box $[L, U]$
    with ratio brackets $[s_{\mathrm{lo}}, s_{\mathrm{hi}}]$, we propagate up to
    three rounds of $h_{i+1} \ge t_{\mathrm{lo}, i} h_i$,
    $h_{i+1} \le t_{\mathrm{hi}, i} h_i$ (when $s_{\mathrm{lo}, i} > 0$),
    $h_{i+2} \ge \frac{2}{3} h_i$, tail upper bounds $U_j$, and (at $n = 16$)
    the direct product upper bound
    $h_i \le L_i / \bigl(B_{\mathrm{cert}} \prod_{j=1}^k L_j\bigr)$, rounding
    outward to denominator $10^5$ whenever a denominator exceeds $10^6$ so that
    bit-lengths remain tiny while soundness is strictly preserved.
\end{itemize}

\subsection{Exact rational logarithms}
For any rational $m \in [\frac{2}{3}, \frac{4}{3}]$, setting
$z := (m - 1)/(m + 1)$ gives $|z| \le \frac{1}{5}$ and
\[
  \ln m = 2 \sum_{j=0}^{\infty} \frac{z^{2j+1}}{2j+1}.
\]
Truncating after $t$ terms leaves a remainder bounded in absolute value by
\[
  \operatorname{rem}(z, t) := \frac{2 |z|^{2t+1}}{(2t+1)(1 - z^2)} \in \Q_{\ge 0}.
\]
Applying this to $2 = (\frac{4}{3})^2 \cdot \frac{9}{8}$ yields exact rational
brackets for $\ln 2$, and scaling any $x \in \Q_{>0}$ by $2^e$ into
$[\frac{2}{3}, \frac{4}{3}]$ yields exact rationals
$\ln_{\mathrm{lo}}(x) \le \ln x \le \ln_{\mathrm{hi}}(x)$ (with $t = 14$ or
$16$, error $< 10^{-20}$).

\subsection{Certificate tree node types and soundness}
Every certificate tree is a finite rooted tree whose nodes carry only witness
data (dual multipliers $y \ge 0$ and split points); the standalone verifier
independently re-derives the tightened box of every node from that of its
parent. Each node carries a box $[L', U']$ for $h$ and one bracket
$[s_{\mathrm{lo},i}, s_{\mathrm{hi},i}]$ for each ratio $h_{i+1}/h_i$; at the
root these are the global bounds of Section~\ref{sec:box-bounds} and the root
brackets $[0, \frac{1}{2}]$. The \emph{region} of a node is the set of feasible
points with $h \in [L', U']$ whose ratios satisfy the bracket conditions
\eqref{eq:dp-rlo}--\eqref{eq:dp-rhi}. On this region
$\omega_{\mathrm{lb},r} \le \omega_r \le \omega_{\mathrm{ub},r} := \frac{1}{4}\sum_{j \le r} U'_j$
by \textup{(P2)} and \textup{(P3)}, and, by Corollary~\ref{cor:phi-secant},
every point satisfies the homogeneous linear system
\begin{equation}\label{eq:node-system}
  \Psi x \ge 0
\end{equation}
consisting of \eqref{eq:dp-rlo}--\eqref{eq:dp2} for the brackets of the node,
together with the height inequalities of the mode. We write
$L_{\mathrm{all}} := (L', \omega_{\mathrm{lb}})$ and
$U_{\mathrm{all}} := (U', \omega_{\mathrm{ub}})$ for the resulting box in
$\R^{2k}$.

\begin{proposition}[Soundness of Farkas certificate trees]\label{prop:farkas-sound}
Suppose every node of the tree is of one of the following seven verified types,
where $[L_{\mathrm{all}}, U_{\mathrm{all}}]$ and $\Psi$ are the box and the
system of the node:
\begin{enumerate}[label=\textup{(\arabic*)},leftmargin=*,itemsep=2pt]
  \item \texttt{E} (empty box): $L'_i > U'_i$ for some $i$, or
    $\omega_{\mathrm{lb}, r} > \omega_{\mathrm{ub}, r}$ for some $r$.
  \item \texttt{C} (corner): $L'_i > 0$ for all $i$ and
    $B_{\mathrm{cert}} \prod_{i=1}^k L'_i \ge 1$.
  \item \texttt{I} (infeasible): a sparse rational vector $y \ge 0$ such
    that $g := \Psi^\top y$ satisfies
    \[
      \sum_{c=1}^{2k} \max(g_c L_{\mathrm{all}, c},\; g_c U_{\mathrm{all}, c}) < 0.
    \]
  \item \texttt{S} (secant): exact lower bounds
    $\ell_i := \ln_{\mathrm{lo}}(L'_i)$ and $u_i := \ln_{\mathrm{lo}}(U'_i)$,
    chord slopes $\chi_i := (u_i - \ell_i)/(U'_i - L'_i)$ (or $0$ if
    $U'_i = L'_i$), intercept
    $\chi_0 := \sum_{i=1}^k (\ell_i - \chi_i L'_i)$, and a sparse rational
    vector $y \ge 0$ such that, setting
    $\tilde\chi := (\chi_1, \dots, \chi_k, 0, \dots, 0) \in \Q^{2k}$ and
    $\delta := \tilde\chi - \Psi^\top y$,
    \[
      \chi_0 + \sum_{c=1}^{2k} \min(\delta_c L_{\mathrm{all}, c},\; \delta_c U_{\mathrm{all}, c})
        \ge -\ln_{\mathrm{lo}}(B_{\mathrm{cert}}).
    \]
  \item \texttt{L} (lower-bound tightening, used at $n = 16$): a list of
    triples $(i, \lambda_i, y^{(i)})$ with $\lambda_i > L'_i$ and
    $y^{(i)} \ge 0$ such that, setting
    $\delta^{(i)} := e_i - \Psi^\top y^{(i)}$,
    $\sum_{c=1}^{2k} \min(\delta^{(i)}_c L_{\mathrm{all}, c},\; \delta^{(i)}_c U_{\mathrm{all}, c}) \ge \lambda_i$,
    together with a single verified child in which each such $L'_i$ is
    replaced by $\lambda_i$.
  \item \texttt{R} (ratio split): an index $i \in \{1,\dots,k-1\}$ and a
    rational $s_{\mathrm{mid}}$ with
    $s_{\mathrm{lo}, i} < s_{\mathrm{mid}} < s_{\mathrm{hi}, i}$, with two
    verified children having the brackets
    $[s_{\mathrm{lo}, i}, s_{\mathrm{mid}}]$ and
    $[s_{\mathrm{mid}}, s_{\mathrm{hi}, i}]$ for the ratio $h_{i+1}/h_i$.
  \item \texttt{B} (box split): an index $i \in \{1,\dots,k\}$ and a rational
    $m$ with $L'_i < m < U'_i$, with two verified children having
    $h_i \in [L'_i, m]$ and $h_i \in [m, U'_i]$.
\end{enumerate}
Then every feasible point satisfies
$\prod_{i=1}^k h_i \ge 1/B_{\mathrm{cert}}$. Consequently, if the cutoffs
entering \eqref{eq:lb-names} are valid, then $D \le B_{\mathrm{cert}}$ for
every full-support rational $d$-subspace $W$ with $\beta(W) > T$.
\end{proposition}

\begin{proof}
We show, by induction from the leaves to the root, that every point $x$ in the
region of a node satisfies $\prod h_i \ge 1/B_{\mathrm{cert}}$. The tightening
steps of Section~\ref{sec:box-bounds} discard no point of a node's region; in
particular, the region of the root is all of $\mathcal{P}(B_{\mathrm{cert}})$.

For \texttt{E}, the region is empty. For \texttt{C}, $h_i \ge L'_i > 0$ gives
$\prod h_i \ge \prod L'_i \ge 1/B_{\mathrm{cert}}$. For \texttt{I}, a point $x$
of the region would satisfy
$0 \le y^\top \Psi x = g^\top x \le \sum_c \max(g_c L_{\mathrm{all},c}, g_c U_{\mathrm{all},c}) < 0$,
so the region is empty. For \texttt{S}, concavity of $\ln$ on $[L'_i, U'_i]$
implies that for $h_i = (1-\theta) L'_i + \theta U'_i$ ($\theta \in [0,1]$),
\[
  \ln h_i \ge (1-\theta) \ln L'_i + \theta \ln U'_i
          \ge (1-\theta) \ell_i + \theta u_i
          = \ell_i + \chi_i (h_i - L'_i),
\]
so
$\sum_{i=1}^k \ln h_i \ge \chi_0 + \tilde\chi^\top x \ge \chi_0 + (\tilde\chi - \Psi^\top y)^\top x \ge -\ln_{\mathrm{lo}}(B_{\mathrm{cert}}) \ge -\ln B_{\mathrm{cert}}$
(since $y^\top \Psi x \ge 0$ and
$\ln_{\mathrm{lo}}(B_{\mathrm{cert}}) \le \ln B_{\mathrm{cert}}$). For
\texttt{L}, $h_i = e_i^\top x \ge (e_i - \Psi^\top y^{(i)})^\top x \ge \lambda_i$
for every $x$ in the region, so the region is contained in that of the child.
For \texttt{B}, the boxes of the two children cover that of the parent. For
\texttt{R}, the ratio $h_{i+1}/h_i$ of a point of the parent's region lies in
$[1 - s_{\mathrm{hi},i}^2,\; 1 - s_{\mathrm{lo},i}^2]$ (or in
$[1 - s_{\mathrm{hi},i}^2, \infty)$ when $s_{\mathrm{lo},i} = 0$), which is
the union of the corresponding ranges for the two children; hence the regions
of the children cover that of the parent, and on each of them the child's own
system \eqref{eq:node-system} holds, as noted before the proposition. The
final assertion was shown at the beginning of this section.
\end{proof}

\begin{remark}[Direct form; untrusted generation]\label{rem:dual-split}
For $n = 8, \dots, 13$ (direct form) there are no variables $\omega_r$: the
certificates involve only the heights $h$, constrained by \eqref{eq:kz-h1},
the cut $h_1 \ge h_{1,\mathrm{lb}}$ (if present), and the rows
\eqref{eq:matching}, and the trees contain no nodes of the types \texttt{C},
\texttt{R}, or \texttt{L} (Table~\ref{tab:farkas-trees}).
Proposition~\ref{prop:farkas-sound} applies with $x = h$ once each
inhomogeneous row $a \cdot h \ge \tau$ of \eqref{eq:matching} is written as
$a \cdot h - \tau x_0 \ge 0$ with an extra coordinate $x_0$ whose box is
$[1, 1]$.

Floating-point linear programming (SciPy's HiGHS solver) is used \emph{only}
while generating the trees, to suggest dual multipliers (which are then
rounded to rationals) and split points; it plays no role in verification. The
heuristics used to choose the splits are described in the \texttt{README} of
the archive.
\end{remark}

Table~\ref{tab:farkas-trees} catalogs all $21$ verified Farkas certificate trees
across $n = 8, \dots, 16$ ($44{,}576$ leaves total).

\begin{table}[ht]
\centering
\caption{All $21$ exact rational Farkas certificate trees ($44{,}576$ leaves in
  total), verified in pure-stdlib Python with zero floating-point decisions.
  \textup{3P}, \textup{2P}, and \textup{1D} denote the $3$-plane, $2$-plane,
  and $1$-dimensional (line) tiers, with thresholds $T = b_3$, $b_2$, $T_n'$
  and certified bounds
  $B_{\mathrm{cert}} = D_{3,\mathrm{cert}}$, $D_{2,\mathrm{cert}}$,
  $A_{\mathrm{cert}}$ respectively; $k = n - d$ is the rank of the projected
  lattice. Modes \textsf{C2}, \textsf{C3}, \textsf{PvZ} are as in
  Section~\ref{sec:primal-kz}; ``$+\varphi$'' marks trees whose certificates
  use the refined secants of Corollary~\ref{cor:phi-secant}. Leaves are of the
  types \texttt{S}, \texttt{I}, \texttt{E}, \texttt{C}; the columns \texttt{R}
  and \texttt{L} count internal nodes of those types.}
\label{tab:farkas-trees}
{\scriptsize\setlength{\tabcolsep}{3.5pt}
\begin{tabular}{@{}r l r l r r r r r r r r@{}}
\toprule
$n$ & Tier & $k$ & Mode & $B_{\mathrm{cert}}$ & Leaves & \texttt{S} & \texttt{I} & \texttt{E} & \texttt{C} & \texttt{R} & \texttt{L} \\
\midrule
8  & 2P ($b_2 = 23/50$)      & 6  & \textsf{C2}           & $3{,}000$        & $1$      & $1$      & $0$   & $0$   & $0$ & $0$     & $0$ \\
8  & 1D ($T_8'$)             & 7  & \textsf{C2}           & $40{,}000$       & $57$     & $57$     & $0$   & $0$   & $0$ & $0$     & $0$ \\
9  & 2P ($b_2 = 53/100$)     & 7  & \textsf{C2}           & $12{,}000$       & $5$      & $5$      & $0$   & $0$   & $0$ & $0$     & $0$ \\
9  & 1D ($T_9'$)             & 8  & \textsf{C2}           & $100{,}000$      & $95$     & $92$     & $1$   & $2$   & $0$ & $0$     & $0$ \\
10 & 2P ($b_2 = 3/5$)        & 8  & \textsf{C2}           & $38{,}000$       & $101$    & $100$    & $1$   & $0$   & $0$ & $0$     & $0$ \\
10 & 1D ($T_{10}'$)          & 9  & \textsf{C2}           & $160{,}000$      & $431$    & $400$    & $30$  & $1$   & $0$ & $0$     & $0$ \\
11 & 2P ($b_2 = 17/25$)      & 9  & \textsf{C2}           & $170{,}000$      & $180$    & $179$    & $1$   & $0$   & $0$ & $0$     & $0$ \\
11 & 1D ($T_{11}'$)          & 10 & \textsf{C2}           & $1{,}800{,}000$  & $639$    & $589$    & $50$  & $0$   & $0$ & $0$     & $0$ \\
12 & 2P ($b_2 = 19/25$)      & 10 & \textsf{C2}           & $1{,}000{,}000$  & $240$    & $217$    & $23$  & $0$   & $0$ & $0$     & $0$ \\
12 & 1D ($T_{12}'$)          & 11 & \textsf{C2}           & $14{,}500{,}000$ & $894$    & $843$    & $49$  & $2$   & $0$ & $0$     & $0$ \\
13 & 2P ($b_2 = 21/25$)      & 11 & \textsf{C2}           & $13{,}000{,}000$ & $117$    & $69$     & $48$  & $0$   & $0$ & $0$     & $0$ \\
13 & 1D ($T_{13}'$)          & 12 & \textsf{C2}           & $110{,}000{,}000$& $1{,}737$& $1{,}434$& $296$ & $7$   & $0$ & $0$     & $0$ \\
\midrule
14 & 3P ($b_3 = 9/10$)       & 11 & \textsf{C3}           & $800{,}000$      & $10$     & $10$     & $0$   & $0$   & $0$ & $0$     & $0$ \\
14 & 2P ($b_2 = 23/25$)      & 12 & \textsf{C3}           & $8{,}500{,}000$  & $67$     & $67$     & $0$   & $0$   & $0$ & $0$     & $0$ \\
14 & 1D ($T_{14}'$)          & 13 & \textsf{C3}+$\varphi$ & $95{,}000{,}000$ & $7{,}122$& $6{,}989$& $63$  & $67$  & $3$ & $22$    & $0$ \\
15 & 3P ($b_3 = 97/100$)     & 12 & \textsf{C3}+$\varphi$ & $1{,}680{,}000$  & $283$    & $269$    & $11$  & $3$   & $0$ & $4$     & $0$ \\
15 & 2P ($b_2 = 991/1000$)   & 13 & \textsf{C3}+$\varphi$ & $19{,}000{,}000$ & $614$    & $608$    & $6$   & $0$   & $0$ & $12$    & $0$ \\
15 & 1D ($T_{15}'$)          & 14 & \textsf{C3}+$\varphi$ & $220{,}000{,}000$& $890$    & $874$    & $15$  & $1$   & $0$ & $5$     & $0$ \\
\midrule
16 & 3P ($b_3 = 211/200$)    & 13 & \textsf{PvZ}+$\varphi$& $3{,}800{,}000$  & $1{,}665$& $1{,}639$& $19$  & $7$   & $0$ & $904$   & $1$ \\
16 & 2P ($b_2 = 539/500$)    & 14 & \textsf{PvZ}+$\varphi$& $39{,}000{,}000$ & $4{,}938$& $4{,}852$& $59$  & $27$  & $0$ & $2{,}686$& $1$ \\
16 & 1D ($T_{16}'$)          & 15 & \textsf{PvZ}+$\varphi$& $750{,}000{,}000$& $24{,}490$&$23{,}623$&$490$ & $377$ & $0$ & $13{,}705$& $6$ \\
\bottomrule
\end{tabular}}
\end{table}

\section{The Modular Prime-Divisibility Sieve and the Proof of Theorems~A and~B}\label{sec:sieve}

\subsection{The sphere GCD rule}
The binary-lifting sieve relies on discarding lifts where $n - 1$ coordinates
are simultaneously divisible by a fixed power of $2$.

\begin{lemma}[Sphere GCD rule]\label{lem:sphere-gcd}
Let $w \in (\Z \setminus \{0\})^n$, let $g \ge 2$ be a power of $2$, and suppose
that $g \mid w_j$ for all $j \ne i_0$, while $w_{i_0}$ is odd. Then
\[
  d_n(w) \le \Delta_{n-1} + \frac{1}{4 g^2}.
\]
\end{lemma}

\begin{proof}
Write $w_j = g q_j$ with $q_j \in \Z \setminus \{0\}$ for $j \ne i_0$. Since
$\normZ{-x - \frac{1}{2}} = \normZ{x - \frac{1}{2}}$, choose $\tau \in \R$ with
$\sum_{j \ne i_0} \normZ{\tau q_j - \frac{1}{2}}^2 \le \Delta_{n-1}$. For each
$m \in \{0, 1, \dots, g - 1\}$, set $t_m := (\tau + m)/g$. Then
$t_m w_j = \tau q_j + m q_j \equiv \tau q_j \pmod{1}$ for every $j \ne i_0$,
while $t_m w_{i_0} = \tau w_{i_0}/g + m w_{i_0}/g$. Because
$\gcd(w_{i_0}, g) = 1$, the points $t_m w_{i_0} \bmod 1$ visit a full coset of
$\frac{1}{g}\Z / \Z$, whose spacing is $1/g$. Thus some $m$ achieves
$\normZ{t_m w_{i_0} - \frac{1}{2}} \le \frac{1}{2g}$, and hence
$d_n(w) \le F_w(t_m) \le \Delta_{n-1} + \frac{1}{4 g^2}$.
\end{proof}

\subsection{Orbits, lifts, and the binary-lifting theorem}
For an odd prime $p$ and a threshold $T \in \Q_{>0}$, let
$G_p := \F_p^\times \times (\{\pm 1\}^n \rtimes S_n)$
act on $(\F_p^\times)^n$ by global scaling, coordinate sign flips, and
coordinate permutations. (The scalar $-1$ acts as the sign flip of all
coordinates, so only the class of the scalar in $\F_p^\times / \{\pm 1\}$
matters for the orbits.) This action preserves the multiset of values
$\{F_w(a/p) : 1 \le a \le (p-1)/2\}$. Let $\mathcal{O}_p(T)$ be a set of
representatives for the $G_p$-orbits of vectors $w \in (\F_p^\times)^n$
satisfying $F_w(a/p) > T$ for all $1 \le a \le (p-1)/2$.

Throughout this section, $l$ and $l_0$ denote powers of $2$ that are at least
$2$. Note that $F_w(a/M)$ is well defined for a residue vector
$w \in (\Z/M'\Z)^n$ whenever $M \mid M'$. For
$\mathrm{orb} \in \mathcal{O}_p(T)$ and a power of $2$ denoted
$g_{\min} \ge 2$, define the \emph{primitive surviving fiber}
$F_{l}^{\mathrm{prim}}(\mathrm{orb}; T, g_{\min}) \subseteq (\Z/lp\Z)^n$ to be
the set of residue vectors $w' \bmod lp$ such that:
\begin{enumerate}[label=\textup{(\roman*)},leftmargin=*,itemsep=1pt]
  \item $w' \equiv \mathrm{orb} \pmod{p}$;
  \item $w'$ is not all-even (i.e.\ $w' \not\equiv 0 \pmod{2}$);
  \item if $g_{\min} \mid l$, then at most $n - 2$ entries of $w'$ are
    divisible by $g_{\min}$;
  \item for every power of two $l'$ with $2 \le l' \le l$ and every odd
    integer $a$ with $1 \le a < l' p / 2$, we have $F_{w'}(a/(l' p)) > T$
    (note that $F_{w'}(a/(l' p)) = F_{w'}(1 - a/(l' p))$).
\end{enumerate}
We call the elements of $F_{l}^{\mathrm{prim}}(\mathrm{orb}; T, g_{\min})$ the
\emph{surviving lifts} of $\mathrm{orb}$ modulo $lp$. They are computed level
by level, since every surviving lift modulo $2lp$ reduces to a surviving lift
modulo $lp$.

\begin{theorem}[Binary lifting: counting for planes, locking for lines]\label{thm:dplane-counting}
Let $g_{\min} \ge 2$ be a power of $2$, and let $p$ be an odd prime.
\begin{enumerate}[label=\textup{(\alph*)},leftmargin=*,itemsep=3pt]
  \item \textup{($d$-planes.)} Let $d \ge 2$, $n \ge d + 2$, and $p \ge n$, and
    let $b_d$ satisfy $\Delta_{n-1} + \frac{1}{4 g_{\min}^2} \le b_d$. Suppose
    that for every $\mathrm{orb} \in \mathcal{O}_p(b_d)$ there exists $l$ such
    that
    \begin{equation}\label{eq:dplane-thr}
      \bigl|F_{l}^{\mathrm{prim}}(\mathrm{orb}; b_d, g_{\min})\bigr|
        < (2^d - 1) \Bigl(\frac{l}{2}\Bigr)^{d}.
    \end{equation}
    Then every full-support rational $d$-subspace $W \subset \R^n$ with
    $\beta(W) > b_d$ and $\Z$-basis matrix $B \in \Z^{n \times d}$ of
    $W \cap \Z^n$ satisfies $p \mid \prod_{i=1}^n g_i$, where
    $g_i := \gcd(B_{i,1}, \dots, B_{i,d}) \ge 1$.
  \item \textup{(Lines.)} Let $v^{(n)}$, $R$, and $\rho_0$ be as in
    Lemma~\ref{lem:cs-lock}, let $A > 0$, and let $T$ satisfy
    $\Delta_{n-1} + \frac{1}{4 g_{\min}^2} \le T$. Suppose that for every
    $\mathrm{orb} \in \mathcal{O}_p(T)$ there exist $l_0 \le l$ with
    $(lp)^2 > \rho_0 A$ and a set
    $X(\mathrm{orb}) \subseteq F_{l_0}^{\mathrm{prim}}(\mathrm{orb}; T, g_{\min})$
    such that:
    \begin{enumerate}[label=\textup{(b\arabic*)},leftmargin=*,itemsep=1pt]
      \item every element of $F_{l}^{\mathrm{prim}}(\mathrm{orb}; T, g_{\min})$
        whose reduction modulo $l_0 p$ does not belong to $X(\mathrm{orb})$
        lies on the signed-permuted line of $v^{(n)}$ modulo $lp$
        (Definition~\ref{def:sp-line});
      \item if $v \in \Z_{>0}^n$ is primitive and
        $(u\,\varepsilon_i v_{\sigma(i)})_{1 \le i \le n} \bmod l_0 p$ belongs
        to $X(\mathrm{orb})$ for some integer $u$ coprime to $l_0 p$, signs
        $\varepsilon \in \{\pm 1\}^n$, and $\sigma \in S_n$, then
        $d_n(v) \le T$.
    \end{enumerate}
    Then every primitive $v \in \Z_{>0}^n$ with $d_n(v) > T$,
    $\|v\|_2^2 \le A$, and $p \nmid \prod_{i=1}^n v_i$ is a coordinate
    permutation of $v^{(n)}$.
\end{enumerate}
\end{theorem}

In every application of part~(b) but one, $X(\mathrm{orb}) = \emptyset$ and
\textup{(b2)} is void; the exception is treated in Section~\ref{sec:p23}.

\begin{proof}
\emph{Lifting step.} Let $w \in (\Z \setminus \{0\})^n$ be not all-even, with
$p \nmid w_i$ for all $i$ and $d_n(w) > T$, where
$\Delta_{n-1} + \frac{1}{4 g_{\min}^2} \le T$. Since
$F_w(a/p) \ge d_n(w) > T$ for all $a$, the reduction $w \bmod p$ lies in the
$G_p$-orbit of some $\mathrm{orb} \in \mathcal{O}_p(T)$: there are
$c \in \{1, \dots, (p-1)/2\}$, $\varepsilon \in \{\pm 1\}^n$, and
$\sigma \in S_n$, depending only on $w \bmod p$, with
$c\,\varepsilon_i w_{\sigma(i)} \equiv \mathrm{orb}_i \pmod{p}$ for all $i$.
Given $l$, use the Chinese Remainder Theorem to pick $u \in \Z$ with
$u \equiv c \pmod{p}$ and $u \equiv 1 \pmod{l}$, and define
$w' \in (\Z/lp\Z)^n$ by $w'_i := u\,\varepsilon_i w_{\sigma(i)} \bmod lp$. We
claim that $w' \in F_{l}^{\mathrm{prim}}(\mathrm{orb}; T, g_{\min})$:
\begin{itemize}[leftmargin=*,itemsep=1pt]
  \item $w' \equiv \mathrm{orb} \pmod{p}$ by the choice of $u$, and $w'$ is
    not all-even because $u$ is odd and $w$ is not all-even.
  \item Suppose $g_{\min} \mid l$. Since $u$ is odd, the entries of $w'$
    divisible by $g_{\min}$ correspond bijectively to those of $w$. If at
    least $n - 1$ entries of $w$ were divisible by $g_{\min}$, then, $w$ being
    not all-even, exactly $n - 1$ would be, and the remaining entry would be
    odd; Lemma~\ref{lem:sphere-gcd} would then give
    $d_n(w) \le \Delta_{n-1} + \frac{1}{4 g_{\min}^2} \le T$, a contradiction.
  \item For every power of two $l' \mid l$ and every odd $a$, since
    $\normZ{-x - \frac{1}{2}} = \normZ{x - \frac{1}{2}}$ we have
    $F_{w'}(a/(l' p)) = F_w(a u / (l' p)) \ge d_n(w) > T$.
\end{itemize}

\emph{Part~\textup{(a)}.} Suppose for contradiction that $p \nmid g_i$ for
every $i \in \{1, \dots, n\}$. Then each linear form $B_i \cdot x \bmod p$ is
nonzero on $\F_p^d$ and vanishes on a hyperplane in $\PP^{d-1}(\F_p)$ of size
$(p^{d-1} - 1)/(p - 1)$. Since $p \ge n$,
\[
  p^d - 1 = p(p^{d-1} - 1) + (p - 1) > n(p^{d-1} - 1),
\]
so $|\PP^{d-1}(\F_p)| = (p^d - 1)/(p - 1) > n (p^{d-1} - 1)/(p - 1)$. Hence
there exists $x_0 \in \Z^d$ such that $w_0 := B x_0 \in W \cap \Z^n$ has
$w_{0, i} \not\equiv 0 \pmod{p}$ for all $i$. Note that
$d_n(w) \ge \beta(W) > b_d$ for every $w \in W \cap \Z^n$ with nonzero
entries. Let $\mathrm{orb} \in \mathcal{O}_p(b_d)$, $c$, $\varepsilon$, and
$\sigma$ be attached to $w_0 \bmod p$ as in the lifting step (with $T = b_d$),
let $l$ satisfy \eqref{eq:dplane-thr} for this orbit, and fix $u$ as above.

There are precisely $l^d - (l/2)^d = (2^d - 1)(l/2)^d$ tuples
$x_1 \in (\Z/l\Z)^d$ that are not divisible by $2$. For each such $x_1$, choose
$x \in \Z^d$ with $x \equiv x_0 \pmod{p}$ and $x \equiv x_1 \pmod{l}$, and set
$w := B x \in W \cap \Z^n$. Then $w \equiv w_0 \pmod{p}$, so $p \nmid w_i$ and
in particular $w_i \ne 0$ for all $i$. Because $B$ is a $\Z$-basis of the
\emph{saturated} lattice $W \cap \Z^n$, the map $x_1 \mapsto B x_1 \bmod l$ is
injective (if $B(x - \tilde{x}) \in l \Z^n$, then
$l^{-1} B(x - \tilde{x}) \in W \cap \Z^n = B \Z^d$, so
$x \equiv \tilde{x} \pmod{l}$); the same argument with $2$ in place of $l$
shows that $w$ is not all-even. By the lifting step, the vectors
$w' = (u\,\varepsilon_i w_{\sigma(i)} \bmod lp)_i$ therefore form
$(2^d - 1)(l/2)^d$ pairwise distinct elements of
$F_{l}^{\mathrm{prim}}(\mathrm{orb}; b_d, g_{\min})$, contradicting
\eqref{eq:dplane-thr}.

\emph{Part~\textup{(b)}.} Let $v \in \Z_{>0}^n$ be primitive with
$d_n(v) > T$, $\|v\|_2^2 \le A$, and $p \nmid \prod v_i$. Being primitive, $v$
is not all-even. Apply the lifting step to $w = v$, with $l_0 \le l$ and
$X(\mathrm{orb})$ the data attached to the resulting orbit: the vector
$w' = (u\,\varepsilon_i v_{\sigma(i)} \bmod lp)_i$ belongs to
$F_{l}^{\mathrm{prim}}(\mathrm{orb}; T, g_{\min})$, and $u$ is coprime to
$lp$. By~\textup{(b2)} and $d_n(v) > T$, the reduction of $w'$ modulo $l_0 p$
does not belong to $X(\mathrm{orb})$, so by~\textup{(b1)} there are
$c' \in (\Z/lp\Z)^\times$, $\varepsilon' \in \{\pm 1\}^n$, and
$\sigma' \in S_n$ with
$u\,\varepsilon_i v_{\sigma(i)} \equiv c' \varepsilon'_i v^{(n)}_{\sigma'(i)} \pmod{lp}$
for all $i$. Since $u$ is a unit modulo $lp$, this says that $v \bmod lp$ lies
on the signed-permuted line of $v^{(n)}$, and Lemma~\ref{lem:cs-lock} with
$M = lp$ shows that $v$ is a coordinate permutation of $v^{(n)}$.
\end{proof}

\subsection{Cauchy--Binet product bounds for \texorpdfstring{$2$}{2}-planes and \texorpdfstring{$3$}{3}-planes}
We next convert divisibility of $\prod_{i=1}^n g_i$ into a contradiction against
$D = \covol(W \cap \Z^n)^2 \le D_{d, \mathrm{cert}}$.

\begin{proposition}[$2$-plane Cauchy--Binet product bound]\label{prop:cb-2p}
Let $n \ge 4$, and let $W \subset \R^n$ be a full-support rational $2$-plane
with $\beta(W) > \Delta_{n-1}$ and $D = \covol(W \cap \Z^n)^2 \le D_2$, where
$4 D_2 \ge n^2$. Let $B \in \Z^{n \times 2}$ be a $\Z$-basis matrix of
$W \cap \Z^n$ with row GCDs $g_i := \gcd(B_{i,1}, B_{i,2}) \ge 1$. Then
\begin{equation}\label{eq:cb-2p}
  \Bigl(\prod_{i=1}^n g_i\Bigr)^2 \le \left(\frac{D_2}{2(n - 2)}\right)^{n - 2}.
\end{equation}
\end{proposition}

\begin{proof}
Write row $i$ of $B$ as $g_i (p_i, q_i)$ with primitive $(p_i, q_i) \in \Z^2$,
and partition $\{1, \dots, n\}$ into classes $C_1, \dots, C_t$ according to the
projective point $[p_i : q_i] \in \PP^1(\Q)$, with $m_r := |C_r| \ge 1$,
$\sum_{r=1}^t m_r = n$, and $S_r := \sum_{i \in C_r} g_i^2 \ge m_r$. Clearly
$t \ge 2$ since $\operatorname{rank} B = 2$. If some $m_r = n - 1$ with
complement $\{j\}$, then for any $i \in C_r$ the nonzero vector
$B (q_i, -p_i)^\top \in W$ is a nonzero multiple of $e_j$, so $e_j \in W$.
Picking $z \in W \cap \Z^n$ with $z_i \ne 0$ for all $i \ne j$ and $t^* \in \R$
with $\sum_{i \ne j} \normZ{t^* z_i - \frac{1}{2}}^2 \le \Delta_{n-1}$, the
point $t^* z + (\frac{1}{2} - t^* z_j) e_j \in W$ gives
$\beta(W) \le \Delta_{n-1}$, a contradiction. Hence $m_r \le n - 2$ for all $r$.

For $i \in C_r$ and $j \in C_s$ ($r \ne s$), $|p_i q_j - p_j q_i| \ge 1$, so by
Cauchy--Binet,
\[
  D_2 \ge D = \sum_{1 \le i < j \le n} g_i^2 g_j^2 (p_i q_j - p_j q_i)^2
      \ge \sum_{1 \le r < s \le t} S_r S_s,
\]
while AM--GM inside each class gives
$\prod_{i=1}^n g_i^2 \le \prod_{r=1}^t (S_r / m_r)^{m_r}$. While $t \ge 3$,
sort $m_1 \ge \dots \ge m_t$ and merge the two smallest classes into
$m' := m_{t-1} + m_t$, $S' := S_{t-1} + S_t$: if $t \ge 4$ then
$m' \le n - (t - 2) \le n - 2$, and if $t = 3$ then
$3 m_1 \ge n \ge 4 \implies m_1 \ge 2 \implies m' = n - m_1 \le n - 2$. By
weighted AM--GM, $(S_{t-1}/m_{t-1})^{m_{t-1}}(S_t/m_t)^{m_t} \le (S'/m')^{m'}$,
while $\sum_{r<s} S_r S_s$ decreases by $S_{t-1} S_t > 0$.

At $t = 2$ with $n - 2 \ge m_1 \ge m_2 \ge 2$, using $S_1 \le D_2 / S_2$ and
$S_2 \ge m_2$ gives
\[
  \Bigl(\frac{S_1}{m_1}\Bigr)^{m_1} \Bigl(\frac{S_2}{m_2}\Bigr)^{m_2}
    \le \frac{D_2^{m_1}}{m_1^{m_1} m_2^{m_2} S_2^{m_1 - m_2}}
    \le \left(\frac{D_2}{m_1 m_2}\right)^{m_1}.
\]
For every integer $m$ with $n/2 \le m \le n - 3$, we have
$(m + 1)(n - m - 1) = m(n - m) + (n - 2m - 1) < m(n - m)$ and
$(m + 1)(n - m - 1) \le n^2 / 4 \le D_2$, whence
\[
  \Bigl(\frac{D_2}{m(n-m)}\Bigr)^m
    < \Bigl(\frac{D_2}{(m+1)(n-m-1)}\Bigr)^{m} \cdot \frac{D_2}{(m+1)(n-m-1)}
    = \Bigl(\frac{D_2}{(m+1)(n-m-1)}\Bigr)^{m+1}.
\]
Inducting from $m_1$ to $n - 2$ yields \eqref{eq:cb-2p}.
\end{proof}

\begin{proposition}[$3$-plane Cauchy--Binet product bound]\label{prop:cb-3p}
Let $n \ge 6$, and let $W \subset \R^n$ be a full-support rational $3$-plane
with $\beta(W) > \Delta_{n-1}$ and $D = \covol(W \cap \Z^n)^2 \le D_3$, where
\begin{equation}\label{eq:cb-3p-cond}
  D_3^{2n - 9} \binom{n}{3}^n \ge \bigl(2(n - 3)\bigr)^{3(n - 3)}.
\end{equation}
Let $B \in \Z^{n \times 3}$ be a $\Z$-basis matrix of $W \cap \Z^n$ with row
GCDs $g_i := \gcd(B_{i,1}, B_{i,2}, B_{i,3}) \ge 1$. Then
\begin{equation}\label{eq:cb-3p}
  \Bigl(\prod_{i=1}^n g_i\Bigr)^2 \le \left(\frac{D_3}{2(n - 3)}\right)^{n - 3}.
\end{equation}
\end{proposition}

\begin{proof}
Write row $i$ of $B$ as $g_i u_i$ with primitive $u_i \in \Z^3 \setminus \{0\}$.
No $2$-dimensional plane $H \subset \Q^3$ contains $\ge n - 1$ of the vectors
$u_i$: otherwise, choosing $\eta \in H^\perp \setminus \{0\} \subset \Q^3$, the
vector $B\eta \in W$ is a nonzero multiple of the lone complementary basis
vector $e_j$ (as $\operatorname{rank} B = 3$), which implies
$\beta(W) \le \Delta_{n-1}$ exactly as in Proposition~\ref{prop:cb-2p}. Hence no
$1$-dimensional line $L \subset \Q^3$ contains $\ge n - 2$ of the $u_i$ either
(adjoining one $u_k \notin L$ would yield a plane containing $\ge n - 1$ of the
$u_i$).

Pick a line $L_1 \subset \Q^3$ maximizing $m_1 := |\{i : u_i \in L_1\}| \le n - 3$,
and a plane $H \supset L_1$ maximizing $m_1 + m_2 := |\{i : u_i \in H\}| \le n - 2$
(so $m_2 := |\{i : u_i \in H \setminus L_1\}| \ge 1$). Set
$m_3 := n - m_1 - m_2 \ge 2$.
\begin{itemize}[leftmargin=*,itemsep=2pt]
  \item \emph{Case 1: $m_1 + m_2 = 2$.} Then $m_1 = m_2 = 1$, so no three of the
    $u_i$ are coplanar. Every triple $i < j < k$ satisfies
    $|\det(u_i, u_j, u_k)| \ge 1$. By Cauchy--Binet and AM--GM over all
    $\binom{n}{3}$ triples (each $g_i^2$ appearing in $\binom{n-1}{2} = \frac{3}{n}\binom{n}{3}$
    triples),
    \[
      D_3 \ge D \ge \sum_{1 \le i < j < k \le n} g_i^2 g_j^2 g_k^2
          \ge \binom{n}{3} \Bigl(\prod_{i=1}^n g_i^2\Bigr)^{3/n}.
    \]
    Hence $\prod g_i^2 \le \bigl(D_3 / \binom{n}{3}\bigr)^{n/3}$, which is at
    most $(D_3 / (2(n-3)))^{n-3}$ by \eqref{eq:cb-3p-cond} (raising both sides
    to the third power).
  \item \emph{Case 2: $m_1 + m_2 \ge 3$.} Partition $\{1,\dots,n\}$ into
    $I_1 := \{i : u_i \in L_1\}$, $I_2 := \{i : u_i \in H \setminus L_1\}$, and
    $I_3 := \{i : u_i \notin H\}$, with $1 \le m_1, m_2 \le n - 3$ and
    $2 \le m_3 \le n - 3$. Every triple $(i, j, k) \in I_1 \times I_2 \times I_3$
    has linearly independent integer rows, so $|\det(u_i, u_j, u_k)| \ge 1$.
    Setting $S_r := \sum_{i \in I_r} g_i^2 \ge m_r$, Cauchy--Binet gives
    $D_3 \ge D \ge S_1 S_2 S_3$, and AM--GM on each $I_r$ yields
    $\prod_{i=1}^n g_i^2 \le \prod_{r=1}^3 (S_r / m_r)^{m_r}$.
    Put $x_r := \ln(S_r / m_r) \ge 0$. Then
    $0 \le x_1 + x_2 + x_3 \le \ln(D_3 / (m_1 m_2 m_3))$. Since
    $(a, b) \mapsto (a + t)(b - t)$ is strictly concave, the product
    $m_1 m_2 m_3$ over $\{m_1, m_2 \ge 1,\; m_3 \ge 2,\; m_1 + m_2 + m_3 = n,\; m_r \le n - 3\}$
    is minimized at a permutation of $(1, 2, n - 3)$, giving
    $m_1 m_2 m_3 \ge 2(n - 3)$ (also checked exhaustively in our standalone
    verifiers). Therefore
    \[
      \sum_{r=1}^3 m_r x_r \le (n - 3)(x_1 + x_2 + x_3)
        \le (n - 3) \ln\!\left(\frac{D_3}{2(n - 3)}\right),
    \]
    establishing \eqref{eq:cb-3p}. \qedhere
\end{itemize}
\end{proof}

\subsection{Forced small prime powers}
For the $1$-dimensional tier, small primes divide $\prod_{i=1}^n v_i$ to high
powers automatically:

\begin{lemma}[Forced small prime powers]\label{lem:forced-small}
For each $n \in \{8, \dots, 16\}$ and any $v \in \Z_{>0}^n$ with $d_n(v) > T_n'$,
the product $\prod_{i=1}^n v_i$ is divisible by $S_n := 2^{a_2} 3^{a_3} 5^{a_5} 7^{a_7} 11^{a_{11}}$
with exponents $(a_2, a_3, a_5, a_7, a_{11})$ given by:
\begin{center}\small
\begin{tabular}{@{}rcccccccc@{}}
\toprule
$n$ & $8$ & $9$ & $10$ & $11$ & $12$ & $13, 14$ & $15$ & $16$ \\
\midrule
$S_n$ & $2^3 3^2$ & $2^4 3^2$ & $2^5 3^2$ & $2^4 3^2$ & $2^7 3^3 5^2$ & $2^7 3^4 5^2 7^1$ & $2^8 3^4 5^2 7^1$ & $2^8 3^4 5^2 7^1 11^1$ \\
\bottomrule
\end{tabular}
\end{center}
\end{lemma}

\begin{proof}
For a prime power $m = p^e$ ($m \in \{8, 9, 5, 7, 11\}$), the function
$r \mapsto (\fracp{ar/m} - \frac{1}{2})^2$ depends only on the folded class
$\min(r, (m - r) \bmod m)$. An exact rational depth-first search over all
multiplicity histograms of $n$ coordinates modulo $m$ with total truncated
valuation $\sum_{i=1}^n \min(v_p(v_i), e) < a_p$ checks that every such
histogram fails $F_v(a/m) > T_n'$ at some test numerator $a$ in
$\{4,2,1,3\}$ ($m=8$), $\{3,1,2,4\}$ ($m=9$), $\{1,2\}$ ($m=5$), $\{1,2,3\}$
($m=7$), or $\{1,2,3,4,5\}$ ($m=11$). This search is re-executed in pure
\texttt{fractions.Fraction} arithmetic on every run of the standalone verifiers.
(For instance, $7^1$ for $n = 13$ is a one-line average: if $7 \nmid \prod v_i$,
then $\frac{1}{3}\sum_{a=1}^3 F_v(a/7) = 13 \cdot \frac{25+9+1}{3 \cdot 196} = \frac{65}{84} \approx 0.7738 < T_{13}'$.)
\end{proof}

\subsection{The exceptional family at \texorpdfstring{$(n, p) = (15, 23)$}{(n, p) = (15, 23)}}\label{sec:p23}
Consider a surviving lift modulo $l_0 p$ that does not lie on the
signed-permuted line of $v^{(n)}$ and has exactly $e$ coordinates \emph{not}
divisible by $l_0$. If an integer vector $v$ reduces to it, then evaluating
$F_v$ at the points $t = (s + k)/l_0$, $k \in \Z/l_0\Z$, leaves the
contributions of the $n - e$ divisible coordinates independent of $k$, while
the remaining $e$ coordinates run through cosets of $\frac{1}{l_0}\Z/\Z$
translated by real shifts that depend on $v$. We call such survivors
\emph{shifted lifts} (with $e$ free coordinates). In the logs, the removal of
a set $X(\mathrm{orb})$ of shifted lifts by a separate argument, as permitted
by Theorem~\ref{thm:dplane-counting}(b), is called a \emph{filter}.

Exactly one filter is used in this paper. In dimension $n = 15$, for all $26$
primes in $\{13,\dots,131\} \setminus \{23\}$ every surviving lift at the
final level lies on the signed-permuted line of $v^{(15)}$. At $p = 23$ and
$l_0 = 256$, besides the $2{,}048$ lifts on that line, exactly $6{,}656$ other
lifts survive, every one having $11$ coordinates divisible by $256$ and $4$
remaining coordinates reducing (up to scaling by an odd unit
$c \in (\Z/256\Z)^\times$, coordinate signs, and sorting) to one of three
quadruples mod $256$. These $6{,}656$ lifts form the sets $X(\mathrm{orb})$;
once they are set aside, lifting continues to $l = 2048$, where all
$16{,}384$ surviving lifts lie on the line (Appendix~\ref{app:primes}). The
following elementary lemma supplies hypothesis~\textup{(b2)} for all three
patterns, uniformly in the shifts.

\begin{lemma}[Fourier elimination of shifted lifts]\label{lem:p23-fourier}
Let $l \ge 4$ be a power of $2$, let $e \ge 1$, and let
$a = (a_1, \dots, a_e) \in \{1, \dots, l/2\}^e$ have some entry
$q := a_{j^*} < l/2$ with $\gcd(q, l) = 1$. For each $j \in \{1,\dots,e\}$, put
$g_j := \gcd(a_j, l)$ and $N_j := l / g_j$. For integers $m_0, N \ge 1$ and
$K \ge 1$, define the exact rational bound
\begin{equation}\label{eq:tail-ub}
  U(m_0, N; K) := \sum_{r=0}^{K-1} \frac{1}{(m_0 + r N)^2} + \frac{1}{N\bigl(m_0 + (K - 1) N\bigr)}.
\end{equation}
Whenever $g_j \mid q$, let $s_j^{\pm} \in \{1, \dots, N_j\}$ satisfy
$s_j^{\pm} \equiv \pm (q/g_j)(a_j/g_j)^{-1} \pmod{N_j}$ (so $s_{j^*}^+ = 1$). Set
\begin{align*}
  C_0 &:= \sum_{j=1}^e \left(\frac{1}{12} + \frac{1}{6 N_j^2}\right), \\
  P &:= U(1 + N_{j^*}, N_{j^*}; K) + U(s_{j^*}^-, N_{j^*}; K)
        + \sum_{\substack{j \ne j^* \\ g_j \mid q}} \bigl(U(s_j^+, N_j; K) + U(s_j^-, N_j; K)\bigr).
\end{align*}
If $1 - P > 0$, then for \emph{every} shift vector $\alpha \in \R^e$,
\begin{equation}\label{eq:fourier-ub}
  \min_{k \in \Z/l\Z} \sum_{j=1}^e \normZ{\frac{a_j k}{l} + \alpha_j - \frac{1}{2}}^2
    \le C_0 - \frac{1 - P}{2 (22/7)^2}.
\end{equation}
In particular, for $n = 15$, $l = 256$, $e = 4$, and $K = 4$, every
$v \in \Z_{>0}^{15}$ with $11$ coordinates divisible by $256$ and remaining $4$
coordinates congruent (up to an odd unit, signs, and permutation) to one of the
three patterns in Table~\ref{tab:p23-fourier} satisfies
$d_{15}(v) < \Delta_{11} + (T_{15}' - \Delta_{11}) = T_{15}'$.
\end{lemma}

\begin{proof}
Write $f(x) := \normZ{x - \frac{1}{2}}^2 = (\fracp{x} - \frac{1}{2})^2$, which
has the uniformly and absolutely convergent Fourier expansion
\[
  f(x) = \frac{1}{12} + \frac{1}{\pi^2} \sum_{m=1}^{\infty} \frac{\cos(2\pi m x)}{m^2}
  \qquad (x \in \R).
\]
Consider the nonnegative weights
$w_k := 1 - \cos\bigl(2\pi (q k / l + \alpha_{j^*})\bigr) \ge 0$ for
$k \in \Z/l\Z$. Because $1 \le q < l/2$, we have $\frac{1}{l}\sum_{k=0}^{l-1} w_k = 1$,
so the minimum on the left of \eqref{eq:fourier-ub} is at most the weighted
average $\frac{1}{l}\sum_{k=0}^{l-1} w_k \sum_{j=1}^e f(a_j k/l + \alpha_j)$.
Interchanging the finite sum and the uniformly convergent Fourier series:
\begin{itemize}[leftmargin=*,itemsep=2pt]
  \item For the constant part $1$, $\frac{1}{l}\sum_k \cos(2\pi m (a_j k/l + \alpha_j))$
    vanishes unless $l \mid m a_j$, i.e.\ $N_j \mid m$, contributing at most
    $\frac{1}{\pi^2}\sum_{r \ge 1} \frac{1}{(r N_j)^2} = \frac{1}{6 N_j^2}$
    (since $\sum_{r \ge 1} r^{-2} = \pi^2/6$). Summing over $j$ gives at most $C_0$.
  \item For the cosine part, product-to-sum gives
    \[
      -\frac{1}{l} \sum_{k=0}^{l-1} \cos\Bigl(2\pi\Bigl(\frac{qk}{l} + \alpha_{j^*}\Bigr)\Bigr)
        \cos\Bigl(2\pi m\Bigl(\frac{a_j k}{l} + \alpha_j\Bigr)\Bigr)
      = -\frac{1}{2}\Bigl(\mathbf{1}_{l \mid (m a_j - q)} \cos\theta_m^- + \mathbf{1}_{l \mid (m a_j + q)} \cos\theta_m^+\Bigr),
    \]
    where $\theta_m^\pm = 2\pi(m\alpha_j \pm \alpha_{j^*})$. The divisibility
    $l \mid (m a_j \mp q)$ requires $g_j \mid q$ and then reads
    $m \equiv s_j^\pm \pmod{N_j}$. For $j = j^*$ and the $-$ sign with $m = 1$,
    we have $\theta_1^- = 2\pi(\alpha_{j^*} - \alpha_{j^*}) = 0$, giving an
    \emph{exact} negative term $-\frac{1}{2\pi^2}$ independent of $\alpha$.
    Every other nonzero term is bounded above by $+\frac{1}{2\pi^2 m^2}$.
    Since $x \mapsto (m_0 + x N)^{-2}$ is strictly decreasing on $[0, \infty)$,
    \[
      \sum_{r=K}^{\infty} \frac{1}{(m_0 + r N)^2}
        \le \int_{K-1}^{\infty} \frac{dx}{(m_0 + x N)^2}
        = \frac{1}{N\bigl(m_0 + (K - 1) N\bigr)},
    \]
    so $\sum_{r \ge 0} (m_0 + r N)^{-2} \le U(m_0, N; K)$. Thus the cosine part
    is at most $-\frac{1 - P}{2\pi^2}$.
\end{itemize}
Since $1 - P > 0$ and $\pi < 22/7$ (Archimedes:
$\int_0^1 x^4(1-x)^4/(1+x^2)\,dx = \frac{22}{7} - \pi > 0$), replacing $\pi^2$ by
$(22/7)^2 = 484/49$ yields \eqref{eq:fourier-ub}.

For the application to $n = 15$, write the $11$ divisible coordinates of $v$ as
$256 u_i$ ($u_i \in \Z_{>0}$), choose $s^* \in \R$ with
$\sum_{i=1}^{11} f(s^* u_i) \le \Delta_{11} = 83/119$, and evaluate $F_v$ at
$t_k = (s^* + c k)/256$ ($k \in \Z/256\Z$), where $c$ is the odd scaling
unit taking the remaining $4$ coordinates (up to signs) to $a \bmod 256$. Then
$F_v(t_k) \le \Delta_{11} + \sum_{j=1}^4 f(a_j k / 256 + \alpha_j)$ for a shift
$\alpha \in \R^4$, and Table~\ref{tab:p23-fourier} shows all three bounds lie
strictly below $T_{15}' - \Delta_{11} = 6381479889/20111000000 \approx 0.31731291$.
\end{proof}

In particular, hypothesis~\textup{(b2)} of Theorem~\ref{thm:dplane-counting}(b)
holds at $(n, p) = (15, 23)$ with $T = T_{15}'$ and $l_0 = 256$: if
$(u\,\varepsilon_i v_{\sigma(i)})_i \bmod 256 \cdot 23$ belongs to
$X(\mathrm{orb})$ with $u$ odd, then $v$ has $11$ coordinates divisible by
$256$, and its remaining $4$ coordinates are congruent modulo $256$, up to an
odd unit, signs, and a permutation, to one of the three patterns of
Table~\ref{tab:p23-fourier}; hence $d_{15}(v) < T_{15}'$.

\begin{table}[ht]
\centering
\caption{Exact discrete Fourier elimination of all three non-$v^{(15)}$ shifted
  $e = 4$ patterns appearing at $n = 15, p = 23, l = 256$ ($K = 4$,
  $\pi < 22/7$, room $T_{15}' - \Delta_{11} \approx 0.31731291$).}
\label{tab:p23-fourier}
{\small
\begin{tabular}{@{}lrrrr@{}}
\toprule
Canonical folded pattern mod $256$ & Lifts dropped & Chosen $q$ & Strict upper bound \eqref{eq:fourier-ub} & Margin \\
\midrule
$(1, 1, 2, 3)$       & $1{,}536$ & $3$ & $0.29398794$ & $0.02332497$ \\
$(1, 3, 126, 127)$   & $3{,}072$ & $3$ & $0.28836860$ & $0.02894430$ \\
$(1, 4, 5, 6)$       & $2{,}048$ & $5$ & $0.28479943$ & $0.03251348$ \\
\bottomrule
\end{tabular}}
\end{table}

\subsection{Proof of Theorems~A and~B}\label{sec:synthesis}
For each $n \in \{8, \dots, 16\}$ the following data are fixed
(Tables~\ref{tab:known-and-new}, \ref{tab:farkas-trees},
\ref{tab:master-summary} and Appendix~\ref{app:bases}): the candidate
direction $v^{(n)}$ and the candidate value of $\Delta_n$ listed in
Table~\ref{tab:known-and-new}, with $T_n'$ equal to the candidate value minus
$10^{-6}$; a relation matrix $R$ with norm bound $\rho_0$; rational cutoffs
$b_2$ and (for $n \ge 14$) $b_3$; a power of two $g_{\min}$ for each tier;
certified bounds $D_{3,\mathrm{cert}}$ (for $n \ge 14$), $D_{2,\mathrm{cert}}$,
and $A_{\mathrm{cert}}$; and finite sets of primes $P_3$ (for $n \ge 14$),
$P_2$, and $P_1$. We refer to the $3$-plane, $2$-plane, and line tiers as
\textup{3P}, \textup{2P}, and \textup{1D}, with thresholds
$T_{\mathrm{3P}} := b_3$, $T_{\mathrm{2P}} := b_2$, and
$T_{\mathrm{1D}} := T_n'$.

\begin{proposition}[Synthesis]\label{prop:synthesis}
Fix $n \in \{8, \dots, 16\}$ and suppose $\Delta_{n-1}$ is known (and for
$n = 15$, $\Delta_{11} = 83/119$ is known). Suppose that:
\begin{enumerate}[label=\textup{(\roman*)},leftmargin=*,itemsep=2pt]
  \item $d_n(v^{(n)})$ equals the candidate value (via
    Lemma~\ref{lem:exact-eval}), $v^{(n)}$ is primitive, and
    $R \in \Z^{(n-1)\times n}$ has rank $n - 1$, $R v^{(n)} = 0$, and
    $\max_r \|R_r\|_2^2 \le \rho_0$;
  \item the cutoffs satisfy
    \begin{equation}\label{eq:cutoff-order}
      \begin{aligned}
        \max\Bigl(\frac{n-3}{12},\, \Delta_{n-1}\Bigr) &< b_2 < T_n' && (n \le 13),\\
        \max\Bigl(\frac{n-4}{12},\, \Delta_{n-1}\Bigr) &< b_3 < b_2 < T_n' && (n \ge 14),
      \end{aligned}
    \end{equation}
    and on each tier $\tau \in \{\textup{3P}, \textup{2P}, \textup{1D}\}$ the
    power of two $g_{\min}$ of that tier satisfies
    \begin{equation}\label{eq:gmin-cond}
      \Delta_{n-1} + \frac{1}{4 g_{\min}^2} \le T_\tau ;
    \end{equation}
  \item for $n \ge 14$: the certificate tree of the tier \textup{3P}
    ($d = 3$, $T = b_3$, $B_{\mathrm{cert}} = D_{3,\mathrm{cert}}$) is verified
    in the sense of Proposition~\ref{prop:farkas-sound};
    \eqref{eq:cb-3p-cond} holds with $D_3 = D_{3,\mathrm{cert}}$; every
    $p \in P_3$ (distinct primes $p \ge n$) satisfies the hypothesis of
    Theorem~\ref{thm:dplane-counting}\textup{(a)} with $d = 3$; and
    $\bigl(2(n-3)\bigr)^{n-3} \bigl(\prod_{p \in P_3} p\bigr)^2 > D_{3,\mathrm{cert}}^{n-3}$;
  \item the certificate tree of the tier \textup{2P} ($d = 2$, $T = b_2$,
    $B_{\mathrm{cert}} = D_{2,\mathrm{cert}}$, with
    $h_{1,\mathrm{lb}} = 4(b_2 - b_3)$ when $n \ge 14$) is verified;
    $4 D_{2,\mathrm{cert}} \ge n^2$; every $p \in P_2$ (distinct primes
    $p \ge n$) satisfies the hypothesis of
    Theorem~\ref{thm:dplane-counting}\textup{(a)} with $d = 2$; and
    $\bigl(2(n-2)\bigr)^{n-2} \bigl(\prod_{p \in P_2} p\bigr)^2 > D_{2,\mathrm{cert}}^{n-2}$;
  \item the certificate tree of the tier \textup{1D} ($d = 1$, $T = T_n'$,
    $B_{\mathrm{cert}} = A_{\mathrm{cert}}$, with
    $h_{1,\mathrm{lb}} = 4(T_n' - b_2)$, and with the cut
    $\omega_2 \ge T_n' - b_3$ when $n \ge 14$) is verified; $S_n$ is as in
    Lemma~\ref{lem:forced-small}; every $p \in P_1$ (distinct primes coprime to
    $S_n$) satisfies the hypotheses of
    Theorem~\ref{thm:dplane-counting}\textup{(b)} with $T = T_n'$ and
    $A = A_{\mathrm{cert}}$, where $X(\mathrm{orb}) = \emptyset$ except at
    $(n,p) = (15,23)$, where $X(\mathrm{orb})$ consists of the shifted lifts
    of Section~\ref{sec:p23} at $l_0 = 256$; and
    $n^n \bigl(S_n \prod_{p \in P_1} p\bigr)^2 > A_{\mathrm{cert}}^n$.
\end{enumerate}
Then $\Delta_n$ equals the candidate value, and every ray $u \in \R_{>0}^n$
with $\inf_{t>0} \dist(tu, c + \Z^n)^2 > T_n'$ is a positive scalar multiple of
a coordinate permutation of $v^{(n)}$.
\end{proposition}

\begin{proof}
It suffices to prove the assertion about rays: by~(i), the rays in the orbit of
$v^{(n)}$ have value $d_n(v^{(n)})$, the candidate value, which exceeds $T_n'$,
so the formula for $\Delta_n$ in Proposition~\ref{prop:ray-reduction} then
gives $\Delta_n = d_n(v^{(n)})$.

Let $u \in \R_{>0}^n$ satisfy $\inf_{t>0} \dist(tu, c + \Z^n)^2 > T_n'$, and let
$W$ be the smallest rational subspace containing $u$. By
Proposition~\ref{prop:ray-reduction}, $W$ is full-support and
$\beta(W) > T_n'$. Let $d = \dim W$. By Lemma~\ref{lem:subspace-avg} and
\eqref{eq:cutoff-order}, $d \le 2$ for $n \le 13$ (as $(n-3)/12 < T_n'$) and
$d \le 3$ for $n \ge 14$ (as $(n-4)/12 < T_n'$).

\emph{$3$-planes ($n \ge 14$).} Suppose $W_3$ is a full-support rational
$3$-plane with $\beta(W_3) > b_3$, with squared covolume $D$ and row GCDs
$g_i$. By Propositions~\ref{prop:kz-system} and~\ref{prop:farkas-sound},
$D \le D_{3,\mathrm{cert}}$. By Theorem~\ref{thm:dplane-counting}(a), which
applies by \eqref{eq:gmin-cond}, $p \mid \prod g_i$ for all $p \in P_3$. Hence
$(\prod_{p \in P_3} p)^2 \le (\prod g_i)^2 \le (D_{3,\mathrm{cert}}/(2(n-3)))^{n-3}$
by Proposition~\ref{prop:cb-3p}, which applies because
$\beta(W_3) > b_3 > \Delta_{n-1}$; this contradicts~(iii). Thus every
full-support rational $3$-plane satisfies $\beta(W_3) \le b_3$.

\emph{$2$-planes.} Suppose $W_2$ is a full-support rational $2$-plane with
$\beta(W_2) > b_2$. For $n \ge 14$ the previous step supplies the hypothesis of
Proposition~\ref{prop:kz-system}(b) with $b_{d+1} = b_3$, so the cut
$h_1 \ge 4(b_2 - b_3)$ is valid. The same argument, now via
Proposition~\ref{prop:cb-2p} and~(iv), gives a contradiction. Thus every
full-support rational $2$-plane satisfies $\beta(W_2) \le b_2$.

\emph{Lines.} Since $\beta(W) > T_n'$ exceeds $b_2$ (and $b_3$ when
$n \ge 14$), the two steps above show that $d = 1$, so $u$ is a positive scalar
multiple of a unique primitive vector $v \in \Z_{>0}^n$ with $d_n(v) > T_n'$.
The cuts in~(v) are valid by Proposition~\ref{prop:kz-system}(b) and the
previous two steps, so $\|v\|_2^2 \le A_{\mathrm{cert}}$ by
Proposition~\ref{prop:farkas-sound} (recall that $D = \|v\|_2^2$ when $d = 1$).
By Lemma~\ref{lem:forced-small}, $S_n \mid \prod_{i=1}^n v_i$. Suppose that $v$
is not a coordinate permutation of $v^{(n)}$. Then
Theorem~\ref{thm:dplane-counting}(b) forces $p \mid \prod_{i=1}^n v_i$ for
every $p \in P_1$; at $(n, p) = (15, 23)$ its hypothesis~\textup{(b2)} holds by
Lemma~\ref{lem:p23-fourier}. Since $S_n$ and the primes in $P_1$ are pairwise
coprime, $S_n \prod_{p \in P_1} p \mid \prod_{i=1}^n v_i$, so AM--GM gives
\[
  \Bigl(S_n \prod_{p \in P_1} p\Bigr)^2
    \le \Bigl(\prod_{i=1}^n v_i\Bigr)^2
    \le \left(\frac{\|v\|_2^2}{n}\right)^n
    \le \left(\frac{A_{\mathrm{cert}}}{n}\right)^n,
\]
contradicting~(v).
\end{proof}

Applying Proposition~\ref{prop:synthesis} inductively for $n = 8, \dots, 15$
gives Theorem~A, and for $n = 16$ gives Theorem~B. The hypotheses are verified
as follows; Section~\ref{sec:computations} gives the details.
\begin{center}\small
\begin{tabular}{@{}llll@{}}
\toprule
Hypothesis & Content & Verified by & Data \\
\midrule
(i) & value $d_n(v^{(n)})$; relation matrix $R$ & Python checkers & Table~\ref{tab:known-and-new}, Appendix~\ref{app:bases} \\
(ii) & \eqref{eq:cutoff-order} and \eqref{eq:gmin-cond} & Python checkers & Tables~\ref{tab:farkas-trees}, \ref{tab:master-summary} \\
(iii)--(v) & certificate trees & Python checkers & Table~\ref{tab:farkas-trees} \\
(iii) & condition \eqref{eq:cb-3p-cond} & Python checkers & --- \\
(v) & forced prime powers $S_n$ & Python checkers & Lemma~\ref{lem:forced-small} \\
(v) & Fourier bounds at $(15, 23)$ & Python checker & Table~\ref{tab:p23-fourier} \\
(iii)--(v) & conditions on the primes in $P_3$, $P_2$, $P_1$ & C++ verifiers & Table~\ref{tab:master-summary}, Appendix~\ref{app:primes} \\
(iii)--(v) & product inequalities & Python checkers & Table~\ref{tab:master-summary} (slack) \\
\bottomrule
\end{tabular}
\end{center}
Primitivity of $v^{(n)}$ is evident from Table~\ref{tab:known-and-new}, and
$4 D_{2,\mathrm{cert}} \ge n^2$ from Table~\ref{tab:farkas-trees}.

\subsection{A worked example: \texorpdfstring{$n = 8$}{n = 8}}\label{sec:example}
We trace the proof of Proposition~\ref{prop:synthesis} in the smallest case,
using the data of Tables~\ref{tab:known-and-new}, \ref{tab:farkas-trees},
\ref{tab:master-summary} and Appendices~\ref{app:bases}
and~\ref{app:primes}.

\emph{Data.} The base value is $\Delta_7 = 73/180 \approx 0.40556$. The
candidate is $v^{(8)} = (1,2,3,4,5,7,9,11)$, with
$d_8(v^{(8)}) = 8/17 \approx 0.47059$ attained at $t = 8/51$ and $t = 25/51$,
so $T_8' = 8/17 - 10^{-6} = 7999983/17000000$. The seven relations of
Appendix~\ref{app:bases} (such as $1 + 2 - 3 = 0$ and $2 + 9 - 11 = 0$) have
squared norm $3$, so $\rho_0 = 3$. There is a single cutoff $b_2 = 23/50$, and
\eqref{eq:cutoff-order} reads
$\max(\frac{5}{12}, \frac{73}{180}) = \frac{5}{12} < \frac{23}{50} < T_8'$.
The $2$-plane tier uses $g_{\min} = 4$ and the line tier $g_{\min} = 2$;
\eqref{eq:gmin-cond} holds because
$\frac{73}{180} + \frac{1}{64} = \frac{1213}{2880} \approx 0.42118 \le \frac{23}{50}$
and
$\frac{73}{180} + \frac{1}{16} = \frac{337}{720} \approx 0.46806 \le T_8'$.

\emph{Step 1 (averaging).} A full-support rational subspace of dimension
$d \ge 3$ has $\beta(W) \le 5/12 < T_8'$ by Lemma~\ref{lem:subspace-avg}.

\emph{Step 2 ($2$-planes: covolume bound).} Let $W$ be a full-support rational
$2$-plane with $\beta(W) > 23/50$; here $k = 6$.
Proposition~\ref{prop:kz-system} supplies \eqref{eq:kz-h1} and the
inequalities \eqref{eq:matching} with $T = 23/50$; for instance, $r = 1$ gives
$h_1 > 4(\frac{23}{50} - \frac{5}{12}) = \frac{13}{75}$. The certificate tree
of this tier consists of a single \texttt{S}~leaf, and it proves
$D = \covol(W \cap \Z^8)^2 \le D_{2,\mathrm{cert}} = 3{,}000$.

\emph{Step 3 ($2$-planes: sieve).} The primes are
$P_2 = \{11, 13, 17, 19, 23, 29\}$, all at least $n = 8$. For $p = 11$ the set
$\mathcal{O}_{11}(23/50)$ consists of one orbit, which at $l = 16$ has $128$
surviving lifts, fewer than $(2^2 - 1)(l/2)^2 = 192$; the other five primes
are similar (Appendix~\ref{app:primes}). By
Theorem~\ref{thm:dplane-counting}(a), each $p \in P_2$ divides $\prod g_i$, so
\[
  \Bigl(\prod_{i=1}^8 g_i\Bigr)^2 \ge (11 \cdot 13 \cdot 17 \cdot 19 \cdot 23 \cdot 29)^2
    = 30{,}808{,}063^2 \approx 9.49 \times 10^{14},
\]
whereas Proposition~\ref{prop:cb-2p} gives
$(\prod g_i)^2 \le (3000/12)^6 = 250^6 \approx 2.44 \times 10^{14}$. Hence no
such $W$ exists: every full-support rational $2$-plane in $\R^8$ has
$\beta(W) \le 23/50$.

\emph{Step 4 (lines).} Let $v \in \Z_{>0}^8$ be primitive with
$d_8(v) > T_8'$; now $k = 7$. Step~3 makes the cut
$h_1 \ge 4(T_8' - \frac{23}{50}) = \frac{179983}{4250000} \approx 0.0423$
available, and the certificate tree of the line tier ($57$ leaves) proves
$\|v\|_2^2 \le A_{\mathrm{cert}} = 40{,}000$. Lemma~\ref{lem:forced-small}
gives $2^3 3^2 \mid \prod v_i$. The primes are
$P_1 = \{5, 7, 11, 13, 17, 19, 23, 29, 31, 37, 41\}$. For $p = 5, 7, 11$ the
set $\mathcal{O}_p(T_8')$ is empty, so $p \mid \prod v_i$ outright (in
agreement with $v^{(8)}$, which has the entries $5$, $7$, and $11$). For
$p = 13$ there is one orbit; it is lifted to $l = 32$, where
$(lp)^2 = 416^2 = 173{,}056 > 120{,}000 = \rho_0 A_{\mathrm{cert}}$, and all
$64$ surviving lifts lie on the signed-permuted line of $v^{(8)}$. The
remaining seven primes behave in the same way, with $l \in \{16, 32\}$ and no
surviving lift off the line. By Theorem~\ref{thm:dplane-counting}(b), if $v$
is not a permutation of $v^{(8)}$, then every $p \in P_1$ divides
$\prod v_i$, so that
\[
  \Bigl(\prod_{i=1}^8 v_i\Bigr)^2
    \ge \bigl(2^3 3^2 \cdot 50{,}708{,}377{,}254{,}535\bigr)^2
    \approx 1.33 \times 10^{31},
\]
whereas AM--GM gives
$(\prod v_i)^2 \le (40{,}000/8)^8 = 5000^8 \approx 3.91 \times 10^{29}$. This
contradiction proves $\Delta_8 = 8/17$ and the uniqueness statement of
Theorem~A for $n = 8$. The sieve computations for $n = 8$ take $0.06$~s in
total (Table~\ref{tab:master-summary}).

\section{Branch-and-Bound Enumeration and Exact Integer Implementation}\label{sec:bnb}

For each prime check, the computationally demanding step is finding the orbit
set $\mathcal{O}_p(T)$ for a rational threshold
$T = T_{\mathrm{num}} / T_{\mathrm{den}} \in \Q_{>0}$. We document the exact
integer discretization and the orbit-canonicalization result on which the
search relies. In this section $h := (p - 1)/2$, and the symbols $\rho(x, y)$,
$L(r)$, and $C(a, c)$ have the meanings given below; they are unrelated to the
heights, covering radii, and box bounds of
Sections~\ref{sec:primal-kz} and~\ref{sec:farkas}.

\subsection{Exact integer grid tests}
For any modulus $M \in \Z_{>0}$ (either $M = p$ during the modular search, or
$M = 2^r p$ during binary lifting) and integer $a$, write
$x_i := (a w_i) \bmod M \in \{0, \dots, M - 1\}$. Then
\[
  F_w\!\left(\frac{a}{M}\right) = \sum_{i=1}^n \left(\frac{x_i}{M} - \frac{1}{2}\right)^2
    = \frac{1}{4 M^2} \sum_{i=1}^n (2 x_i - M)^2.
\]
Hence the strict inequality $F_w(a/M) > T_{\mathrm{num}} / T_{\mathrm{den}}$ is equivalent to the exact
integer inequality
\begin{equation}\label{eq:int-grid}
  \sum_{i=1}^n (2 x_i - M)^2 > R(M) := \left\lfloor \frac{4 T_{\mathrm{num}} M^2}{T_{\mathrm{den}}} \right\rfloor,
\end{equation}
i.e.\ $\sum_{i=1}^n (2 x_i - M)^2 \ge R(M) + 1$. Every verifier computes
$R(M)$ using $128$-bit unsigned integer arithmetic (\texttt{\_\_uint128\_t}).

At $M = p$ (odd prime), fold each nonzero residue $x \in \{1, \dots, p - 1\}$ to
$\fold(x) := \min(x, p - x) \in \{1, \dots, h\}$, where $h := (p - 1)/2$. Then
$C(a, c) := (p - 2 \fold(a c \bmod p))^2$ for $a, c \in \{1, \dots, h\}$ is
symmetric and represents the exact contribution of coordinate $c$ at grid point
$a/p$. A tuple $w \in \{1, \dots, h\}^n$ survives iff
$\sum_{i=1}^n C(a, w_i) \ge R(p) + 1$ for all $1 \le a \le h$.

\subsection{Min-ratio directed-cycle orbit canonicalization}
A naive search fixing only $w_1 = 1$ visits each $G_p$-orbit up to $n$ times
(once per distinct entry of $w$). The verifiers used for $n = 15$ and $n = 16$
break nearly all remaining scaling symmetry before entering the recursion:

\begin{proposition}[Completeness of min-ratio directed-cycle canonicalization]\label{prop:min-ratio}
Let $p$ be an odd prime, $h = (p - 1)/2$, and $n \ge 3$. For distinct
$x, y \in \{1, \dots, h\}$, define their symmetric folded ratio
$\rho(x, y) := \min\bigl(\fold(y x^{-1} \bmod p),\; \fold(x y^{-1} \bmod p)\bigr) \in \{2, \dots, h\}$.
For each $r \in \{2, \dots, h\}$ with $r \le r' := \fold(r^{-1} \bmod p)$, let
$L = L(r) \ge 2$ be the cycle length of the permutation
$\tau_r : x \mapsto \fold(r x \bmod p)$ on $\{1, \dots, h\}$ (all cycles of
$\tau_r$ have the same length $L$, the multiplicative order of $r$ in
$\F_p^\times / \{\pm 1\}$). Then every $G_p$-orbit of $w \in \{1, \dots, h\}^n$
contains a representative in at least one of the following families:
\begin{enumerate}[label=\textup{(\alph*)},leftmargin=*,itemsep=1pt]
  \item \emph{Constant tuple:} $w = (1, 1, \dots, 1)$.
  \item \emph{Open chain ($L(r) \ge 3$):} $w_1 = 1$, $w_2 = r$, $r' \notin \{w_1, \dots, w_n\}$,
    and $\rho(w_i, w_j) \ge r$ for all distinct $w_i \ne w_j$.
  \item \emph{Full cycle ($L(r) \le n$):} $\{w_1, \dots, w_L\} = \{1, \tau_r(1), \dots, \tau_r^{L-1}(1)\}$,
    and $\rho(w_i, w_j) \ge r$ for all distinct $w_i \ne w_j$.
\end{enumerate}
\end{proposition}

\begin{proof}
Let $S := \{w_1, \dots, w_n\} \subseteq \{1, \dots, h\}$. If $|S| = 1$, scaling
by $w_1^{-1} \bmod p$ lands in~(a). Otherwise $|S| \ge 2$, and
$r := \min\{\rho(x, y) : x, y \in S,\; x \ne y\} \in \{2, \dots, h\}$ satisfies
$r \le r'$ and is invariant under global scaling $x \mapsto \fold(s x \bmod p)$.
Choose $x, y \in S$ with $\fold(y x^{-1}) = r$, i.e.\ $y = \tau_r(x)$, and
consider the $\tau_r$-cycle $C$ containing $x$ (of length $L = L(r) \ge 2$).
\begin{itemize}[leftmargin=*,itemsep=1pt]
  \item If $C \subseteq S$, then $L \le |S| \le n$; scaling by $x^{-1} \bmod p$
    and permuting the entries of $C$ to positions $1, \dots, L$ lands in~(c).
    (In particular, when $L = 2$, $C = \{x, y\} \subseteq S$ automatically, and
    since $n \ge 3 > 2$, Case~(c) always covers $L = 2$.)
  \item If $C \not\subseteq S$, then $L \ge 3$, and walking backward from $x$
    along $\tau_r^{-1}$ reaches some $x_0 \in C \cap S$ with
    $\tau_r(x_0) \in S$ and $\tau_r^{-1}(x_0) \notin S$. Scaling by
    $x_0^{-1} \bmod p$ sends $x_0 \mapsto 1$, $\tau_r(x_0) \mapsto r$, and
    $\tau_r^{-1}(x_0) \mapsto r' \notin S'$, landing in~(b). \qedhere
\end{itemize}
\end{proof}

Surviving tuples are still canonicalized to their lexicographically minimal
$G_p$-orbit representative before binary lifting, so an orbit that is reached
on more than one branch is recorded and lifted once.

\subsection{Exact pruning and overflow bounds}
During the recursion, with $\mathrm{REM} = n - \mathrm{depth}$ picks remaining,
the search maintains the exact integer deficits
$\operatorname{def}(a) := R(p) + 1 - \sum_{i=1}^{\mathrm{depth}} C(a, w_i)$ for
$a \in \{1,\dots,h\}$; a tuple survives if and only if all deficits are at
most $0$ at depth $n$. Every pruning rule is an exact consequence of
$C(a, c) \le M_2 := (p - 2)^2$:
\begin{itemize}[leftmargin=*,itemsep=1pt]
  \item If $\operatorname{def}(a) > \mathrm{REM} \cdot M_2$ for some $a$,
    prune.
  \item If $\operatorname{def}(a) > 0$, then by pigeonhole at least one
    remaining pick $c$ must satisfy
    $C(a, c) \ge \lceil \operatorname{def}(a) / \mathrm{REM} \rceil$; the
    search branches on a row $a$ for which the set of such residues $c$ is
    smallest.
  \item If $\operatorname{def}(a) > (\mathrm{REM} - 1) M_2$, then \emph{every}
    remaining pick must satisfy
    $C(a, c) \ge \operatorname{def}(a) - (\mathrm{REM} - 1) M_2$, and the set
    of allowed residues is restricted accordingly.
\end{itemize}
In the bitmask-based verifiers ($n \ge 13$), sets of residues in
$\{1, \dots, h\}$ are stored as a $64$-bit mask when $h \le 63$
($p \le 127$) and as a $128$-bit mask when $p \in \{131, 137, 139, 149\}$
($h \le 74$). Table~\ref{tab:overflow} shows that every integer quantity
remains many orders of magnitude below the capacity of its type across all
runs; each bound is also enforced by a runtime assertion. Compiler flags,
benchmarks, and further implementation details are recorded in the
\texttt{README} of the archive.

\begin{table}[ht]
\centering
\caption{Worst-case integer magnitudes across the verified $n = 8, \dots, 16$
  runs versus type capacities (all checked by explicit runtime assertions).}
\label{tab:overflow}
{\small
\begin{tabular}{@{}l l r r@{}}
\toprule
Quantity & C++ type & Worst-case value (at $n, p, l$) & Type / assert cap \\
\midrule
Numerator $4 T_{\mathrm{num}} M^2$ in $R(M)$ & \texttt{\_\_uint128\_t} & $3.35 \times 10^{19}$ ($16, 89, 1024$) & $3.40 \times 10^{38}$ \\
Mod-$p$ max sum $n p^2$ & \texttt{int32\_t} & $355{,}216$ ($16, 149, \text{---}$) & $2^{29} = 5.37 \times 10^{8}$ \\
Lift modulus $M = 2 l p$ & \texttt{uint64\_t} & $182{,}272$ ($16, 89, 1024$) & $2^{26} = 6.71 \times 10^{7}$ \\
Lift max sum $n M^2$ & \texttt{uint64\_t} & $5.32 \times 10^{11}$ ($16, 89, 1024$) & $2^{62} = 4.61 \times 10^{18}$ \\
Half-residue count $h = (p-1)/2$ & $64$/$128$-bit mask & $63$ ($p=127$) / $74$ ($p=149$) & $63$ / $75$ \\
\bottomrule
\end{tabular}}
\end{table}

\section{Computations, Cross-Checks, and Trust Boundary}\label{sec:computations}

\subsection{Summary of verified parameters and runtimes}
All computations were carried out on an $8$-core Linux workstation
(\texttt{x86-64}, AVX2, $31\text{ GB}$ RAM, \texttt{g++ -O3 -march=native -std=c++20 -pthread},
Python~$3.13$). Table~\ref{tab:master-summary} compiles the exact thresholds,
prime sets, big-integer contradiction slacks, standalone checker times, and C++
sieve wall times for every dimension $n = 8, \dots, 16$. Across all nine
dimensions:
\begin{itemize}[leftmargin=*,itemsep=1pt]
  \item $21$ Farkas certificate trees ($44{,}576$ leaves, $20.4\text{ MB}$ JSON)
    are verified in $187.5\text{ s}$ ($3.1\text{ min}$) total by four
    zero-dependency Python checkers importing only \texttt{fractions}, \texttt{json}, \texttt{math},
    \texttt{re}, and \texttt{sys}.
  \item $362$ required prime-lifting checks ($50$ 3-plane, $132$ 2-plane, $180$
    1D) traverse $771{,}726{,}131{,}505$ BnB nodes in $42{,}108.4\text{ s}$
    ($11.70\text{ h}$) total wall time: $5{,}179.3\text{ s}$ ($1.44\text{ h}$)
    for all eight classical-KZ dimensions $n = 8, \dots, 15$ (Theorem~A), plus
    $36{,}929.1\text{ s}$ ($10.26\text{ h}$) for $n = 16$ (Theorem~B).
\end{itemize}
We refer to the six C++20 verifiers \texttt{verify\_vop\_primes*.cpp} of
Appendix~\ref{app:manifest} by the tags \texttt{v1} (no suffix), \texttt{fast},
\texttt{v2}, \texttt{v3}, \texttt{v5}, and \texttt{v6}. For $n = 8, \dots, 12$, \texttt{v1}
parallelizes \emph{across} primes (one prime per thread), so reported wall times
are smaller than the sum of per-prime thread times in Appendix~\ref{app:primes}.
For $n = 13, \dots, 16$, the verifiers (\texttt{fast}, \texttt{v2}, \texttt{v3}, \texttt{v5}, \texttt{v6})
parallelize \emph{within} each prime across $8$ threads, so wall times equal the
exact sum of per-prime \texttt{bnb + lift} times.

\begin{table}[ht]
\centering
\caption{Master summary of verified parameters for $n = 8, \dots, 16$
  (\textup{3P}, \textup{2P}, \textup{1D}: the $3$-plane, $2$-plane, and line
  tiers). ``Slack'' is $(\mathcal{L}/\mathcal{R})^{1/m}$ for the strict product
  inequality $\mathcal{L} > \mathcal{R}$ of
  Proposition~\ref{prop:synthesis}\textup{(iii)--(v)}, written as
  $(\prod_{p} p)^2 > (D_{d,\mathrm{cert}}/(2(n-d)))^{n-d}$ with $m = n - d$
  for the plane tiers and as
  $(S_n \prod_{p} p)^2 > (A_{\mathrm{cert}}/n)^n$ with $m = n$ for the line
  tier. \texttt{cs\_thr\_sq} is the lifting threshold of the line tier: each
  orbit is lifted to the smallest $l$ for which $(lp)^2$ exceeds it, and it is
  at least $\rho_0 A_{\mathrm{cert}}$ in every row (with equality for
  $n \le 13$). The last two columns give the standalone Python verification
  times and the C++20 wall times.}
\label{tab:master-summary}
\resizebox{\textwidth}{!}{%
{\scriptsize\setlength{\tabcolsep}{2.8pt}
\begin{tabular}{@{}r l r l r r r@{}}
\toprule
$n$ & Subspace $g_{\min}$, prime set(s) & Sub.\ slack & 1D $g_{\min}$, \texttt{cs\_thr\_sq}, $P_1$ & 1D slack & Py check & C++ wall (s): 3P / 2P / 1D \\
\midrule
8  & \texttt{4}, $\{11..29\}$ (6) & $1.2540\times$ & \texttt{2}, $1.2\times 10^5$, $\{5..41\}$ (11) & $1.5547\times$ & \textsuperscript{a} & --- / $0.03$ / $0.03$ \\
9  & \texttt{4}, $\{13..41\}$ (8) & $1.7538\times$ & \texttt{2}, $5.0\times 10^5$, $\{5..47\}$ (13) & $1.6369\times$ & \textsuperscript{a} & --- / $0.30$ / $0.03$ \\
10 & \texttt{4}, $\{19..53\}$ (9) & $1.1902\times$ & \texttt{2}, $4.8\times 10^5$, $\{5..59\}\!\setminus\!\{11\}$ (14) & $1.5158\times$ & \textsuperscript{a} & --- / $0.75$ / $0.21$ \\
11 & \texttt{4}, $\{13..59\}$ (12) & $1.0165\times$ & \texttt{4}, $5.4\times 10^6$, $\{5..73\}\!\setminus\!\{19\}$ (18) & $1.0148\times$ & \textsuperscript{a} & --- / $0.94$ / $3.88$ \\
12 & \texttt{2}, $\{17..73\}$ (15) & $1.3412\times$ & \texttt{2}, $4.35\times 10^7$, $\{7..89\}\!\setminus\!\{19\}$ (20) & $1.0247\times$ & \textsuperscript{a} & --- / $13.27$ / $63.63$ \\
13 & \texttt{2}, $\{17..97\}$ (19) & $1.0612\times$ & \texttt{2}, $3.30\times 10^8$, $\{11..107\}\!\setminus\!\{19\}$ (23) & $1.0138\times$ & \textsuperscript{a} & --- / $65.75$ / $235.20$ \\
\midrule
14 & 3P: \texttt{4}, $\{19..83\}$ (16) & $1.9827\times$ & \texttt{2}, $4.50\times 10^8$, $\{11..113\}\!\setminus\!\{17,23\}$ (24) & $1.0076\times$ & $28.84\text{ s}$ & $132.27$ / $376.63$ / $1{,}073.85$ \\
   & 2P: \texttt{2}, $\{19,29..103\}$ (19) & $1.0058\times$ & & & & \\
15 & 3P: \texttt{4}, $\{37..103\}$ (16) & $1.0027\times$ & \texttt{2}, $6.65\times 10^8$, $\{13..131\}$\textsuperscript{b} (27) & $1.0534\times$ & $7.08\text{ s}$ & $515.14$ / $660.50$ / $2{,}036.84$ \\
   & 2P: \texttt{2}, $\{29..113\}$ (21) & $1.0131\times$ & & & & \\
\midrule
16 & 3P: \texttt{4}, $\{41..113\}$ (18) & $1.0208\times$ & \texttt{2}, $2.26\times 10^9$, $\{13..149\}$ (30) & $1.0127\times$ & $148.24\text{ s}$ & $2{,}119.27$ / $9{,}690.14$ / $25{,}119.68$ \\
   & 2P: \texttt{2}, $\{31..137\}$ (23) & $1.0130\times$ & & & & \\
\bottomrule
\end{tabular}}}
\par\smallskip
{\scriptsize
\textsuperscript{a}All six dimensions $n = 8, \dots, 13$ are checked together in $3.36\text{ s}$ by \texttt{check\_kz\_cert\_standalone.py}. Total wall time for $n = 8\text{--}11$ in \texttt{verify\_vop\_primes\_n8\_n11.log} is $6.23\text{ s}$ (including brief process overhead).
\textsuperscript{b}At $(n,p)=(15,23)$, $l=256$, $6{,}656$ shifted $e=4$ lifts are dropped per Lemma~\ref{lem:p23-fourier}.}
\end{table}

At $n = 16$, for every prime of the line tier all surviving lifts lie on the
signed-permuted line of $v^{(16)}$, and no filter is used; for
$p = 13, 19, 23$ the set $\mathcal{O}_p(T_{16}')$ is empty, and for $p = 107$
and $p = 149$ it consists of the single orbit of $v^{(16)}$ itself. The largest
single prime check in the paper is the line tier at $n = 16$, $p = 149$:
$168{,}852{,}278{,}280$ search nodes, $l = 512$, $lp = 76{,}288$
($(lp)^2 = 5.82 \times 10^9 > 2.25 \times 10^9 = \rho_0 A_{\mathrm{cert}}$),
and $256$ surviving lifts, all on the line, completed in
$10{,}654.6\text{ s}$ of search plus $10.54\text{ s}$ of lifting.

\subsection{Independent cross-checks}
The C++20 verifiers were developed in six stages of increasing optimization
(the files \texttt{verify\_vop\_primes*.cpp} of Appendix~\ref{app:manifest}).
Each stage was validated against simpler, independent implementations:
\begin{enumerate}[leftmargin=*,itemsep=2pt]
  \item \textbf{Naive multiset brute force:} $17/17$ exact orbit-count matches
    across $n = 8, \dots, 13$ and $p \in \{13, 17\}$.
  \item \textbf{Pure-Python exact \texttt{Fraction} lifter:} exact
    survivor-count matches for the line tier at $n = 8$, $p = 13$
    ($l = 2, 4, 8, 16, 32$: $32, 56, 16, 32, 64$); for the $2$-plane tier at
    $n = 11$, $p = 13$ ($0$) and at $n = 11$, $p = 17$ ($l = 2, 4$:
    $144, 660$ and $152, 720$); and for the orbit sets at $n = 12$, $p = 13$
    ($1$ for the line tier, $2$ for the $2$-plane tier).
  \item \textbf{C++20 vs.\ Python/Numba ($n = 11$):} identical orbit counts,
    search-node counts, and lift counts.
  \item \textbf{Dual-KZ uniqueness check ($n = 8$):} independently confirmed
    via a patched version of the dual-KZ search of \cite{Kah26} at
    $8/17 - 10^{-6}$ ($5{,}549\text{ s}$, $2{,}259{,}057$ enumerated vectors,
    yielding only permutations of $(1,2,3,4,5,7,9,11)$).
  \item \textbf{Successive verifier versions:} identical orbit, raw-tuple, and
    lift counts (in the notation of Appendix~\ref{app:primes}) at every step
    of the progression, on comparisons that cover all three tiers and both
    mask widths; the list of comparisons is in the \texttt{README} of the
    archive.
  \item \textbf{Plain reference search at the $128$-bit primes
    ($p = 131, 137, 139, 149$):} because $p \ge 131$ exercises the $128$-bit
    masks ($h = 65, 68, 69, 74$), the verifier for $n = 15$ was tested at
    $p = 131$ ($3/3$ matches on $n = 8, 9$) and the verifier for $n = 16$ at
    $p = 137, 139, 149$ against a separately written scalar search with
    \emph{no} bitmasks and \emph{no} min-ratio canonicalization, obtaining
    $9/9$ exact orbit-count matches: $(n, T) = (6, 31/100)$ gives
    $22, 23, 24$ orbits for $p = 137, 139, 149$; $(7, 73/180)$ gives
    $1, 1, 1$; and $(8, 8/17)$ gives $1, 1, 1$.
\end{enumerate}

\subsection{Trust boundary}
We summarize exactly what is verified and what remains an external or
unformalized input:
\begin{enumerate}[leftmargin=*,itemsep=2pt]
  \item \textbf{Pure-stdlib exact rational verification (\texttt{187.5 s} total):} All
    $21$ Farkas trees ($44{,}576$ leaves plus $8$ explicit \texttt{L}-nodes at
    $n = 16$), all exact values $d_n(v^{(n)}) = \Delta_n$, all nine
    relation-basis ranks and norm bounds, all subspace and GCD threshold
    inequalities, all forced small prime powers $S_n$, all $3$-plane
    combinatorial checks \eqref{eq:cb-3p-cond}, all $21$ big-integer product
    contradictions, and (for $n = 14, 15, 16$) programmatic parsing of the
    consolidated prime logs (forbidding duplicate lines and uncertified filters)
    are verified in pure Python standard library arithmetic with zero
    floating-point decisions.
  \item \textbf{Compiled integer verification:} The $362$ modular prime-lifting
    checks are executed by our C++20 programs (\texttt{v1}, \texttt{fast}, \texttt{v2}, \texttt{v3}, \texttt{v5},
    \texttt{v6}) using exact integer arithmetic guarded by runtime overflow assertions
    (Table~\ref{tab:overflow}) and validated by the cross-checks above. These
    programs have \emph{not} been formally verified in a proof assistant such as
    Lean or Coq.
  \item \textbf{External theorems:} $\Delta_7 = 73/180$ \cite{Kah26}; classical
    KZ inequalities $3 h_i \le 4 h_{i+1}$ and (for $n = 14, 15, 16$)
    $2 h_i \le 3 h_{i+2}$ \cite{KZ73,Sch87}; Archimedes' $\pi < 22/7$ and the
    Fourier series of $(\fracp{x} - \frac{1}{2})^2$ (at $(n,p)=(15,23)$); and
    \textbf{for $n = 16$ only}, Pendavingh and van~Zwam
    \cite[Theorems~6.1--6.2]{PvZ07} with positive error terms retained
    \eqref{eq:pvz-ineqs}.
\end{enumerate}

\section{Remarks and Outlook}\label{sec:remarks}

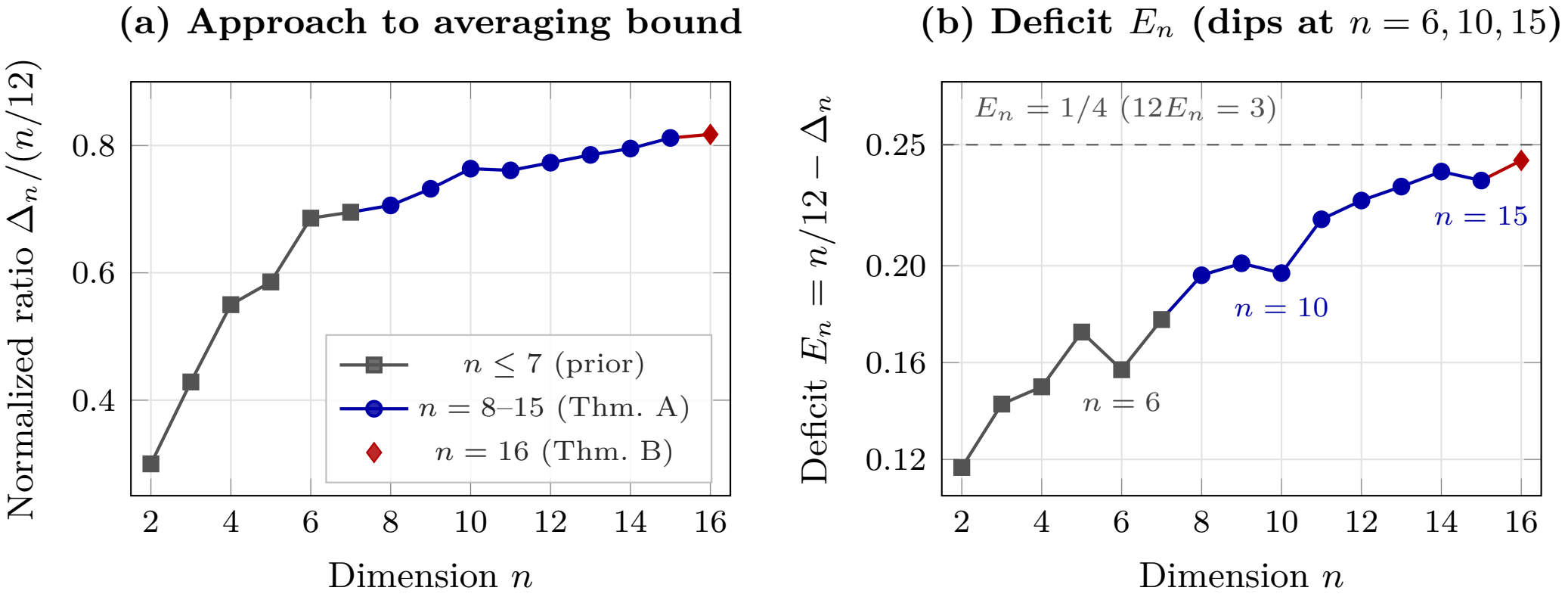
\begin{figure}[ht]
\centering
\begin{tikzpicture}
\begin{axis}[
  name=leftplot,
  width=0.43\textwidth,
  height=5.2cm,
  xlabel={Dimension $n$},
  ylabel={Normalized ratio $\Delta_n / (n/12)$},
  xmin=1.5, xmax=16.5,
  ymin=0.25, ymax=0.90,
  xtick={2,4,6,8,10,12,14,16},
  grid=major,
  grid style={gray!22},
  tick label style={font=\scriptsize},
  label style={font=\footnotesize},
  title={(a) Approach to averaging bound},
  title style={font=\footnotesize\bfseries},
  legend pos=south east,
  legend style={font=\tiny,draw=gray!50,fill=white,fill opacity=0.85},
]
\addplot[thick,blue!65!black,mark=none,forget plot] coordinates { (7,0.6952) (8,0.7059) };
\addplot[thick,red!70!black,mark=none,forget plot] coordinates { (15,0.8118) (16,0.8174) };
\addplot[thick,gray!65!black,mark=square*,mark size=1.7pt] coordinates {
  (2,0.3000) (3,0.4286) (4,0.5500) (5,0.5857) (6,0.6859) (7,0.6952)
};
\addlegendentry{$n \le 7$ (prior)}
\addplot[thick,blue!65!black,mark=*,mark size=1.8pt] coordinates {
  (8,0.7059) (9,0.7320) (10,0.7636) (11,0.7609) (12,0.7730) (13,0.7852) (14,0.7952) (15,0.8118)
};
\addlegendentry{$n=8\text{--}15$ (Thm.~A)}
\addplot[only marks,red!70!black,mark=diamond*,mark size=2.4pt] coordinates {
  (16,0.8174)
};
\addlegendentry{$n=16$ (Thm.~B)}
\end{axis}

\begin{axis}[
  at={(leftplot.east)},
  anchor=west,
  xshift=1.85cm,
  width=0.43\textwidth,
  height=5.2cm,
  xlabel={Dimension $n$},
  ylabel={Deficit $E_n = n/12 - \Delta_n$},
  xmin=1.5, xmax=16.5,
  ymin=0.105, ymax=0.276,
  xtick={2,4,6,8,10,12,14,16},
  ytick={0.12,0.16,0.20,0.25},
  yticklabels={$0.12$,$0.16$,$0.20$,$0.25$},
  grid=major,
  grid style={gray!22},
  tick label style={font=\scriptsize},
  label style={font=\footnotesize},
  title={(b) Deficit $E_n$ (dips at $n=6,10,15$)},
  title style={font=\footnotesize\bfseries},
]
\addplot[dashed,gray!70!black,domain=1.5:16.5] {0.25};
\node[font=\tiny,gray!60!black,anchor=south west] at (axis cs:1.9,0.2525) {$E_n = 1/4$ ($12E_n = 3$)};
\addplot[thick,blue!65!black,mark=none,forget plot] coordinates { (7,0.177778) (8,0.196078) };
\addplot[thick,red!70!black,mark=none,forget plot] coordinates { (15,0.235207) (16,0.243506) };
\addplot[thick,gray!65!black,mark=square*,mark size=1.7pt] coordinates {
  (2,0.116667) (3,0.142857) (4,0.150000) (5,0.172619) (6,0.157051) (7,0.177778)
};
\addplot[thick,blue!65!black,mark=*,mark size=1.8pt] coordinates {
  (8,0.196078) (9,0.201010) (10,0.196970) (11,0.219188) (12,0.226950) (13,0.232711) (14,0.238916) (15,0.235207)
};
\addplot[only marks,red!70!black,mark=diamond*,mark size=2.4pt] coordinates {
  (16,0.243506)
};
\node[font=\tiny,gray!50!black,anchor=north] at (axis cs:6,0.154) {$n=6$};
\node[font=\tiny,blue!65!black,anchor=north] at (axis cs:10,0.193) {$n=10$};
\node[font=\tiny,blue!65!black,anchor=north] at (axis cs:15,0.231) {$n=15$};
\end{axis}
\end{tikzpicture}
\caption{Exact values of (a) the normalized ratio $\Delta_n / (n/12)$ and
  (b) the deficit $E_n = n/12 - \Delta_n$ for $2 \le n \le 16$. All three dips
  in $E_n$ ($n = 6, 10, 15$) correspond to unusually efficient small-norm
  directions; at $n = 16$, $12 E_{16} = 225/77 \approx 2.9221$ lies just below
  the threshold $3$ (dashed line $E_n = 1/4$).}
\label{fig:deficit}
\end{figure}

\begin{remark}[The deficit sequence $E_n = n/12 - \Delta_n$]\label{rem:deficit}
By \eqref{eq:tz-asymp}, $E_n$ diverges logarithmically (between $c\log(n+1)$ and
$C\log^3(n+1)$), so $\Delta_n / (n/12) \to 1$. Over $2 \le n \le 16$, however,
$E_n$ is conspicuously non-monotone (Figure~\ref{fig:deficit}), dipping three
times:
\begin{itemize}[leftmargin=*,itemsep=1pt]
  \item $n = 5 \to 6$: $E_5 = 29/168 \approx 0.1726 \to E_6 = 49/312 \approx 0.1571$,
  \item $n = 9 \to 10$: $E_9 = 199/990 \approx 0.2010 \to E_{10} = 13/66 \approx 0.1970$,
  \item $n = 14 \to 15$: $E_{14} = 5863/24540 \approx 0.2389 \to E_{15} = 159/676 \approx 0.2352$.
\end{itemize}
Even the normalized ratio $\Delta_n / (n/12)$ dips slightly once, from
$0.7636$ at $n = 10$ to $0.7609$ at $n = 11$, before climbing to $0.8174$ at
$n = 16$. At $n = 16$, $12 E_{16} = 225/77 \approx 2.9221$ remains just below
$3$ (gap $\Delta_{16} - 13/12 = 1/154 \approx 0.00649$).
\end{remark}

\begin{remark}[Structure of extremal directions]\label{rem:structure}
All four new maximizers for $n = 13, 14, 15, 16$ have a \emph{unique} attaining
time $t^* \in [0, \frac{1}{2}]$ and begin with almost every integer up to $11$,
exhibiting striking nested inclusions:
\[
  v^{(15)} = v^{(13)} \cup \{14, 19\}, \qquad
  v^{(16)} = v^{(14)} \cup \{3, 5\}.
\]
Moreover, $v^{(15)}$ has squared norm $1521 = 39^2$, substantially smaller than
$v^{(14)}$'s $2045$, accounting for the drop $E_{15} < E_{14}$. Notably, the
three dips in $E_n$ at $n = 6, 10, 15$ include the exceptionally short vector
$v^{(10)} = (1,1,2,3,4,5,6,7,8,9)$ ($\|v^{(10)}\|_2^2 = 286 < 990 = \|v^{(9)}\|_2^2$,
originally identified in the theta-block tables of \cite{GSZ26}).
\end{remark}

\begin{remark}[How the maximizers for $n = 14$ and $n = 15$ were found]\label{rem:found}
The sieve also served as a search tool. At $n = 14$ it did not close for the
initial candidate value $285/308$ (at $p = 17$), which led first to
$3829/4132$, attained by $(1,2,3,4,5,5,6,7,8,9,11,12,13,17)$, and then to the
unique maximizer, with value $7589/8180$. At $n = 15$, three weaker candidates
($2387/2386$, $3503/3484$, and $3493/3468$) were surpassed by $343/338$, which
widens the gap above $12/12 = 1$ by a factor of $35$, to
$5/338 \approx 0.01479$.
\end{remark}

\begin{remark}[Outlook for $n \ge 17$]\label{rem:outlook}
For $n = 17$, the $4$-plane averaging cutoff $(n - 4)/12 = 13/12 \approx 1.08333$
still lies strictly below $\Delta_{16} = 1007/924 \approx 1.08983$, so a
$3$-plane tier remains viable even if $12 E_{17}$ crosses $3$
(Remark~\ref{rem:b2-below-avg}). The primary barrier is computational: at
$n = 16$, the search-node counts of the line tier grew roughly as $p^{10.0}$
($32.1\text{B}$ at $p = 127$ to $168.9\text{B}$ at $p = 149$), with over
$97\%$ of the nodes in the branch $r = 2$ of
Proposition~\ref{prop:min-ratio}. Pushing to $n = 17$
($p \sim 157\text{--}167$) will benefit from distributing the search over
several machines and from stronger symmetry breaking or multi-row bounds
inside that branch.
\end{remark}

\section*{Data availability}
The four exact rational certificate files, four pure-stdlib Python standalone
verifiers, five certificate-generation scripts, six C++20 prime-lifting
verifiers, and seven archived log files ($26$ files total) are archived at
\texttt{https://doi.org/10.5281/zenodo.24962940}
 and the companion repository \texttt{MANIFEST.sha256}
(Appendix~\ref{app:manifest}). The archive also contains a \texttt{README}
recording implementation details that are not needed for the proofs: compiler
flags and benchmarks, the heuristics used to generate the certificate trees,
the comparisons between successive verifier versions, issues caught during
development, and three auxiliary results that may be useful in higher
dimensions.

\section*{Acknowledgments}
The author used a Gemini-based AI assistant
for implementing and optimizing the Python/C++20 verifiers
and running the computational checks.

\appendix

\section{Explicit Orthogonal Relation Bases (\texorpdfstring{$n = 8, \dots, 16$}{n = 8, ..., 16})}\label{app:bases}
Every row below is verified in exact rational arithmetic by the standalone
checkers to satisfy $R_r \cdot v^{(n)} = 0$, $\|R_r\|_2^2 \le \rho_0$, and
$\operatorname{rank}(R) = n - 1$.

\paragraph{$n = 8$, $v^{(8)} = (1,2,3,4,5,7,9,11)$ (rank $7/7$, $\rho_0 = 3$).}
\begin{center}\small
\begin{tabular}{@{}lll@{}}
$1 + 2 - 3 = 0$ & $1 + 3 - 4 = 0$ & $1 + 4 - 5 = 0$ \\
$2 + 3 - 5 = 0$ & $2 + 5 - 7 = 0$ & $2 + 7 - 9 = 0$ \\
$2 + 9 - 11 = 0$ &  &  \\
\end{tabular}
\end{center}

\paragraph{$n = 9$, $v^{(9)} = (2,3,5,7,8,11,13,15,18)$ (rank $8/8$, $\rho_0 = 5$).}
\begin{center}\small
\begin{tabular}{@{}lll@{}}
$2 + 3 - 5 = 0$ & $2 + 5 - 7 = 0$ & $2 + 11 - 13 = 0$ \\
$2 + 13 - 15 = 0$ & $3 + 5 - 8 = 0$ & $3 + 8 - 11 = 0$ \\
$3 + 15 - 18 = 0$ & $-2 + 3 - 5 - 7 + 11 = 0$ &  \\
\end{tabular}
\end{center}

\paragraph{$n = 10$, $v^{(10)} = (1,1,2,3,4,5,6,7,8,9)$ (rank $9/9$, $\rho_0 = 3$).}
\begin{center}\small
\begin{tabular}{@{}lll@{}}
$v_{1} -v_{2} = 0$ & $v_{1} +v_{2} -v_{3} = 0$ & $v_{1} +v_{3} -v_{4} = 0$ \\
$v_{1} +v_{4} -v_{5} = 0$ & $v_{1} +v_{5} -v_{6} = 0$ & $v_{1} +v_{6} -v_{7} = 0$ \\
$v_{1} +v_{7} -v_{8} = 0$ & $v_{1} +v_{8} -v_{9} = 0$ & $v_{1} +v_{9} -v_{10} = 0$ \\
\end{tabular}
\end{center}
\noindent{\footnotesize (Indexed by coordinates $v_j$ because $v_1 = v_2 = 1$; each row has $\|r\|_2^2 \le 3$.)}

\paragraph{$n = 11$, $v^{(11)} = (1,3,4,5,6,7,10,11,13,16,17)$ (rank $10/10$, $\rho_0 = 3$).}
\begin{center}\small
\begin{tabular}{@{}lll@{}}
$1 + 3 - 4 = 0$ & $1 + 4 - 5 = 0$ & $1 + 5 - 6 = 0$ \\
$1 + 6 - 7 = 0$ & $1 + 10 - 11 = 0$ & $1 + 16 - 17 = 0$ \\
$3 + 4 - 7 = 0$ & $3 + 7 - 10 = 0$ & $3 + 10 - 13 = 0$ \\
$3 + 13 - 16 = 0$ &  &  \\
\end{tabular}
\end{center}

\paragraph{$n = 12$, $v^{(12)} = (1,2,3,5,7,8,9,10,11,12,13,19)$ (rank $11/11$, $\rho_0 = 3$).}
\begin{center}\small
\begin{tabular}{@{}lll@{}}
$1 + 2 - 3 = 0$ & $1 + 7 - 8 = 0$ & $1 + 8 - 9 = 0$ \\
$1 + 9 - 10 = 0$ & $1 + 10 - 11 = 0$ & $1 + 11 - 12 = 0$ \\
$1 + 12 - 13 = 0$ & $2 + 3 - 5 = 0$ & $2 + 5 - 7 = 0$ \\
$2 + 7 - 9 = 0$ & $7 + 12 - 19 = 0$ &  \\
\end{tabular}
\end{center}

\paragraph{$n = 13$, $v^{(13)} = (1,2,3,4,5,6,7,8,9,10,11,13,17)$ (rank $12/12$, $\rho_0 = 3$).}
\begin{center}\small
\begin{tabular}{@{}lll@{}}
$1 + 2 - 3 = 0$ & $1 + 3 - 4 = 0$ & $1 + 4 - 5 = 0$ \\
$1 + 5 - 6 = 0$ & $1 + 6 - 7 = 0$ & $1 + 7 - 8 = 0$ \\
$1 + 8 - 9 = 0$ & $1 + 9 - 10 = 0$ & $1 + 10 - 11 = 0$ \\
$2 + 3 - 5 = 0$ & $2 + 11 - 13 = 0$ & $4 + 13 - 17 = 0$ \\
\end{tabular}
\end{center}

\paragraph{$n = 14$, $v^{(14)} = (1,2,4,6,7,8,9,10,11,13,15,17,19,23)$ (rank $13/13$, $\rho_0 = 3$).}
\begin{center}\small
\begin{tabular}{@{}lll@{}}
$1 + 6 - 7 = 0$ & $1 + 7 - 8 = 0$ & $1 + 8 - 9 = 0$ \\
$1 + 9 - 10 = 0$ & $1 + 10 - 11 = 0$ & $2 + 4 - 6 = 0$ \\
$2 + 6 - 8 = 0$ & $2 + 11 - 13 = 0$ & $2 + 13 - 15 = 0$ \\
$2 + 15 - 17 = 0$ & $2 + 17 - 19 = 0$ & $4 + 6 - 10 = 0$ \\
$4 + 19 - 23 = 0$ &  &  \\
\end{tabular}
\end{center}

\paragraph{$n = 15$, $v^{(15)} = (1,2,3,4,5,6,7,8,9,10,11,13,14,17,19)$ (rank $14/14$, $\rho_0 = 3$).}
\begin{center}\small
\begin{tabular}{@{}lll@{}}
$1 + 2 - 3 = 0$ & $1 + 3 - 4 = 0$ & $1 + 4 - 5 = 0$ \\
$1 + 5 - 6 = 0$ & $1 + 6 - 7 = 0$ & $1 + 7 - 8 = 0$ \\
$1 + 8 - 9 = 0$ & $1 + 9 - 10 = 0$ & $1 + 10 - 11 = 0$ \\
$2 + 11 - 13 = 0$ & $1 + 13 - 14 = 0$ & $3 + 14 - 17 = 0$ \\
$2 + 17 - 19 = 0$ & $2 + 3 - 5 = 0$ &  \\
\end{tabular}
\end{center}

\paragraph{$n = 16$, $v^{(16)} = (1,2,3,4,5,6,7,8,9,10,11,13,15,17,19,23)$ (rank $15/15$, $\rho_0 = 3$).}
\begin{center}\small
\begin{tabular}{@{}lll@{}}
$1 + 2 - 3 = 0$ & $1 + 3 - 4 = 0$ & $1 + 4 - 5 = 0$ \\
$1 + 5 - 6 = 0$ & $1 + 6 - 7 = 0$ & $1 + 7 - 8 = 0$ \\
$1 + 8 - 9 = 0$ & $1 + 9 - 10 = 0$ & $1 + 10 - 11 = 0$ \\
$2 + 11 - 13 = 0$ & $2 + 13 - 15 = 0$ & $2 + 15 - 17 = 0$ \\
$2 + 17 - 19 = 0$ & $4 + 19 - 23 = 0$ & $2 + 3 - 5 = 0$ \\
\end{tabular}
\end{center}

\section{Complete Per-Prime Verification Logs (\texorpdfstring{$n = 8, \dots, 16$}{n = 8, ..., 16})}\label{app:primes}
All $362$ required prime checks ($50$ for the $3$-plane tiers, $132$ for the
$2$-plane tiers, $180$ for the line tiers) passed; every line-tier check ended
with no surviving lift off the signed-permuted line of $v^{(n)}$ (after the
single filter at $(n, p) = (15, 23)$) and, whenever $\mathcal{O}_p(T_n')$ is
nonempty, with $(lp)^2 > \rho_0 A_{\mathrm{cert}}$.
All tables below are generated programmatically from the archived logs, and
use the following notation.
\begin{itemize}[leftmargin=*,itemsep=1pt]
  \item \textup{3P}, \textup{2P}, \textup{1D}: the $3$-plane, $2$-plane, and
    line tiers, with thresholds $T = b_3$, $b_2$, $T_n'$ and the indicated
    $g_{\min}$.
  \item \emph{Orbits}: the number $|\mathcal{O}_p(T)|$ of surviving orbits
    modulo $p$. \emph{Raw}: the number of surviving tuples found by the search
    before reduction to orbit representatives (Section~\ref{sec:bnb}).
    \emph{BnB nodes}: the number of nodes of the branch-and-bound search tree.
  \item Plane tiers: $k := \log_2 l$ is the lifting exponent, and
    \emph{max~$k$} is its largest value over the orbits of $p$. An entry
    ``$k{=}\kappa$:~$a/b$'' under \emph{Closing ratio} records an instance of
    the closing inequality \eqref{eq:dplane-thr} reported by the verifier for
    that prime, namely $a$ surviving lifts at $l = 2^\kappa$ against the
    bound $b = (2^d - 1)(l/2)^d$.
  \item Line tiers: $l$ is the final lifting modulus, the smallest power of
    two for which $(lp)^2$ exceeds the threshold \texttt{cs\_thr\_sq}
    ($\ge \rho_0 A_{\mathrm{cert}}$; see Table~\ref{tab:master-summary}), and
    $l = 1$ when there is no orbit. \emph{$v^{(n)}$ lifts}: the number of
    surviving lifts modulo $lp$ on the signed-permuted line of $v^{(n)}$.
    \emph{Other}: the number of surviving lifts off that line (after the
    filter at $(n, p) = (15, 23)$); it is $0$ in every row.
  \item \emph{BnB / lift (s)}: the times for the search modulo $p$ and for the
    lifting. For $n = 8, \dots, 12$ the verifier parallelizes across primes,
    so the per-prime sums reflect cumulative thread time rather than wall
    clock time (see Table~\ref{tab:master-summary}).
\end{itemize}

\subsection*{Dimension \texorpdfstring{$n = 8$}{n = 8}}
\noindent\textbf{2P: 2-plane ($b_2 = 23/50$, $g_{\min} = 4$)} --- 6 primes, 5,392 BnB nodes, BnB 0.00\,s, lift 0.05\,s.\par\smallskip
{\scriptsize\setlength{\tabcolsep}{4pt}
\begin{longtable}{@{}rrrrrrr@{}}
\toprule
$p$ & Orbits & Raw & BnB nodes & $\max k$ & Closing ratio & BnB / lift (s) \\
\midrule
\endhead
11 & 1 & 5 & 42 & 4 & \texttt{k=4:128/192} & 0.0001 / 0.02 \\
13 & 3 & 11 & 90 & 4 & \texttt{k=4:128/192} & 0.0006 / 0.03 \\
17 & 5 & 21 & 296 & 3 & \texttt{k=3:32/48} & 0.0014 / 0.0048 \\
19 & 3 & 22 & 423 & 3 & \texttt{k=2:6/12} & 0.0002 / 0.0006 \\
23 & 7 & 52 & 1,124 & 3 & \texttt{k=1:2/3} & 0.0002 / 0.0020 \\
29 & 11 & 77 & 3,417 & 2 & \texttt{k=1:2/3} & 0.0007 / 0.0004 \\
\bottomrule
\end{longtable}}
\noindent\textbf{1D ($T_{8}' = 7999983/17000000$, $g_{\min} = 2$, $\mathrm{cs\_thr\_sq} = 120,000$)} --- 11 primes, 34,649 BnB nodes, BnB 0.03\,s, lift 0.07\,s.\par\smallskip
{\scriptsize\setlength{\tabcolsep}{4pt}
\begin{longtable}{@{}rrrrrrrr@{}}
\toprule
$p$ & Orbits & BnB nodes & $l$ & $lp$ & $v^{(n)}$ lifts & Other & BnB / lift (s) \\
\midrule
\endhead
5 & 0 & 4 & 1 & 5 & 0 & 0 & 0.0000 / 0.0000 \\
7 & 0 & 8 & 1 & 7 & 0 & 0 & 0.0000 / 0.0000 \\
11 & 0 & 35 & 1 & 11 & 0 & 0 & 0.0000 / 0.0000 \\
13 & 1 & 84 & 32 & 416 & 64 & 0 & 0.01 / 0.01 \\
17 & 4 & 280 & 32 & 544 & 128 & 0 & 0.01 / 0.01 \\
19 & 2 & 393 & 32 & 608 & 16 & 0 & 0.0002 / 0.01 \\
23 & 4 & 952 & 16 & 368 & 8 & 0 & 0.0003 / 0.01 \\
29 & 5 & 3,001 & 16 & 464 & 8 & 0 & 0.0007 / 0.01 \\
31 & 4 & 3,929 & 16 & 496 & 8 & 0 & 0.0027 / 0.01 \\
37 & 4 & 9,707 & 16 & 592 & 8 & 0 & 0.0033 / 0.0045 \\
41 & 8 & 16,256 & 16 & 656 & 8 & 0 & 0.01 / 0.01 \\
\bottomrule
\end{longtable}}
\subsection*{Dimension \texorpdfstring{$n = 9$}{n = 9}}
\noindent\textbf{2P: 2-plane ($b_2 = 53/100$, $g_{\min} = 4$)} --- 8 primes, 94,254 BnB nodes, BnB 0.04\,s, lift 0.67\,s.\par\smallskip
{\scriptsize\setlength{\tabcolsep}{4pt}
\begin{longtable}{@{}rrrrrrr@{}}
\toprule
$p$ & Orbits & Raw & BnB nodes & $\max k$ & Closing ratio & BnB / lift (s) \\
\midrule
\endhead
13 & 2 & 8 & 112 & 6 & \texttt{k=6:1536/3072} & 0.0001 / 0.30 \\
17 & 3 & 20 & 419 & 6 & \texttt{k=4:176/192} & 0.0002 / 0.14 \\
19 & 7 & 39 & 703 & 4 & \texttt{k=4:160/192} & 0.0002 / 0.05 \\
23 & 10 & 76 & 1,864 & 4 & \texttt{k=3:40/48} & 0.0005 / 0.03 \\
29 & 30 & 249 & 6,832 & 5 & \texttt{k=2:10/12} & 0.01 / 0.05 \\
31 & 38 & 310 & 9,694 & 4 & \texttt{k=2:10/12} & 0.0029 / 0.03 \\
37 & 47 & 391 & 26,895 & 4 & \texttt{k=1:2/3} & 0.01 / 0.03 \\
41 & 63 & 545 & 47,735 & 4 & \texttt{k=1:2/3} & 0.02 / 0.03 \\
\bottomrule
\end{longtable}}
\noindent\textbf{1D ($T_{9}' = 54349901/99000000$, $g_{\min} = 2$, $\mathrm{cs\_thr\_sq} = 500,000$)} --- 13 primes, 188,676 BnB nodes, BnB 0.06\,s, lift 0.09\,s.\par\smallskip
{\scriptsize\setlength{\tabcolsep}{4pt}
\begin{longtable}{@{}rrrrrrrr@{}}
\toprule
$p$ & Orbits & BnB nodes & $l$ & $lp$ & $v^{(n)}$ lifts & Other & BnB / lift (s) \\
\midrule
\endhead
5 & 0 & 4 & 1 & 5 & 0 & 0 & 0.0000 / 0.0000 \\
7 & 0 & 7 & 1 & 7 & 0 & 0 & 0.0000 / 0.0000 \\
11 & 0 & 42 & 1 & 11 & 0 & 0 & 0.0000 / 0.0000 \\
13 & 1 & 93 & 64 & 832 & 0 & 0 & 0.0001 / 0.01 \\
17 & 1 & 333 & 64 & 1,088 & 64 & 0 & 0.0001 / 0.01 \\
19 & 4 & 553 & 64 & 1,216 & 64 & 0 & 0.0002 / 0.02 \\
23 & 2 & 1,491 & 32 & 736 & 64 & 0 & 0.0007 / 0.01 \\
29 & 9 & 5,068 & 32 & 928 & 32 & 0 & 0.0013 / 0.01 \\
31 & 6 & 7,287 & 32 & 992 & 32 & 0 & 0.0020 / 0.01 \\
37 & 6 & 19,693 & 32 & 1,184 & 16 & 0 & 0.0050 / 0.02 \\
41 & 7 & 34,270 & 32 & 1,312 & 16 & 0 & 0.01 / 0.01 \\
43 & 9 & 45,320 & 32 & 1,376 & 16 & 0 & 0.02 / 0.01 \\
47 & 5 & 74,515 & 16 & 752 & 8 & 0 & 0.02 / 0.0016 \\
\bottomrule
\end{longtable}}
\subsection*{Dimension \texorpdfstring{$n = 10$}{n = 10}}
\noindent\textbf{2P: 2-plane ($b_2 = 3/5$, $g_{\min} = 4$)} --- 9 primes, 1,224,732 BnB nodes, BnB 0.45\,s, lift 3.23\,s.\par\smallskip
{\scriptsize\setlength{\tabcolsep}{4pt}
\begin{longtable}{@{}rrrrrrr@{}}
\toprule
$p$ & Orbits & Raw & BnB nodes & $\max k$ & Closing ratio & BnB / lift (s) \\
\midrule
\endhead
19 & 10 & 72 & 1,029 & 6 & \texttt{k=5:512/768} & 0.0003 / 0.74 \\
23 & 18 & 149 & 3,209 & 6 & \texttt{k=4:160/192} & 0.0014 / 0.75 \\
29 & 37 & 317 & 12,611 & 5 & \texttt{k=3:44/48} & 0.0031 / 0.45 \\
31 & 57 & 517 & 18,934 & 5 & \texttt{k=3:44/48} & 0.01 / 0.21 \\
37 & 94 & 860 & 58,642 & 6 & \texttt{k=3:44/48} & 0.03 / 0.46 \\
41 & 134 & 1,261 & 111,474 & 5 & \texttt{k=2:10/12} & 0.03 / 0.13 \\
43 & 136 & 1,306 & 152,543 & 5 & \texttt{k=3:44/48} & 0.09 / 0.19 \\
47 & 158 & 1,511 & 272,208 & 5 & \texttt{k=3:44/48} & 0.09 / 0.18 \\
53 & 189 & 1,811 & 594,082 & 4 & \texttt{k=2:10/12} & 0.20 / 0.13 \\
\bottomrule
\end{longtable}}
\noindent\textbf{1D ($T_{10}' = 6999989/11000000$, $g_{\min} = 2$, $\mathrm{cs\_thr\_sq} = 480,000$)} --- 14 primes, 1,243,771 BnB nodes, BnB 0.41\,s, lift 0.14\,s.\par\smallskip
{\scriptsize\setlength{\tabcolsep}{4pt}
\begin{longtable}{@{}rrrrrrrr@{}}
\toprule
$p$ & Orbits & BnB nodes & $l$ & $lp$ & $v^{(n)}$ lifts & Other & BnB / lift (s) \\
\midrule
\endhead
5 & 0 & 4 & 1 & 5 & 0 & 0 & 0.0002 / 0.0000 \\
7 & 0 & 6 & 1 & 7 & 0 & 0 & 0.0000 / 0.0000 \\
13 & 1 & 96 & 64 & 832 & 512 & 0 & 0.0001 / 0.05 \\
17 & 1 & 404 & 64 & 1,088 & 64 & 0 & 0.0002 / 0.01 \\
19 & 1 & 732 & 64 & 1,216 & 32 & 0 & 0.0004 / 0.01 \\
23 & 2 & 2,006 & 32 & 736 & 16 & 0 & 0.0006 / 0.01 \\
29 & 5 & 7,389 & 32 & 928 & 16 & 0 & 0.0018 / 0.01 \\
31 & 2 & 11,144 & 32 & 992 & 16 & 0 & 0.0029 / 0.01 \\
37 & 2 & 32,206 & 32 & 1,184 & 16 & 0 & 0.01 / 0.01 \\
41 & 3 & 61,883 & 32 & 1,312 & 16 & 0 & 0.02 / 0.01 \\
43 & 7 & 82,052 & 32 & 1,376 & 16 & 0 & 0.03 / 0.01 \\
47 & 1 & 142,765 & 16 & 752 & 8 & 0 & 0.05 / 0.0028 \\
53 & 1 & 306,995 & 16 & 848 & 8 & 0 & 0.10 / 0.0024 \\
59 & 2 & 596,089 & 16 & 944 & 8 & 0 & 0.20 / 0.0040 \\
\bottomrule
\end{longtable}}
\subsection*{Dimension \texorpdfstring{$n = 11$}{n = 11}}
\noindent\textbf{2P: 2-plane ($b_2 = 17/25$, $g_{\min} = 4$)} --- 12 primes, 5,379,519 BnB nodes, BnB 1.55\,s, lift 1.06\,s.\par\smallskip
{\scriptsize\setlength{\tabcolsep}{4pt}
\begin{longtable}{@{}rrrrrrr@{}}
\toprule
$p$ & Orbits & Raw & BnB nodes & $\max k$ & Closing ratio & BnB / lift (s) \\
\midrule
\endhead
13 & 0 & 0 & 151 & 0 & --- & 0.0000 / 0.0000 \\
17 & 2 & 16 & 759 & 5 & \texttt{k=5:704/768} & 0.0027 / 0.34 \\
19 & 4 & 34 & 1,341 & 4 & \texttt{k=3:40/48} & 0.0005 / 0.15 \\
23 & 12 & 99 & 4,507 & 4 & \texttt{k=4:176/192} & 0.0020 / 0.21 \\
29 & 36 & 346 & 20,064 & 3 & \texttt{k=2:8/12} & 0.01 / 0.12 \\
31 & 51 & 508 & 31,058 & 3 & \texttt{k=2:8/12} & 0.01 / 0.08 \\
37 & 81 & 844 & 103,923 & 3 & \texttt{k=1:2/3} & 0.03 / 0.04 \\
41 & 101 & 1,063 & 211,509 & 2 & \texttt{k=1:2/3} & 0.06 / 0.03 \\
43 & 106 & 1,124 & 298,319 & 2 & \texttt{k=1:2/3} & 0.09 / 0.02 \\
47 & 131 & 1,410 & 559,331 & 2 & \texttt{k=1:2/3} & 0.17 / 0.03 \\
53 & 151 & 1,622 & 1,317,858 & 2 & \texttt{k=1:2/3} & 0.36 / 0.02 \\
59 & 159 & 1,723 & 2,830,699 & 2 & \texttt{k=1:2/3} & 0.82 / 0.02 \\
\bottomrule
\end{longtable}}
\noindent\textbf{1D ($T_{11}' = 82999881/119000000$, $g_{\min} = 4$, $\mathrm{cs\_thr\_sq} = 5,400,000$)} --- 18 primes, 28,558,287 BnB nodes, BnB 10.93\,s, lift 0.84\,s.\par\smallskip
{\scriptsize\setlength{\tabcolsep}{4pt}
\begin{longtable}{@{}rrrrrrrr@{}}
\toprule
$p$ & Orbits & BnB nodes & $l$ & $lp$ & $v^{(n)}$ lifts & Other & BnB / lift (s) \\
\midrule
\endhead
5 & 0 & 4 & 1 & 5 & 0 & 0 & 0.0000 / 0.0000 \\
7 & 0 & 7 & 1 & 7 & 0 & 0 & 0.0000 / 0.0000 \\
11 & 0 & 52 & 1 & 11 & 0 & 0 & 0.0000 / 0.0000 \\
13 & 0 & 136 & 1 & 13 & 0 & 0 & 0.0000 / 0.0000 \\
17 & 1 & 624 & 256 & 4,352 & 0 & 0 & 0.0025 / 0.02 \\
23 & 5 & 3,626 & 128 & 2,944 & 512 & 0 & 0.0009 / 0.22 \\
29 & 10 & 15,843 & 128 & 3,712 & 128 & 0 & 0.01 / 0.11 \\
31 & 9 & 24,074 & 128 & 3,968 & 64 & 0 & 0.01 / 0.09 \\
37 & 19 & 78,379 & 64 & 2,368 & 32 & 0 & 0.02 / 0.03 \\
41 & 22 & 160,801 & 64 & 2,624 & 32 & 0 & 0.05 / 0.03 \\
43 & 21 & 222,279 & 64 & 2,752 & 32 & 0 & 0.07 / 0.07 \\
47 & 20 & 414,398 & 64 & 3,008 & 32 & 0 & 0.15 / 0.02 \\
53 & 12 & 954,587 & 64 & 3,392 & 32 & 0 & 0.35 / 0.03 \\
59 & 19 & 2,041,133 & 64 & 3,776 & 32 & 0 & 0.86 / 0.04 \\
61 & 10 & 2,578,856 & 64 & 3,904 & 32 & 0 & 0.89 / 0.04 \\
67 & 8 & 5,017,879 & 64 & 4,288 & 32 & 0 & 1.76 / 0.06 \\
71 & 8 & 7,669,244 & 64 & 4,544 & 32 & 0 & 3.03 / 0.05 \\
73 & 4 & 9,376,365 & 32 & 2,336 & 16 & 0 & 3.73 / 0.01 \\
\bottomrule
\end{longtable}}
\subsection*{Dimension \texorpdfstring{$n = 12$}{n = 12}}
\noindent\textbf{2P: 2-plane ($b_2 = 19/25$, $g_{\min} = 2$)} --- 15 primes, 100,282,229 BnB nodes, BnB 39.55\,s, lift 8.94\,s.\par\smallskip
{\scriptsize\setlength{\tabcolsep}{4pt}
\begin{longtable}{@{}rrrrrrr@{}}
\toprule
$p$ & Orbits & Raw & BnB nodes & $\max k$ & Closing ratio & BnB / lift (s) \\
\midrule
\endhead
17 & 5 & 25 & 882 & 6 & \texttt{k=6:2816/3072} & 0.0002 / 6.58 \\
19 & 3 & 21 & 1,825 & 6 & \texttt{k=4:160/192} & 0.0003 / 0.89 \\
23 & 11 & 107 & 6,345 & 4 & \texttt{k=3:32/48} & 0.0014 / 0.28 \\
29 & 24 & 241 & 30,041 & 3 & \texttt{k=2:8/12} & 0.01 / 0.17 \\
31 & 47 & 490 & 49,386 & 3 & \texttt{k=2:8/12} & 0.01 / 0.33 \\
37 & 85 & 910 & 182,228 & 2 & \texttt{k=1:2/3} & 0.05 / 0.09 \\
41 & 101 & 1,142 & 387,585 & 2 & \texttt{k=1:2/3} & 0.12 / 0.08 \\
43 & 108 & 1,226 & 555,286 & 2 & \texttt{k=1:2/3} & 0.17 / 0.08 \\
47 & 165 & 1,915 & 1,107,394 & 2 & \texttt{k=1:2/3} & 0.35 / 0.08 \\
53 & 195 & 2,272 & 2,815,178 & 1 & \texttt{k=1:2/3} & 1.68 / 0.10 \\
59 & 156 & 1,844 & 6,519,369 & 1 & \texttt{k=1:2/3} & 3.08 / 0.06 \\
61 & 134 & 1,553 & 8,392,931 & 2 & \texttt{k=1:1/3} & 3.44 / 0.07 \\
67 & 137 & 1,586 & 17,526,285 & 2 & \texttt{k=1:2/3} & 6.70 / 0.06 \\
71 & 94 & 1,120 & 27,688,990 & 1 & \texttt{k=1:1/3} & 10.71 / 0.04 \\
73 & 95 & 1,102 & 35,018,504 & 1 & \texttt{k=1:1/3} & 13.23 / 0.03 \\
\bottomrule
\end{longtable}}
\noindent\textbf{1D ($T_{12}' = 108999859/141000000$, $g_{\min} = 2$, $\mathrm{cs\_thr\_sq} = 43,500,000$)} --- 20 primes, 332,212,188 BnB nodes, BnB 161.61\,s, lift 7.67\,s.\par\smallskip
{\scriptsize\setlength{\tabcolsep}{4pt}
\begin{longtable}{@{}rrrrrrrr@{}}
\toprule
$p$ & Orbits & BnB nodes & $l$ & $lp$ & $v^{(n)}$ lifts & Other & BnB / lift (s) \\
\midrule
\endhead
7 & 0 & 8 & 1 & 7 & 0 & 0 & 0.0000 / 0.0000 \\
11 & 0 & 62 & 1 & 11 & 0 & 0 & 0.0000 / 0.0000 \\
13 & 1 & 155 & 512 & 6,656 & 0 & 0 & 0.0000 / 0.90 \\
17 & 1 & 739 & 512 & 8,704 & 4,096 & 0 & 0.0002 / 2.60 \\
23 & 6 & 5,301 & 512 & 11,776 & 1,024 & 0 & 0.0014 / 1.00 \\
29 & 11 & 25,157 & 256 & 7,424 & 256 & 0 & 0.01 / 0.25 \\
31 & 13 & 41,089 & 256 & 7,936 & 256 & 0 & 0.01 / 0.24 \\
37 & 28 & 146,986 & 256 & 9,472 & 128 & 0 & 0.05 / 0.27 \\
41 & 33 & 314,811 & 256 & 10,496 & 128 & 0 & 0.11 / 0.25 \\
43 & 30 & 443,984 & 256 & 11,008 & 128 & 0 & 0.15 / 0.31 \\
47 & 45 & 891,689 & 256 & 12,032 & 128 & 0 & 0.32 / 0.38 \\
53 & 42 & 2,209,036 & 128 & 6,784 & 64 & 0 & 0.94 / 0.13 \\
59 & 30 & 5,061,495 & 128 & 7,552 & 64 & 0 & 2.52 / 0.15 \\
61 & 16 & 6,572,413 & 128 & 7,808 & 64 & 0 & 3.19 / 0.15 \\
67 & 15 & 13,635,348 & 128 & 8,576 & 64 & 0 & 6.90 / 0.17 \\
71 & 13 & 21,653,251 & 128 & 9,088 & 64 & 0 & 10.94 / 0.15 \\
73 & 16 & 26,668,913 & 128 & 9,344 & 64 & 0 & 13.82 / 0.16 \\
79 & 8 & 50,163,162 & 128 & 10,112 & 64 & 0 & 24.59 / 0.17 \\
83 & 5 & 74,222,792 & 128 & 10,624 & 64 & 0 & 34.64 / 0.19 \\
89 & 4 & 130,155,797 & 128 & 11,392 & 64 & 0 & 63.42 / 0.21 \\
\bottomrule
\end{longtable}}
\subsection*{Dimension \texorpdfstring{$n = 13$}{n = 13}}
\noindent\textbf{2P: 2-plane ($b_2 = 21/25$, $g_{\min} = 2$)} --- 19 primes, 1,903,404,913 BnB nodes, BnB 60.25\,s, lift 5.50\,s.\par\smallskip
{\scriptsize\setlength{\tabcolsep}{4pt}
\begin{longtable}{@{}rrrrrrr@{}}
\toprule
$p$ & Orbits & Raw & BnB nodes & $\max k$ & Closing ratio & BnB / lift (s) \\
\midrule
\endhead
17 & 0 & 0 & 1,117 & 0 & --- & 0.0001 / 0.0000 \\
19 & 5 & 44 & 2,176 & 7 & \texttt{k=6:2560/3072} & 0.0002 / 3.35 \\
23 & 12 & 118 & 7,700 & 4 & \texttt{k=3:32/48} & 0.0007 / 0.44 \\
29 & 32 & 356 & 38,264 & 3 & \texttt{k=2:8/12} & 0.0039 / 0.19 \\
31 & 38 & 428 & 64,093 & 3 & \texttt{k=2:8/12} & 0.01 / 0.16 \\
37 & 105 & 1,248 & 247,149 & 3 & \texttt{k=2:8/12} & 0.02 / 0.17 \\
41 & 110 & 1,341 & 560,367 & 2 & \texttt{k=1:2/3} & 0.05 / 0.13 \\
43 & 140 & 1,715 & 819,090 & 2 & \texttt{k=1:2/3} & 0.08 / 0.12 \\
47 & 175 & 2,190 & 1,702,201 & 2 & \texttt{k=1:2/3} & 0.05 / 0.13 \\
53 & 168 & 2,104 & 4,600,002 & 2 & \texttt{k=1:2/3} & 0.15 / 0.12 \\
59 & 184 & 2,352 & 11,385,395 & 1 & \texttt{k=1:2/3} & 0.36 / 0.12 \\
61 & 157 & 2,000 & 15,181,179 & 2 & \texttt{k=1:2/3} & 0.45 / 0.11 \\
67 & 170 & 2,169 & 34,081,938 & 1 & \texttt{k=1:1/3} & 1.02 / 0.13 \\
71 & 123 & 1,573 & 56,588,723 & 2 & \texttt{k=1:1/3} & 1.86 / 0.09 \\
73 & 113 & 1,455 & 71,656,705 & 1 & \texttt{k=1:1/3} & 2.31 / 0.08 \\
79 & 83 & 1,061 & 145,262,086 & 2 & \texttt{k=1:1/3} & 5.00 / 0.06 \\
83 & 85 & 1,094 & 227,126,498 & 1 & \texttt{k=1:1/3} & 6.36 / 0.06 \\
89 & 42 & 537 & 422,278,471 & 1 & \texttt{k=1:1/3} & 14.40 / 0.04 \\
97 & 32 & 412 & 911,801,759 & 1 & \texttt{k=1:1/3} & 28.13 / 0.02 \\
\bottomrule
\end{longtable}}
\noindent\textbf{1D ($T_{13}' = 204999759/241000000$, $g_{\min} = 2$, $\mathrm{cs\_thr\_sq} = 330,000,000$)} --- 23 primes, 5,968,680,563 BnB nodes, BnB 225.29\,s, lift 9.90\,s.\par\smallskip
{\scriptsize\setlength{\tabcolsep}{4pt}
\begin{longtable}{@{}rrrrrrrr@{}}
\toprule
$p$ & Orbits & BnB nodes & $l$ & $lp$ & $v^{(n)}$ lifts & Other & BnB / lift (s) \\
\midrule
\endhead
11 & 0 & 79 & 1 & 11 & 0 & 0 & 0.0000 / 0.0000 \\
13 & 0 & 174 & 1 & 13 & 0 & 0 & 0.0000 / 0.0000 \\
17 & 0 & 822 & 1 & 17 & 0 & 0 & 0.0001 / 0.0000 \\
23 & 5 & 6,965 & 1,024 & 23,552 & 2,048 & 0 & 0.0006 / 0.68 \\
29 & 14 & 33,540 & 1,024 & 29,696 & 512 & 0 & 0.0027 / 0.61 \\
31 & 9 & 55,386 & 1,024 & 31,744 & 512 & 0 & 0.0045 / 0.67 \\
37 & 49 & 221,372 & 512 & 18,944 & 256 & 0 & 0.02 / 0.37 \\
41 & 43 & 487,755 & 512 & 20,992 & 256 & 0 & 0.04 / 0.41 \\
43 & 41 & 737,571 & 512 & 22,016 & 256 & 0 & 0.06 / 0.43 \\
47 & 55 & 1,505,193 & 512 & 24,064 & 256 & 0 & 0.03 / 0.49 \\
53 & 45 & 3,980,748 & 512 & 27,136 & 256 & 0 & 0.15 / 0.53 \\
59 & 42 & 10,005,481 & 512 & 30,208 & 256 & 0 & 0.29 / 0.61 \\
61 & 39 & 13,421,623 & 512 & 31,232 & 256 & 0 & 0.50 / 0.60 \\
67 & 33 & 29,598,009 & 512 & 34,304 & 256 & 0 & 0.91 / 0.76 \\
71 & 22 & 48,898,842 & 256 & 18,176 & 128 & 0 & 1.74 / 0.31 \\
73 & 14 & 62,578,810 & 256 & 18,688 & 128 & 0 & 2.32 / 0.33 \\
79 & 12 & 125,320,625 & 256 & 20,224 & 128 & 0 & 4.31 / 0.36 \\
83 & 8 & 191,777,234 & 256 & 21,248 & 128 & 0 & 7.26 / 0.37 \\
89 & 4 & 360,316,850 & 256 & 22,784 & 128 & 0 & 13.26 / 0.40 \\
97 & 6 & 776,573,916 & 256 & 24,832 & 128 & 0 & 28.85 / 0.52 \\
101 & 2 & 1,124,857,718 & 256 & 25,856 & 128 & 0 & 41.94 / 0.46 \\
103 & 1 & 1,332,793,500 & 256 & 26,368 & 128 & 0 & 50.78 / 0.48 \\
107 & 1 & 1,885,508,350 & 256 & 27,392 & 128 & 0 & 72.82 / 0.50 \\
\bottomrule
\end{longtable}}
\subsection*{Dimension \texorpdfstring{$n = 14$}{n = 14}}
\noindent\textbf{3P: 3-plane ($b_3 = 9/10$, $g_{\min} = 4$)} --- 16 primes, 865,719,030 BnB nodes, BnB 43.97\,s, lift 88.31\,s.\par\smallskip
{\scriptsize\setlength{\tabcolsep}{4pt}
\begin{longtable}{@{}rrrrrrr@{}}
\toprule
$p$ & Orbits & Raw & BnB nodes & $\max k$ & Closing ratio & BnB / lift (s) \\
\midrule
\endhead
19 & 5 & 44 & 2,483 & 4 & \texttt{k=4:2368/3584} & 0.0003 / 27.41 \\
23 & 19 & 187 & 8,911 & 4 & \texttt{k=4:2808/3584} & 0.0012 / 18.04 \\
29 & 98 & 1,069 & 46,381 & 3 & \texttt{k=2:52/56} & 0.01 / 6.93 \\
31 & 153 & 1,746 & 80,699 & 3 & \texttt{k=2:52/56} & 0.01 / 5.72 \\
37 & 383 & 4,608 & 307,800 & 3 & \texttt{k=2:48/56} & 0.05 / 4.90 \\
41 & 661 & 8,280 & 724,485 & 3 & \texttt{k=1:6/7} & 0.11 / 3.76 \\
43 & 772 & 9,851 & 1,058,486 & 3 & \texttt{k=1:6/7} & 0.17 / 3.01 \\
47 & 1,182 & 15,341 & 2,227,684 & 2 & \texttt{k=1:6/7} & 0.10 / 2.42 \\
53 & 1,708 & 22,713 & 6,280,144 & 2 & \texttt{k=1:6/7} & 0.29 / 1.74 \\
59 & 2,083 & 28,144 & 16,299,862 & 2 & \texttt{k=1:6/7} & 0.73 / 2.02 \\
61 & 2,292 & 30,934 & 21,375,503 & 2 & \texttt{k=1:6/7} & 0.93 / 2.37 \\
67 & 2,423 & 33,078 & 49,974,550 & 2 & \texttt{k=1:5/7} & 2.32 / 2.09 \\
71 & 2,495 & 34,203 & 83,999,210 & 2 & \texttt{k=1:5/7} & 3.91 / 2.15 \\
73 & 2,296 & 31,452 & 107,606,441 & 2 & \texttt{k=1:5/7} & 5.18 / 2.01 \\
79 & 2,265 & 31,196 & 223,277,978 & 2 & \texttt{k=1:5/7} & 11.63 / 2.00 \\
83 & 1,874 & 25,812 & 352,448,413 & 2 & \texttt{k=1:4/7} & 18.53 / 1.73 \\
\bottomrule
\end{longtable}}
\noindent\textbf{2P: 2-plane ($b_2 = 23/25$, $g_{\min} = 2$)} --- 19 primes, 6,428,716,258 BnB nodes, BnB 367.67\,s, lift 8.96\,s.\par\smallskip
{\scriptsize\setlength{\tabcolsep}{4pt}
\begin{longtable}{@{}rrrrrrr@{}}
\toprule
$p$ & Orbits & Raw & BnB nodes & $\max k$ & Closing ratio & BnB / lift (s) \\
\midrule
\endhead
19 & 3 & 27 & 2,185 & 6 & \texttt{k=6:2048/3072} & 0.0002 / 3.40 \\
29 & 24 & 261 & 38,079 & 5 & \texttt{k=2:10/12} & 0.0044 / 0.81 \\
31 & 45 & 532 & 65,417 & 5 & \texttt{k=2:8/12} & 0.01 / 0.81 \\
37 & 84 & 1,043 & 264,612 & 3 & \texttt{k=2:10/12} & 0.04 / 0.45 \\
41 & 158 & 2,031 & 611,633 & 3 & \texttt{k=3:36/48} & 0.08 / 0.46 \\
43 & 126 & 1,655 & 911,405 & 3 & \texttt{k=3:36/48} & 0.12 / 0.30 \\
47 & 202 & 2,672 & 1,911,984 & 3 & \texttt{k=3:36/48} & 0.10 / 0.36 \\
53 & 199 & 2,668 & 5,207,680 & 3 & \texttt{k=3:36/48} & 0.27 / 0.33 \\
59 & 210 & 2,848 & 13,297,145 & 3 & \texttt{k=3:36/48} & 0.72 / 0.30 \\
61 & 201 & 2,733 & 17,845,310 & 3 & \texttt{k=3:36/48} & 0.83 / 0.29 \\
67 & 154 & 2,108 & 40,807,564 & 3 & \texttt{k=3:36/48} & 2.08 / 0.23 \\
71 & 144 & 1,978 & 69,022,108 & 3 & \texttt{k=3:36/48} & 2.33 / 0.25 \\
73 & 150 & 2,023 & 88,690,183 & 3 & \texttt{k=3:36/48} & 4.62 / 0.23 \\
79 & 105 & 1,437 & 182,431,398 & 3 & \texttt{k=3:36/48} & 10.10 / 0.21 \\
83 & 71 & 971 & 284,301,235 & 3 & \texttt{k=3:36/48} & 14.45 / 0.15 \\
89 & 74 & 1,014 & 548,515,593 & 3 & \texttt{k=3:36/48} & 28.10 / 0.13 \\
97 & 46 & 604 & 1,224,465,141 & 3 & \texttt{k=3:36/48} & 70.59 / 0.10 \\
101 & 30 & 387 & 1,801,885,555 & 3 & \texttt{k=3:36/48} & 109.12 / 0.07 \\
103 & 34 & 465 & 2,148,442,031 & 3 & \texttt{k=3:36/48} & 124.08 / 0.08 \\
\bottomrule
\end{longtable}}
\noindent\textbf{1D ($T_{14}' = 379449591/409000000$, $g_{\min} = 2$, $\mathrm{cs\_thr\_sq} = 450,000,000$)} --- 24 primes, 16,906,394,883 BnB nodes, BnB 1,065.94\,s, lift 7.91\,s.\par\smallskip
{\scriptsize\setlength{\tabcolsep}{4pt}
\begin{longtable}{@{}rrrrrrrr@{}}
\toprule
$p$ & Orbits & BnB nodes & $l$ & $lp$ & $v^{(n)}$ lifts & Other & BnB / lift (s) \\
\midrule
\endhead
11 & 0 & 72 & 1 & 11 & 0 & 0 & 0.0000 / 0.0000 \\
13 & 0 & 172 & 1 & 13 & 0 & 0 & 0.0000 / 0.0000 \\
19 & 2 & 2,108 & 2,048 & 38,912 & 0 & 0 & 0.0002 / 0.83 \\
29 & 16 & 36,032 & 1,024 & 29,696 & 2,048 & 0 & 0.0038 / 1.59 \\
31 & 28 & 60,720 & 1,024 & 31,744 & 1,024 & 0 & 0.01 / 0.91 \\
37 & 38 & 244,306 & 1,024 & 37,888 & 512 & 0 & 0.03 / 0.66 \\
41 & 56 & 566,174 & 1,024 & 41,984 & 512 & 0 & 0.07 / 0.62 \\
43 & 56 & 857,621 & 512 & 22,016 & 256 & 0 & 0.11 / 0.34 \\
47 & 91 & 1,737,901 & 512 & 24,064 & 256 & 0 & 0.06 / 0.42 \\
53 & 80 & 4,865,074 & 512 & 27,136 & 256 & 0 & 0.16 / 0.37 \\
59 & 73 & 12,192,639 & 512 & 30,208 & 256 & 0 & 0.56 / 0.24 \\
61 & 72 & 16,271,131 & 512 & 31,232 & 256 & 0 & 0.53 / 0.28 \\
67 & 44 & 38,018,138 & 512 & 34,304 & 256 & 0 & 1.85 / 0.21 \\
71 & 47 & 64,252,020 & 512 & 36,352 & 256 & 0 & 3.09 / 0.22 \\
73 & 45 & 83,929,500 & 512 & 37,376 & 256 & 0 & 2.82 / 0.24 \\
79 & 28 & 167,791,477 & 512 & 40,448 & 256 & 0 & 6.20 / 0.20 \\
83 & 21 & 266,625,728 & 256 & 21,248 & 128 & 0 & 10.14 / 0.12 \\
89 & 27 & 507,445,410 & 256 & 22,784 & 128 & 0 & 28.43 / 0.12 \\
97 & 7 & 1,120,979,232 & 256 & 24,832 & 128 & 0 & 52.76 / 0.09 \\
101 & 6 & 1,642,791,199 & 256 & 25,856 & 128 & 0 & 98.26 / 0.09 \\
103 & 10 & 2,014,872,188 & 256 & 26,368 & 128 & 0 & 120.29 / 0.10 \\
107 & 7 & 2,868,345,328 & 256 & 27,392 & 128 & 0 & 188.36 / 0.10 \\
109 & 5 & 3,367,142,241 & 256 & 27,904 & 128 & 0 & 208.06 / 0.08 \\
113 & 11 & 4,727,368,472 & 256 & 28,928 & 128 & 0 & 344.16 / 0.10 \\
\bottomrule
\end{longtable}}
\subsection*{Dimension \texorpdfstring{$n = 15$}{n = 15}}
\noindent\textbf{3P: 3-plane ($b_3 = 97/100$, $g_{\min} = 4$)} --- 16 primes, 5,574,610,884 BnB nodes, BnB 267.11\,s, lift 248.03\,s.\par\smallskip
{\scriptsize\setlength{\tabcolsep}{4pt}
\begin{longtable}{@{}rrrrrrr@{}}
\toprule
$p$ & Orbits & Raw & BnB nodes & $\max k$ & Closing ratio & BnB / lift (s) \\
\midrule
\endhead
37 & 763 & 2,371 & 160,090 & 4 & \texttt{k=2:50/56} & 0.03 / 38.01 \\
41 & 1,408 & 4,694 & 385,260 & 3 & \texttt{k=2:50/56} & 0.06 / 33.89 \\
43 & 1,970 & 7,073 & 591,891 & 3 & \texttt{k=1:6/7} & 0.14 / 49.95 \\
47 & 2,981 & 10,614 & 1,287,352 & 3 & \texttt{k=1:6/7} & 0.12 / 20.91 \\
53 & 5,213 & 18,744 & 3,716,877 & 3 & \texttt{k=2:50/56} & 0.34 / 11.56 \\
59 & 7,372 & 25,336 & 9,892,027 & 3 & \texttt{k=2:50/56} & 0.75 / 14.93 \\
61 & 8,014 & 27,512 & 13,314,604 & 3 & \texttt{k=2:50/56} & 1.03 / 7.58 \\
67 & 9,758 & 32,151 & 32,073,566 & 3 & \texttt{k=1:6/7} & 2.31 / 15.84 \\
71 & 10,160 & 31,891 & 54,810,173 & 3 & \texttt{k=1:6/7} & 3.97 / 6.37 \\
73 & 10,843 & 33,441 & 71,002,091 & 3 & \texttt{k=1:6/7} & 3.50 / 9.05 \\
79 & 10,584 & 30,893 & 150,237,525 & 3 & \texttt{k=1:6/7} & 7.55 / 6.58 \\
83 & 10,139 & 28,485 & 239,216,974 & 3 & \texttt{k=1:6/7} & 9.79 / 6.20 \\
89 & 9,472 & 25,317 & 465,184,667 & 3 & \texttt{k=1:6/7} & 20.67 / 14.89 \\
97 & 7,356 & 18,278 & 1,071,119,149 & 3 & \texttt{k=1:6/7} & 50.31 / 4.57 \\
101 & 6,276 & 15,183 & 1,575,628,694 & 3 & \texttt{k=1:5/7} & 75.65 / 3.97 \\
103 & 5,883 & 14,050 & 1,885,989,944 & 3 & \texttt{k=1:6/7} & 90.90 / 3.73 \\
\bottomrule
\end{longtable}}
\noindent\textbf{2P: 2-plane ($b_2 = 991/1000$, $g_{\min} = 2$)} --- 21 primes, 12,573,552,832 BnB nodes, BnB 642.27\,s, lift 18.23\,s.\par\smallskip
{\scriptsize\setlength{\tabcolsep}{4pt}
\begin{longtable}{@{}rrrrrrr@{}}
\toprule
$p$ & Orbits & Raw & BnB nodes & $\max k$ & Closing ratio & BnB / lift (s) \\
\midrule
\endhead
29 & 41 & 84 & 17,157 & 4 & \texttt{k=3:36/48} & 0.0020 / 3.87 \\
31 & 49 & 283 & 36,411 & 5 & \texttt{k=2:8/12} & 0.0044 / 5.47 \\
37 & 155 & 470 & 132,667 & 4 & \texttt{k=2:8/12} & 0.02 / 2.25 \\
41 & 228 & 802 & 316,165 & 3 & \texttt{k=1:2/3} & 0.04 / 0.89 \\
43 & 289 & 1,071 & 482,947 & 3 & \texttt{k=2:8/12} & 0.06 / 0.86 \\
47 & 456 & 1,668 & 1,060,718 & 3 & \texttt{k=2:8/12} & 0.07 / 0.80 \\
53 & 605 & 2,260 & 3,016,877 & 3 & \texttt{k=1:2/3} & 0.30 / 0.44 \\
59 & 713 & 2,508 & 7,972,240 & 2 & \texttt{k=1:2/3} & 0.63 / 0.44 \\
61 & 740 & 2,528 & 10,651,023 & 2 & \texttt{k=1:2/3} & 0.86 / 0.49 \\
67 & 752 & 2,462 & 25,368,375 & 2 & \texttt{k=1:2/3} & 2.18 / 0.44 \\
71 & 703 & 2,243 & 42,443,759 & 2 & \texttt{k=1:2/3} & 3.04 / 0.43 \\
73 & 669 & 2,054 & 56,281,114 & 2 & \texttt{k=1:1/3} & 2.62 / 0.42 \\
79 & 495 & 1,440 & 116,568,451 & 2 & \texttt{k=1:2/3} & 5.39 / 0.33 \\
83 & 460 & 1,243 & 185,569,494 & 2 & \texttt{k=1:1/3} & 8.62 / 0.29 \\
89 & 350 & 887 & 363,336,310 & 1 & \texttt{k=1:2/3} & 16.30 / 0.23 \\
97 & 241 & 567 & 824,697,860 & 1 & \texttt{k=1:1/3} & 40.51 / 0.15 \\
101 & 157 & 369 & 1,217,201,033 & 1 & \texttt{k=1:1/3} & 62.35 / 0.10 \\
103 & 161 & 380 & 1,486,679,024 & 1 & \texttt{k=1:1/3} & 76.08 / 0.11 \\
107 & 108 & 253 & 2,142,851,793 & 1 & \texttt{k=1:1/3} & 110.66 / 0.07 \\
109 & 117 & 261 & 2,521,780,065 & 1 & \texttt{k=1:1/3} & 133.58 / 0.08 \\
113 & 92 & 210 & 3,567,089,349 & 1 & \texttt{k=1:1/3} & 178.98 / 0.06 \\
\bottomrule
\end{longtable}}
\noindent\textbf{1D ($T_{15}' = 171499831/169000000$, $g_{\min} = 2$, $\mathrm{cs\_thr\_sq} = 665,000,000$)} --- 27 primes, 28,116,996,282 BnB nodes, BnB 1,946.66\,s, lift 90.18\,s.\par\smallskip
{\scriptsize\setlength{\tabcolsep}{4pt}
\begin{longtable}{@{}rrrrrrrr@{}}
\toprule
$p$ & Orbits & BnB nodes & $l$ & $lp$ & $v^{(n)}$ lifts & Other & BnB / lift (s) \\
\midrule
\endhead
13 & 0 & 140 & 1 & 13 & 0 & 0 & 0.0001 / 0.0000 \\
17 & 0 & 700 & 1 & 17 & 0 & 0 & 0.0001 / 0.0000 \\
19 & 1 & 635 & 2,048 & 38,912 & 0 & 0 & 0.0001 / 2.30 \\
23$^\dagger$ & 2 & 2,567 & 2,048 & 47,104 & 16,384 & 0 & 0.0004 / 24.09 \\
29 & 8 & 14,165 & 1,024 & 29,696 & 1,024 & 0 & 0.0022 / 2.00 \\
31 & 9 & 29,672 & 1,024 & 31,744 & 1,024 & 0 & 0.0046 / 1.88 \\
37 & 18 & 104,002 & 1,024 & 37,888 & 512 & 0 & 0.02 / 4.02 \\
41 & 23 & 247,455 & 1,024 & 41,984 & 512 & 0 & 0.05 / 4.14 \\
43 & 25 & 381,595 & 1,024 & 44,032 & 512 & 0 & 0.06 / 4.28 \\
47 & 48 & 824,941 & 1,024 & 48,128 & 512 & 0 & 0.10 / 4.88 \\
53 & 35 & 2,304,679 & 512 & 27,136 & 256 & 0 & 0.18 / 2.40 \\
59 & 33 & 6,036,742 & 512 & 30,208 & 256 & 0 & 0.71 / 2.80 \\
61 & 26 & 8,297,122 & 512 & 31,232 & 256 & 0 & 1.00 / 2.89 \\
67 & 8 & 19,303,468 & 512 & 34,304 & 256 & 0 & 1.99 / 3.11 \\
71 & 15 & 32,390,057 & 512 & 36,352 & 256 & 0 & 3.11 / 3.52 \\
73 & 6 & 42,547,094 & 512 & 37,376 & 256 & 0 & 2.42 / 2.94 \\
79 & 9 & 87,993,609 & 512 & 40,448 & 256 & 0 & 4.40 / 2.79 \\
83 & 8 & 142,433,133 & 512 & 42,496 & 256 & 0 & 6.52 / 2.95 \\
89 & 6 & 266,607,590 & 512 & 45,568 & 256 & 0 & 13.16 / 3.12 \\
97 & 1 & 596,497,717 & 512 & 49,664 & 256 & 0 & 30.95 / 3.51 \\
101 & 2 & 886,062,518 & 256 & 25,856 & 128 & 0 & 42.20 / 1.58 \\
103 & 1 & 1,063,095,432 & 256 & 26,368 & 128 & 0 & 55.23 / 1.62 \\
107 & 3 & 1,546,464,532 & 256 & 27,392 & 128 & 0 & 81.58 / 1.68 \\
109 & 2 & 1,856,642,795 & 256 & 27,904 & 128 & 0 & 100.38 / 1.72 \\
113 & 3 & 2,598,426,732 & 256 & 28,928 & 128 & 0 & 130.82 / 1.79 \\
127 & 2 & 8,032,770,509 & 256 & 32,512 & 128 & 0 & 478.93 / 2.04 \\
131 & 1 & 10,927,516,681 & 256 & 33,536 & 128 & 0 & 992.83 / 2.10 \\
\bottomrule
\end{longtable}}
\noindent{\scriptsize $^\dagger$At $p=23$, $l=256$, $6{,}656$ non-$v^{(15)}$ shifted $e=4$ lifts were dropped per Lemma~\ref{lem:p23-fourier}: $(1,1,2,3)$ ($1{,}536$), $(1,3,126,127)$ ($3{,}072$), and $(1,4,5,6)$ ($2{,}048$).}
\par\smallskip
\subsection*{Dimension \texorpdfstring{$n = 16$}{n = 16}}
\noindent\textbf{3P: 3-plane ($b_3 = 211/200$, $g_{\min} = 4$)} --- 18 primes, 51,543,209,495 BnB nodes, BnB 1,887.89\,s, lift 231.38\,s.\par\smallskip
{\scriptsize\setlength{\tabcolsep}{4pt}
\begin{longtable}{@{}rrrrrrr@{}}
\toprule
$p$ & Orbits & Raw & BnB nodes & $\max k$ & Closing ratio & BnB / lift (s) \\
\midrule
\endhead
41 & 1,063 & 3,677 & 672,311 & 3 & \texttt{k=2:52/56} & 0.08 / 49.61 \\
43 & 1,244 & 4,725 & 1,051,664 & 3 & \texttt{k=2:48/56} & 0.12 / 36.92 \\
47 & 2,045 & 7,689 & 2,414,051 & 3 & \texttt{k=1:6/7} & 0.14 / 25.44 \\
53 & 3,741 & 14,465 & 7,540,558 & 3 & \texttt{k=2:50/56} & 0.40 / 16.26 \\
59 & 5,036 & 19,172 & 21,395,159 & 3 & \texttt{k=1:6/7} & 1.08 / 10.53 \\
61 & 5,688 & 21,534 & 29,320,411 & 3 & \texttt{k=1:6/7} & 1.95 / 10.29 \\
67 & 6,983 & 25,684 & 75,126,113 & 3 & \texttt{k=1:6/7} & 3.68 / 9.33 \\
71 & 6,964 & 24,530 & 129,850,205 & 3 & \texttt{k=2:50/56} & 6.00 / 9.08 \\
73 & 6,991 & 24,021 & 175,746,506 & 3 & \texttt{k=2:50/56} & 5.24 / 8.63 \\
79 & 6,968 & 22,794 & 386,792,313 & 3 & \texttt{k=2:50/56} & 11.73 / 9.05 \\
83 & 6,819 & 21,456 & 639,767,839 & 3 & \texttt{k=1:6/7} & 20.11 / 8.84 \\
89 & 5,591 & 16,555 & 1,314,788,329 & 3 & \texttt{k=2:50/56} & 45.26 / 6.98 \\
97 & 4,179 & 11,681 & 3,181,878,719 & 3 & \texttt{k=2:50/56} & 107.92 / 5.89 \\
101 & 3,529 & 9,364 & 4,812,725,641 & 3 & \texttt{k=1:5/7} & 192.65 / 5.11 \\
103 & 3,260 & 8,607 & 5,928,415,227 & 3 & \texttt{k=2:50/56} & 207.30 / 5.55 \\
107 & 2,663 & 6,820 & 8,804,152,969 & 3 & \texttt{k=2:50/56} & 310.98 / 4.38 \\
109 & 2,446 & 6,110 & 10,654,579,230 & 3 & \texttt{k=1:5/7} & 383.44 / 4.53 \\
113 & 2,050 & 5,085 & 15,376,992,250 & 3 & \texttt{k=2:50/56} & 589.83 / 4.96 \\
\bottomrule
\end{longtable}}
\noindent\textbf{2P: 2-plane ($b_2 = 539/500$, $g_{\min} = 2$)} --- 23 primes, 211,953,852,497 BnB nodes, BnB 9,676.65\,s, lift 13.49\,s.\par\smallskip
{\scriptsize\setlength{\tabcolsep}{4pt}
\begin{longtable}{@{}rrrrrrr@{}}
\toprule
$p$ & Orbits & Raw & BnB nodes & $\max k$ & Closing ratio & BnB / lift (s) \\
\midrule
\endhead
31 & 32 & 252 & 55,106 & 5 & \texttt{k=3:32/48} & 0.01 / 4.76 \\
37 & 91 & 271 & 208,237 & 4 & \texttt{k=1:2/3} & 0.02 / 2.10 \\
41 & 130 & 449 & 523,445 & 2 & \texttt{k=1:2/3} & 0.05 / 1.24 \\
43 & 144 & 593 & 842,573 & 2 & \texttt{k=1:2/3} & 0.09 / 0.46 \\
47 & 188 & 749 & 1,941,328 & 2 & \texttt{k=1:2/3} & 0.15 / 0.46 \\
53 & 288 & 1,124 & 5,814,808 & 2 & \texttt{k=1:2/3} & 0.27 / 0.97 \\
59 & 362 & 1,376 & 16,394,654 & 2 & \texttt{k=1:1/3} & 1.19 / 0.58 \\
61 & 378 & 1,426 & 22,764,692 & 2 & \texttt{k=1:2/3} & 1.16 / 0.61 \\
67 & 326 & 1,187 & 57,273,484 & 2 & \texttt{k=1:2/3} & 4.33 / 0.51 \\
71 & 273 & 977 & 99,628,161 & 1 & \texttt{k=1:1/3} & 6.73 / 0.36 \\
73 & 242 & 818 & 135,255,231 & 2 & \texttt{k=1:1/3} & 4.50 / 0.31 \\
79 & 208 & 656 & 293,327,564 & 1 & \texttt{k=1:1/3} & 10.32 / 0.28 \\
83 & 153 & 467 & 482,603,179 & 1 & \texttt{k=1:1/3} & 17.35 / 0.21 \\
89 & 92 & 280 & 971,226,674 & 1 & \texttt{k=1:1/3} & 36.75 / 0.13 \\
97 & 53 & 134 & 2,340,205,182 & 1 & \texttt{k=1:1/3} & 111.38 / 0.07 \\
101 & 44 & 123 & 3,527,397,199 & 1 & \texttt{k=1:1/3} & 123.87 / 0.06 \\
103 & 38 & 95 & 4,385,118,148 & 1 & \texttt{k=1:1/3} & 158.65 / 0.05 \\
107 & 30 & 79 & 6,461,778,172 & 1 & \texttt{k=1:1/3} & 239.12 / 0.04 \\
109 & 31 & 70 & 7,769,098,818 & 1 & \texttt{k=1:1/3} & 333.70 / 0.04 \\
113 & 22 & 51 & 11,396,776,788 & 2 & \texttt{k=1:1/3} & 450.75 / 0.08 \\
127 & 8 & 21 & 37,846,869,853 & 1 & \texttt{k=1:1/3} & 1,704.8 / 0.06 \\
131 & 7 & 17 & 52,330,041,560 & 1 & \texttt{k=1:1/3} & 2,390.4 / 0.05 \\
137 & 7 & 16 & 83,808,707,641 & 1 & \texttt{k=1:1/3} & 4,081.1 / 0.05 \\
\bottomrule
\end{longtable}}
\noindent\textbf{1D ($T_{16}' = 251749769/231000000$, $g_{\min} = 2$, $\mathrm{cs\_thr\_sq} = 2,260,000,000$)} --- 30 primes, 429,421,770,171 BnB nodes, BnB 24,791.53\,s, lift 328.14\,s.\par\smallskip
{\scriptsize\setlength{\tabcolsep}{4pt}
\begin{longtable}{@{}rrrrrrrr@{}}
\toprule
$p$ & Orbits & BnB nodes & $l$ & $lp$ & $v^{(n)}$ lifts & Other & BnB / lift (s) \\
\midrule
\endhead
13 & 0 & 161 & 1 & 13 & 0 & 0 & 0.0003 / 0.0000 \\
17 & 2 & 842 & 4,096 & 69,632 & 0 & 0 & 0.0001 / 80.96 \\
19 & 0 & 896 & 1 & 19 & 0 & 0 & 0.0001 / 0.0000 \\
23 & 0 & 3,484 & 1 & 23 & 0 & 0 & 0.0002 / 0.0000 \\
29 & 13 & 21,907 & 2,048 & 59,392 & 4,096 & 0 & 0.0020 / 11.31 \\
31 & 18 & 49,292 & 2,048 & 63,488 & 2,048 & 0 & 0.0045 / 6.06 \\
37 & 37 & 184,094 & 2,048 & 75,776 & 1,024 & 0 & 0.02 / 4.35 \\
41 & 56 & 469,596 & 2,048 & 83,968 & 1,024 & 0 & 0.05 / 13.57 \\
43 & 55 & 746,411 & 2,048 & 88,064 & 1,024 & 0 & 0.07 / 14.23 \\
47 & 61 & 1,687,270 & 1,024 & 48,128 & 512 & 0 & 0.08 / 6.97 \\
53 & 74 & 5,119,354 & 1,024 & 54,272 & 512 & 0 & 0.40 / 7.83 \\
59 & 84 & 14,428,798 & 1,024 & 60,416 & 512 & 0 & 0.74 / 8.68 \\
61 & 64 & 20,144,271 & 1,024 & 62,464 & 512 & 0 & 0.93 / 8.93 \\
67 & 32 & 49,700,144 & 1,024 & 68,608 & 512 & 0 & 3.41 / 9.61 \\
71 & 41 & 87,576,616 & 1,024 & 72,704 & 512 & 0 & 4.09 / 10.48 \\
73 & 31 & 116,280,139 & 1,024 & 74,752 & 512 & 0 & 3.86 / 10.92 \\
79 & 25 & 257,614,426 & 1,024 & 80,896 & 512 & 0 & 8.10 / 11.75 \\
83 & 9 & 424,549,982 & 1,024 & 84,992 & 512 & 0 & 15.13 / 11.97 \\
89 & 13 & 831,772,001 & 1,024 & 91,136 & 512 & 0 & 28.72 / 18.24 \\
97 & 8 & 1,973,186,067 & 512 & 49,664 & 256 & 0 & 85.21 / 6.55 \\
101 & 4 & 3,015,714,469 & 512 & 51,712 & 256 & 0 & 106.47 / 7.00 \\
103 & 4 & 3,707,074,680 & 512 & 52,736 & 256 & 0 & 134.46 / 7.03 \\
107 & 1 & 5,431,288,038 & 512 & 54,784 & 256 & 0 & 197.93 / 7.31 \\
109 & 4 & 6,670,790,280 & 512 & 55,808 & 256 & 0 & 249.84 / 7.47 \\
113 & 2 & 9,651,444,245 & 512 & 57,856 & 256 & 0 & 372.86 / 8.11 \\
127 & 2 & 32,092,531,476 & 512 & 65,024 & 256 & 0 & 1,419.6 / 8.79 \\
131 & 2 & 44,599,586,910 & 512 & 67,072 & 256 & 0 & 2,108.1 / 9.60 \\
137 & 2 & 69,600,041,785 & 512 & 70,144 & 256 & 0 & 4,445.0 / 9.80 \\
139 & 2 & 82,017,484,257 & 512 & 71,168 & 256 & 0 & 4,951.9 / 10.08 \\
149 & 1 & 168,852,278,280 & 512 & 76,288 & 256 & 0 & 10,654.6 / 10.54 \\
\bottomrule
\end{longtable}}

\clearpage
\section{Companion Archive Manifest and SHA-256 Digests}\label{app:manifest}
Exact byte sizes and SHA-256 checksums for all $26$ archived files. To re-verify
all rational certificates and archived logs without compilation or third-party
packages, run:
{\footnotesize
\begin{verbatim}
python3 check_kz_cert_standalone.py kz_certificates_n8_n13.json
python3 check_kz_cert_n14_standalone.py kz_certificate_n14.json verify_vop_primes_n14.log
python3 check_kz_cert_n15_standalone.py kz_certificate_n15.json verify_vop_primes_n15.log
python3 check_kz_cert_n16_standalone.py kz_certificate_n16.json verify_vop_primes_n16.log
\end{verbatim}}

{\tiny\setlength{\tabcolsep}{2.0pt}
\begin{longtable}{@{}lr@{\hspace{5.5pt}}ll@{}}
\toprule
File & Bytes & Role & SHA-256 (split $32+32$ hex) \\
\midrule
\endhead
\texttt{kz\_certificates\_n8\_n13.json} & 1,107,993 & Exact rational certificates ($n=8\text{--}13$) & \texttt{4c5e4280c86660a09cd293fa5ad68bff} \\*
 & & & \texttt{bad2242c8180bff6a441f131d0dd2eab} \\
\texttt{check\_kz\_cert\_standalone.py} & 16,578 & Pure-stdlib verifier ($n=8\text{--}13$) & \texttt{eacf071395717d4bdce76a25d8659311} \\*
 & & & \texttt{3afaa3410c66c7a626830017ec78016a} \\
\texttt{kz\_certificate\_n14.json} & 2,960,131 & Exact 3-tier certificate ($n=14$) & \texttt{3af82e65548d8fc93752792b4d35818d} \\*
 & & & \texttt{317562dcc6698d9150ee6551cbdc0353} \\
\texttt{check\_kz\_cert\_n14\_standalone.py} & 26,106 & Pure-stdlib verifier + log ($n=14$) & \texttt{76924d4df9ebb210a75a958f24c4e548} \\*
 & & & \texttt{38733fee3899bdaf999c245bcfee1f0e} \\
\texttt{kz\_certificate\_n15.json} & 825,083 & Exact 3-tier certificate ($n=15$) & \texttt{05ba605410b429e2c140f4749ea17090} \\*
 & & & \texttt{7cfff34e746fd018bcbb7142a24abe7e} \\
\texttt{check\_kz\_cert\_n15\_standalone.py} & 28,057 & Pure-stdlib verifier + Fourier + log ($n=15$) & \texttt{ec651740b14f1b9317749c71f8271b72} \\*
 & & & \texttt{1ac0a141f9d4a5b1bc0cd1df3a9ffe4b} \\
\texttt{kz\_certificate\_n16.json} & 15,523,102 & Exact 3-tier certificate ($n=16$, PvZ) & \texttt{ee44d5f08dfa8c4c4f185318b1b16886} \\*
 & & & \texttt{3b813e0d1cc621529e287e8ffa41bc6b} \\
\texttt{check\_kz\_cert\_n16\_standalone.py} & 27,951 & Pure-stdlib verifier + log ($n=16$) & \texttt{f0edfd1bbaf1c7fb905f7261bd4c80ec} \\*
 & & & \texttt{50d85c89222470db7c06bb6ce2637e28} \\
\texttt{verify\_vop\_primes.cpp} & 20,239 & Reference C++20 verifier ($n=8\text{--}12$) & \texttt{bdf981fc1f670f3c09c0e93741d465a2} \\*
 & & & \texttt{47b3728c85dad67ff5ad2ec4cf06b7c9} \\
\texttt{verify\_vop\_primes\_fast.cpp} & 25,372 & Bitmask + parallel verifier ($n=13$) & \texttt{cb0c647890b8a9f77adb5ff43c1588a6} \\*
 & & & \texttt{0d752ce804f60cc0cc298e42fcc61512} \\
\texttt{verify\_vop\_primes\_v2.cpp} & 25,599 & Template-REM + LUT verifier ($n=14$ 2P/1D) & \texttt{d1d2734e58db4a2f4a11ecde81df7cb2} \\*
 & & & \texttt{f809e65e6cbd81113f8ef6ae600b31aa} \\
\texttt{verify\_vop\_primes\_v3.cpp} & 28,409 & General $d$-plane verifier ($n=14$ 3P) & \texttt{8215ba9053c093a4dc0ef40588389453} \\*
 & & & \texttt{c64c40d6f53e99845cd3099f4b7c0c94} \\
\texttt{verify\_vop\_primes\_v5.cpp} & 39,045 & Min-ratio + u128 verifier ($n=15$) & \texttt{d4c4a412591039b50d005db1d6d58d32} \\*
 & & & \texttt{530147cd0a6441079f77ad7e92c91aaa} \\
\texttt{verify\_vop\_primes\_v6.cpp} & 44,465 & Split-lo/hi M128 verifier ($n=16$) & \texttt{faf5d015f5406809cf49fb420d525ae2} \\*
 & & & \texttt{86840b51b9715beb08f2e7ff0fe1a693} \\
\texttt{verify\_vop\_primes\_n8\_n11.log} & 10,681 & Consolidated prime log ($n=8\text{--}11$) & \texttt{27d0e847a40d539caef64460d4c4f31f} \\*
 & & & \texttt{3f55b9518d54ff7025e7e7b80f7d086c} \\
\texttt{verify\_vop\_primes\_n12.log} & 4,204 & Consolidated prime log ($n=12$) & \texttt{b63df32b46a36711a5b3315201e83800} \\*
 & & & \texttt{a2eff422f639f49612ed1eb8825ee0d1} \\
\texttt{verify\_vop\_primes\_n13.log} & 4,464 & Consolidated prime log ($n=13$) & \texttt{84884bd9f5db2f30c6f40f8e746d84ec} \\*
 & & & \texttt{c8a510c9cfa2b842e9694fd0107eaf8f} \\
\texttt{verify\_vop\_primes\_n14.log} & 6,838 & Consolidated prime log ($n=14$) & \texttt{475c48edb153995ac6ee207ae52f8942} \\*
 & & & \texttt{fe85235b179f2376863bd4249fbcbcd4} \\
\texttt{n14\_1d\_p23\_diag.log} & 249 & Bonus 1D $p=23$ diagnostic ($n=14$) & \texttt{83734be0f6d87710b4e73c3d6ac36232} \\*
 & & & \texttt{3255668e630a0cedb8ec75d50d902c14} \\
\texttt{verify\_vop\_primes\_n15.log} & 6,726 & Consolidated prime log ($n=15$) & \texttt{8455255d503fbb2f2668e89b4660124c} \\*
 & & & \texttt{b787ec43dc20199b3e792ec97e3fc5e7} \\
\texttt{verify\_vop\_primes\_n16.log} & 7,647 & Consolidated prime log ($n=16$) & \texttt{c46765fe42437237f42b70ad991a4d4c} \\*
 & & & \texttt{1a4ad1b9ed896958a965a6ea2f7281c8} \\
\texttt{generate\_kz\_certificates.py} & 16,209 & Certificate generator ($n=8\text{--}13$) & \texttt{dadfdb0ac967ffab2330f20e0d171f3a} \\*
 & & & \texttt{b0ed3706e6c6c6db034b48eb941d1bce} \\
\texttt{generate\_kz\_cert\_n14.py} & 15,505 & Certificate generator ($n=14$) & \texttt{2076fd6785cf1c6489febde3b8290fe8} \\*
 & & & \texttt{d18b439b7ea6b5cd25bdfffa5da88315} \\
\texttt{generate\_kz\_cert\_n15.py} & 3,933 & Certificate generator ($n=15$) & \texttt{b78d6c93d36ae7fc119dbd4873bfa0ba} \\*
 & & & \texttt{c5a87301b724484f637340573022e479} \\
\texttt{generate\_kz\_cert\_n16.py} & 23,239 & Certificate generator ($n=16$) & \texttt{a4b3e05f303bc7be41a9d054b016ff02} \\*
 & & & \texttt{84b98ecd5dc8ee59fd87c05544468787} \\
\texttt{certify\_n14\_ratio\_exact.py} & 24,884 & DP + $\varphi(t)$ secant helper module & \texttt{05cddd776c4c3b4f9e90007ba950eb71} \\*
 & & & \texttt{3281ee0b31e20f916303dbf7b1cf4f3f} \\
\bottomrule
\end{longtable}}

\end{document}